\documentclass[11pt,a4paper]{article}

\usepackage{mathtools,amssymb,amsthm,euscript,mathrsfs,bbm}
\usepackage{graphicx,color,framed,centernot,braket,enumerate}
\usepackage[normalem]{ulem}
\usepackage[margin=25mm]{geometry}
\usepackage{cite}
\usepackage{hyperref,orcidlink}
\hypersetup{colorlinks,citecolor=blue,linkcolor=blue,urlcolor=black}
\usepackage{tikz}
\usetikzlibrary{arrows.meta}

\allowdisplaybreaks[1]
\usepackage{tcolorbox}
\tcbuselibrary{skins,breakable}

\definecolor{mmbPrimary}{HTML}{005F73}
\definecolor{mmbSecondary}{HTML}{0A9396}
\definecolor{mmbAccent}{HTML}{94D2BD}
\definecolor{mmbBg}{HTML}{F4F7F6}
\definecolor{mmbText}{HTML}{1D2D35} 
\definecolor{mmbBoxBg}{HTML}{EAF4F4}
\definecolor{mmbBorder}{HTML}{CCE3DE}
\definecolor{mmbMuted}{HTML}{64748B}

\colorlet{mmbTheorem}{mmbPrimary}
\colorlet{mmbDefinition}{mmbPrimary}
\definecolor{mmbExample}{HTML}{1E6B52}

\newlength{\mmbparindent}
\newlength{\mmbparskip}
\AtBeginDocument{%
  \setlength{\mmbparindent}{\parindent}%
  \setlength{\mmbparskip}{\parskip}%
}

\tcbset{
  mmbbasebox/.style={
    enhanced jigsaw,
    breakable,
    sharp corners,
    boxrule=0.6pt,
    colframe=mmbBorder,
    coltext=mmbText,
    boxsep=0pt,
    left=9pt,
    right=8pt,
    top=6pt,
    bottom=6pt,
    pad at break*=6pt,
    before upper={%
      \setlength{\parindent}{\mmbparindent}%
      \setlength{\parskip}{\mmbparskip}%
      \ifdim\mmbparskip>0pt\vskip-\glueexpr\mmbparskip\relax\fi
    },
    before skip balanced=0.75\baselineskip plus 0.2\baselineskip minus 0.1\baselineskip,
    after skip balanced=0.75\baselineskip plus 0.2\baselineskip minus 0.1\baselineskip
  },
  mmbresbox/.style={
    mmbbasebox,
    colback=mmbBoxBg,
    borderline west={2.5pt}{0pt}{mmbTheorem}
  },
  mmbdefbox/.style={
    mmbbasebox,
    colback=mmbBg,
    borderline west={2.5pt}{0pt}{mmbSecondary}
  },
  mmbexbox/.style={
    mmbbasebox,
    colback=mmbExample!5!white,
    colframe=mmbExample!22!white,
    borderline west={2.5pt}{0pt}{mmbExample}
  }
}

\newcommand{\mmbdeclareboxstyle}[3]{%
  \newtheoremstyle{#1}%
    {0pt}%
    {0pt}%
    {#3}%
    {0pt}%
    {\sffamily\bfseries\color{#2}}%
    {.}%
    {0.5em}%
    {\thmname{##1}\thmnumber{ ##2}\thmnote{ {\mdseries\upshape\color{mmbMuted}(##3)}}}%
}

\mmbdeclareboxstyle{mmbthmstyle}{mmbTheorem}{\itshape}
\mmbdeclareboxstyle{mmbdefstyle}{mmbDefinition}{\normalfont}
\mmbdeclareboxstyle{mmbexstyle}{mmbExample}{\normalfont}

\theoremstyle{mmbthmstyle}
\newtheorem{theorem}{Theorem}[section]
\newtheorem{lemma}[theorem]{Lemma}
\newtheorem{corollary}[theorem]{Corollary}
\newtheorem{proposition}[theorem]{Proposition}

\theoremstyle{mmbdefstyle}
\newtheorem{definition}[theorem]{Definition}

\theoremstyle{definition}
\newtheorem{example}[theorem]{Example}

\theoremstyle{remark}
\newtheorem{remark}[theorem]{Remark}

\tcolorboxenvironment{theorem}{mmbresbox}
\tcolorboxenvironment{lemma}{mmbresbox}
\tcolorboxenvironment{corollary}{mmbresbox}
\tcolorboxenvironment{proposition}{mmbresbox}
\tcolorboxenvironment{definition}{mmbdefbox}

\numberwithin{equation}{section}
\definecolor{shadecolor}{gray}{0.85}
\definecolor{dgreen}{rgb}{0,0.6,0}

\newcommand{\dpst}{\displaystyle}

\newcommand{\sss}{\scriptscriptstyle}

\newcommand{\nn}{\nonumber}
\newcommand{\lbeq}[1]{\label{eq:#1}}
\newcommand{\Rfeq}[1]{\eqref{eq:#1}}

\newcommand{\ind}[1]{\mathbbm{1}{\raisebox{-2pt}{$\scriptstyle \{#1\}$}}}

\newcommand{\GS}{\mathrm{GS}}

\newcommand{\vep}{\varepsilon}
\newcommand{\vno}{\varnothing}

\newcommand{\mE}{\mathbb{E}}

\newcommand{\mN}{\mathbb{N}}
\newcommand{\mP}{\mathbb{P}}
\newcommand{\mR}{\mathbb{R}}

\newcommand{\Rp}{\mR_+}

\newcommand{\cB}{\mathcal{B}}

\newcommand{\cF}{\mathcal{F}}

\newcommand{\cH}{\mathcal{H}}

\newcommand{\cT}{\mathcal{T}}

\newcommand{\hvec}{\boldsymbol{h}}

\newcommand{\Jvec}{\boldsymbol{J}}

\newcommand{\qvec}{\boldsymbol{q}}

\newcommand{\uvec}{\boldsymbol{u}}

\newcommand{\zerovec}{\boldsymbol{0}}

\newcommand{\etavec}{\boldsymbol{\eta}}
\newcommand{\xivec}{\boldsymbol{\xi}}
\newcommand{\sigmavec}{\boldsymbol{\sigma}}
\newcommand{\tauvec}{\boldsymbol{\tau}}
\newcommand{\zetavec}{\boldsymbol{\zeta}}

\newcommand{\PDA}{P^{\sss\mathrm{DA}}}
\newcommand{\PSCA}{P^{\sss\mathrm{SCA}}}

\newcommand{\piG}{\pi^{\sss\mathrm{G}}}
\newcommand{\piDA}{\pi^{\sss\mathrm{DA}}}
\newcommand{\piSCA}{\pi^{\sss\mathrm{SCA}}}

\newcommand{\UDA}{U^{\sss\mathrm{DA}}}
\newcommand{\USCA}{U^{\sss\mathrm{SCA}}}

\newcommand{\VDA}{V^{\sss\mathrm{DA}}}
\newcommand{\VSCA}{V^{\sss\mathrm{SCA}}}

\newcommand{\wSCA}{w^{\sss\mathrm{SCA}}}

\title{Ground-state search MCMC methods incorporating parallel trials}
\author{Bruno Hideki Fukushima-Kimura\,\orcidlink{0000-0002-3701-0179}\thanks{Institute for the Advancement of Higher Education, Hokkaido University, Japan},\qquad 
Akira Sakai\,\orcidlink{0000-0003-0943-7842}\thanks{Faculty of Science, Hokkaido University, Japan}}
\date{December 28, 2026}

\begin{document} 
\maketitle 
\begin{abstract}
Parallel-trial Markov chain Monte Carlo methods, used in Ising machines for combinatorial optimization, evaluate spin flips across all vertices at each step to reduce the low-temperature stagnation of single-site simulated annealing. Two schemes of interest are the Digital Annealer (DA) algorithm, which proposes flips in parallel and updates at most one eligible spin per step, and the Stochastic Cellular Automata (SCA), which updates all spins simultaneously with flips penalized by pinning parameters. Within the Freidlin--Wentzell rare-transition framework, we analyze their equilibrium properties, virtual energy landscapes, and finite-horizon convergence under piecewise constant triangular cooling schedules. For an arbitrary Hamiltonian, we show that the DA algorithm has the same virtual energy and landscape difficulty as single-site Metropolis dynamics and attains the same optimal polynomial finite-horizon convergence exponent. We also derive an explicit expression for the DA invariant measure as a deformed Gibbs distribution, obtain the zero-temperature limit on the ground states, and establish a reversibility criterion. For Ising Hamiltonians, we show that the SCA deforms the virtual energy, characterize when its minimizers coincide with the ground states, and refine a coupling-based pinning condition that ensures zero-temperature ground-state concentration and optimal polynomial convergence rates under these schedules.
\end{abstract}

\section{Introduction}\label{sec:introduction}

Combinatorial optimization problems~\cite{Papa82} arise in various fields, such as statistical physics, operations research, computer science, and machine learning. Since many such problems are NP-hard~\cite{gj79}, exact polynomial-time algorithms are not known to exist and exact search generally becomes intractable at large scales, which motivates the application of stochastic methods for finding optimal or near-optimal solutions within a finite computational budget. A standard approach consists of encoding a discrete optimization problem as the unconstrained minimization of a real-valued function over binary configurations, such as an Ising Hamiltonian, an equivalent quadratic unconstrained binary optimization (QUBO) objective~\cite{Lucas2014}, or a more general nonquadratic cost function. The Ising formulation, a central focus of this work, underlies a class of dedicated hardware solvers known as \textit{Ising machines}~\cite{Mohseni2022}. Alongside quantum~\cite{KN98}, analog~\cite{CIM1}, and continuous dynamical-system solvers~\cite{SB}, digital CMOS and GPU architectures accelerate Markov chain Monte Carlo (MCMC) search through parallel spin-flip trials, as in Fujitsu's Digital Annealer~\cite{DA2019}, GPU-based momentum annealing~\cite{osky19}, and cellular-automaton and metamorphic annealing processors~\cite{STATICA, IEEE2023, IEEE2025}.

The algorithmic foundation of these MCMC-based annealers goes back to classical single-site methods, such as Metropolis~\cite{Metropolis53} and Glauber~\cite{g63} dynamics, which admit a Gibbs distribution at inverse temperature $\beta$ as their unique invariant probability measure. By analogy with thermal annealing in solids, Kirkpatrick, Gelatt, and Vecchi~\cite{SA1983} and {\v C}ern{\'y}~\cite{Cerny1985} independently proposed \textit{simulated annealing} (SA), a time-inhomogeneous Markov chain in which the inverse temperature $\beta_n$ is gradually increased toward infinity to concentrate the state distribution on minimum-energy configurations. The rigorous asymptotic analysis of discrete-time SA under logarithmic cooling schedules of the form $\beta_n = c^{-1} \log(n + 1)$, with $c > 0$, was initiated by Geman and Geman~\cite{GG84} and sharpened by Hajek~\cite{Haj88}. More precisely, Hajek proved that, in the presence of nonglobal local minima, a Metropolis-type annealing chain on an irreducible and weakly reversible energy landscape, with a nondecreasing schedule of inverse temperatures $\beta_n \to \infty$, converges in probability to the set of global minimizers from every initial state as $n \to \infty$ if and only if $\sum_{n=1}^{\infty} e^{-\beta_n \gamma^\ast} = \infty$, where $\gamma^\ast > 0$ is the depth of the deepest nonglobal local minimum.

Although Hajek's criterion characterizes infinite-horizon convergence, it excludes schedules whose inverse temperatures grow faster than logarithmically in time, leading to cooling rates that are prohibitively slow in realistic scenarios. In engineering practice and dedicated hardware implementations, annealing is instead run over a prescribed computational horizon $N$ using exponential (geometric) or piecewise constant geometric schedules. A rigorous finite-horizon theory for this regime was developed within the framework of \textit{Markov chains with rare transitions}, based on the graphical representations and cycle decompositions of Freidlin and Wentzell~\cite{FW84}. For reversible chains, Catoni~\cite{Cat91, Cat92} analyzed large deviations of cycle exits and showed that, in the presence of nonglobal local minima, the worst-case probability of failing to reach a global minimizer at step $N$ decays with optimal polynomial exponent $1 / D$, where the constant $D > 0$ is called the \textit{difficulty}. Attaining this exponent generally requires triangular cooling schedules indexed by the horizon $N$, rather than a single infinite cooling sequence. Trouv\'e~\cite{Tro96a, Tro96b} and Catoni~\cite{Cat99} extended the cycle decomposition and the optimal exponent $1 / D$ to generalized, possibly nonreversible Metropolis and annealing chains whose invariant measures do not necessarily assume the Gibbs form, showing that low-temperature concentration is determined by a \textit{virtual energy} function constructed from the transition costs. Under uniform large deviation bounds in this generalized setting, Cot and Catoni~\cite{CC98} proved that piecewise constant triangular schedules achieve exponents arbitrarily close to $1 / D$ with a fixed number of temperature plateaus tuned via prior bounds on the landscape constants, and attain $1 / D$ without prior landscape knowledge when the number of plateaus grows polylogarithmically with $N$.

Applying this finite-horizon theory to parallel-trial MCMC methods is natural given the bottlenecks of classical single-spin-flip dynamics, which test only one randomly selected vertex per step. At low temperatures, at or near local minima where few or no single-spin flips decrease or preserve the energy, almost all proposed moves are rejected, so the chain stagnates for many consecutive iterations. To use hardware parallelism effectively, recent MCMC solvers evaluate candidate spin flips across all vertices at each step, following two main mechanisms:

\begin{enumerate}[(i)]
\item \textit{Parallel proposals with single-spin updates.} The first-generation Digital Annealer (DA)~\cite{DA2019} tests spin-flip eligibility simultaneously and independently across all vertices via the Metropolis criterion, and then flips the spin at a single vertex chosen uniformly at random from the eligible set (leaving the configuration unchanged if no vertex is eligible). This parallel-proposal rule increases the per-step flip probability relative to single-site Metropolis dynamics, particularly at low temperatures, improving empirical performance over sequential SA on dense Ising and QUBO instances~\cite{DA2019, IEEE2023, IEEE2025}. It was shown in~\cite{DA2023} that at positive inverse temperatures the invariant probability measure generally differs from the Gibbs distribution, and that Hajek's criterion characterizes asymptotic convergence to the global minimizers. That study, however, did not establish finite-horizon convergence rates, a general formula for the invariant measure and its zero-temperature limit, or conditions for reversibility.

\item \textit{Simultaneous multispin updates.} The Stochastic Cellular Automata (SCA) updates all spins simultaneously and conditionally independently through local flip probabilities penalized by \textit{pinning parameters}. Originally introduced for approximate Gibbs sampling~\cite{dss12}, it was later applied to binary quadratic optimization~\cite{st18} and dedicated CMOS annealers~\cite{STATICA, IEEE2023, IEEE2025}. Whereas the DA is generally nonreversible, the SCA is reversible, though its invariant distribution is likewise non-Gibbsian. In~\cite{SCA2023}, it was proved that under logarithmic cooling and a pinning condition of Okuyama et al.~\cite{osky19} the chain converges in total variation to the uniform distribution over the global minimizers. However, that analysis did not address finite-horizon cooling schedules and left open how simultaneous updates deform the energy landscape as the pinning parameters vary.
\end{enumerate}

In this paper, we address these open questions by analyzing the equilibrium properties, energy landscapes, and finite-horizon convergence rates of both parallel-trial schemes within the rare-transition framework~\cite{FW84, CC98, Cat99}. Although neither scheme admits a Gibbs invariant measure in general, the DA algorithm preserves the off-diagonal transition costs and virtual energy of classical single-spin-flip Metropolis dynamics, whereas the SCA deforms the virtual energy and, under weak pinning, can shift its minimizers away from the ground states.

To formulate the optimization problem considered in Sections~\ref{sec:DA} and~\ref{sec:SCA}, let $\Lambda$ be a nonempty finite set of vertices, and let $E = \{-1, 1\}^\Lambda$ be the spin configuration space, whose elements $\sigmavec = (\sigma_x)_{x \in \Lambda}$ assign a binary spin $\sigma_x$ in $\{-1, 1\}$ to each $x$ in $\Lambda$. Given a real-valued function $\cH \colon E \to \mR$, referred to as the \textit{energy function} or \textit{Hamiltonian}, we aim to obtain a global minimizer, or \textit{ground state}, of $\cH$; that is, an element of
\begin{equation}\lbeq{GS-def}
\GS = \arg\min \cH = \bigl\{\sigmavec \in E : \cH(\sigmavec) = \min_{\tauvec \in E} \cH(\tauvec)\bigr\}.
\end{equation}
For each configuration $\sigmavec$ in $E$ and each vertex $x$ in $\Lambda$, let $\sigmavec^x$ be the configuration obtained from $\sigmavec$ by flipping its spin at $x$, defined by $(\sigmavec^x)_x = -\sigma_x$ and $(\sigmavec^x)_y = \sigma_y$ for $y$ in $\Lambda \setminus \{x\}$, and write $N(\sigmavec) = \{\sigmavec^x : x \in \Lambda\}$ for the set of \textit{neighbors} of $\sigmavec$. The energy cost of flipping the spin of $\sigmavec$ at $x$ is defined by
\begin{equation}\lbeq{flip-cost}
\Delta_x \cH(\sigmavec) = \cH(\sigmavec^x) - \cH(\sigmavec).
\end{equation}

For the Ising model, let $\Jvec = (J_{x, y})_{x, y \in \Lambda}$ in $\mR^{\Lambda \times \Lambda}$ be a symmetric matrix of coupling constants with $J_{x, x} = 0$ for each $x$ in $\Lambda$, and let $\hvec = (h_x)_{x \in \Lambda}$ in $\mR^\Lambda$ be a vector of local external fields. Its Hamiltonian $\cH \colon E \to \mR$ is defined at each $\sigmavec$ in $E$ by
\begin{equation}\lbeq{Ising-Hamiltonian}
\cH(\sigmavec) = -\frac{1}{2} \sum_{x, y \in \Lambda} J_{x, y} \sigma_x \sigma_y - \sum_{x \in \Lambda} h_x \sigma_x,
\end{equation}
for which the symmetry of $\Jvec$ and the condition $J_{x, x} = 0$ imply that
\begin{equation}\lbeq{Ising-flip-cost}
\Delta_x \cH(\sigmavec) = 2 \tilde{h}_x(\sigmavec) \sigma_x,
\end{equation}
where $\tilde{h}_x(\sigmavec) = \sum_{y \in \Lambda} J_{x, y} \sigma_y + h_x$ is called the \textit{cavity field} acting on $x$. Our results on the DA algorithm in Section~\ref{sec:DA} hold for an arbitrary Hamiltonian $\cH \colon E \to \mR$, whereas Section~\ref{sec:SCA} restricts $\cH$ to the Ising form~\Rfeq{Ising-Hamiltonian}.

The remainder of this paper is organized as follows. Section~\ref{sec:math-setting} reviews the rare-transition framework, virtual energy, landscape difficulty, and finite-horizon convergence under piecewise constant triangular cooling schedules. Section~\ref{sec:DA} applies this framework to the DA algorithm, derives its invariant measure and zero-temperature limit using spanning trees, and establishes a reversibility criterion. In Section~\ref{sec:SCA}, we carry out the corresponding analysis for the SCA, characterize when its virtual energy preserves the ground states, refine the pinning condition of Okuyama et al.~\cite{osky19}, and determine the exact critical threshold for the antiferromagnetic Ising model on the complete graph.

\section{Rare transitions and generalized simulated annealing}\label{sec:math-setting}

In this section, we review the mathematical framework of Markov chains with rare transitions, generalized Metropolis chains, virtual energy, and generalized simulated annealing with piecewise constant triangular cooling schedules, following the formulation of Cot and Catoni~\cite{CC98} and Catoni~\cite{Cat99} based on the graphical approach of Freidlin and Wentzell~\cite{FW84}.

In this paper, we use $\mN_0 = \{0, 1, 2, \dots\}$ and $\Rp = [0, \infty)$ to denote the sets of nonnegative integers and nonnegative real numbers, respectively. In this section, let $E$ be a nonempty finite state space, and let $(E^{\mN_0}, \cB)$ be the canonical path space, where $\cB$ is the $\sigma$-algebra generated by the cylinder sets. Let $(X_n)_{n \in \mN_0}$ be the canonical coordinate process defined by $X_n(\omega) = \omega_n$ for each $\omega = (\omega_n)_{n \in \mN_0}$ in $E^{\mN_0}$.

Consider a family of time-homogeneous Markov chains $\cF = (E^{\mN_0}, (X_n)_{n \in \mN_0}, \cB, \mP_\beta)_{\beta \in \Rp}$ on $E$ indexed by a parameter $\beta$ in $\Rp$, called the \textit{inverse temperature}, with transition matrices $(P_\beta)_{\beta \in \Rp}$ satisfying
\begin{equation}
P_\beta(\sigmavec, \tauvec) = \mP_\beta(X_n = \tauvec \mid X_{n-1} = \sigmavec)
\end{equation}
for all $\sigmavec$ and $\tauvec$ in $E$ and all $n \ge 1$.

\begin{definition}
Let $V \colon E \times E \to \Rp \cup \{\infty\}$ be a function, called the \textit{rate function} or \textit{communication cost function}.
\begin{enumerate}[(i)]
\item The family of transition matrices $(P_\beta)_{\beta \in \Rp}$ is said to satisfy the \textit{large deviation principle} with speed $\beta$, rate function $V$, and constant $a$ in $(0, 1]$, abbreviated as Hypothesis $\mathrm{LDP}(a)$, if the inequalities
\begin{equation}\lbeq{LDPa}
a \exp(-\beta V(\sigmavec, \tauvec)) \le P_\beta(\sigmavec, \tauvec) \le a^{-1} \exp(-\beta V(\sigmavec, \tauvec))
\end{equation}
hold for all $\sigmavec$ and $\tauvec$ in $E$ and all $\beta$ in $\Rp$, with the convention that $\exp(-\beta V(\sigmavec, \tauvec)) = 0$ whenever $V(\sigmavec, \tauvec) = \infty$.
\item The rate function $V$ is said to be \textit{irreducible} if the matrix $(\exp(-V(\sigmavec, \tauvec)))_{(\sigmavec, \tauvec) \in E \times E}$ is irreducible; that is, if for all $\sigmavec$ and $\tauvec$ in $E$ there exists a finite sequence $\sigmavec_0, \sigmavec_1, \dots, \sigmavec_r$ in $E$ ($r \ge 1$) with $\sigmavec_0 = \sigmavec$ and $\sigmavec_r = \tauvec$ such that
\begin{equation}\lbeq{V-irred}
\sum_{i=1}^{r} V(\sigmavec_{i-1}, \sigmavec_i) < \infty.
\end{equation}
Here and throughout, we adopt the convention that $u + \infty = \infty + u = \infty$ for each $u$ in $\mR \cup \{\infty\}$.
\end{enumerate}
Under Hypothesis $\mathrm{LDP}(a)$ and the irreducibility of the rate function $V$, the family $\cF$ (or simply $((X_n)_{n \in \mN_0}, \mP_\beta)_{\beta \in \Rp}$) consists of irreducible Markov chains on $E$ and is called a \textit{generalized Metropolis chain}.
\end{definition}

\begin{remark}\label{rem:LDP-remarks}
In the general framework of Catoni~\cite{Cat99}, the family $\cF$ is said to have \textit{rare transitions} with rate function $V$ if the relation
\begin{equation}
\lim_{\beta \to \infty} -\beta^{-1} \log P_\beta(\sigmavec, \tauvec) = V(\sigmavec, \tauvec)
\end{equation}
holds for all $\sigmavec$ and $\tauvec$ in $E$, with the convention that $\log 0 = -\infty$.
The two-sided bound~\Rfeq{LDPa} in Hypothesis $\mathrm{LDP}(a)$ is a nonasymptotic strengthening of this condition; since it holds uniformly for all $\beta$ in $\Rp$, it provides explicit control, in terms of $a$ and $|E|$, of the constants appearing in finite-time convergence estimates~\cite{CC98}.
If, for some fixed $\beta_0 > 0$, the inequalities~\Rfeq{LDPa} hold for all $\sigmavec$ and $\tauvec$ in $E$ and all $\beta \ge \beta_0$, we say that $(P_\beta)_{\beta \ge \beta_0}$ satisfies Hypothesis $\mathrm{LDP}(a)$. Since the proofs in~\cite{CC98} apply condition~\Rfeq{LDPa} only at the inverse temperatures under consideration, the results stated below remain valid when restricted to $[\beta_0, \infty)$; in particular, Lemma~\ref{lem:gibbs} holds for all $\beta \ge \beta_0$, and Theorem~\ref{thm:GSA-universal} holds for every initial inverse temperature $\gamma_0 \ge \beta_0$.
\end{remark}

Throughout the remainder of this section, we assume that $(P_\beta)_{\beta \in \Rp}$ satisfies Hypothesis $\mathrm{LDP}(a)$ for some constant $a$ in $(0, 1]$ and that the rate function $V$ is irreducible. To characterize the invariant probability measure $\pi_\beta$ of $((X_n)_{n \in \mN_0}, \mP_\beta)$, we introduce the Freidlin--Wentzell graphical representation~\cite{FW84, CC98, Cat99}. For each oriented graph $g \subseteq E \times E$, whose elements are called \textit{arrows}, and each $\sigmavec$ in $E$, let $g(\sigmavec) = \{\tauvec \in E : (\sigmavec, \tauvec) \in g\}$ be the set of immediate successors of $\sigmavec$ in $g$, and define $g^n(\sigmavec)$ inductively by letting $g^1(\sigmavec) = g(\sigmavec)$ and $g^n(\sigmavec) = \bigcup_{\tauvec \in g^{n-1}(\sigmavec)} g(\tauvec)$ for $n \ge 2$. The \textit{orbit} of $\sigmavec$ under $g$ is the set $O_g(\sigmavec) = \bigcup_{n=1}^{\infty} g^n(\sigmavec)$.

\begin{figure}[t]
\centering
\includegraphics{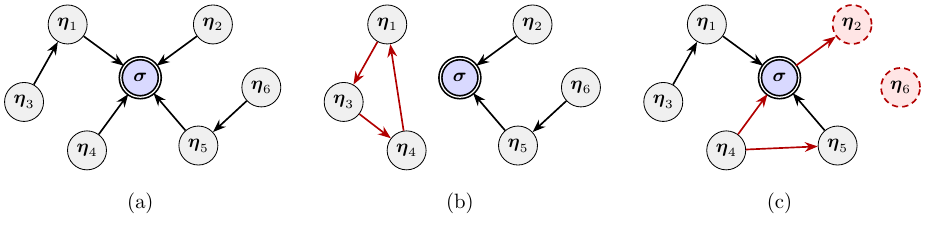}
\caption{Oriented graphs on $E = \{\sigmavec, \etavec_1, \dots, \etavec_6\}$ illustrating Definition~\ref{def:W-graphs} with $W = \{\sigmavec\}$ (double circle): (a)~an element of $G(\{\sigmavec\})$ (a spanning tree directed toward $\sigmavec$); (b)~a loop violating~(iii); (c)~violations of~(i) and~(ii). Violations are shown in red, and dashed circles indicate states in $E \setminus W$ with no outgoing arrow.}
\label{fig:W-graphs}
\end{figure}

\begin{definition}\label{def:W-graphs}
For each subset $W$ of $E$, let $G(W)$ be the set of all oriented graphs $g \subseteq E \times E$ that satisfy the following conditions:
\begin{enumerate}[(i)]
\item No arrow starts in $W$.
\item Each state in $E \setminus W$ has exactly one outgoing arrow.
\item There is no loop in $g$; that is, $\sigmavec \notin O_g(\sigmavec)$ for each $\sigmavec$ in $E$.
\end{enumerate}
Under~(i) and~(ii), condition~(iii) holds if and only if $O_g(\sigmavec) \cap W \neq \vno$ for each $\sigmavec$ in $E \setminus W$, in which case there is a unique directed path in $g$ from each state in $E \setminus W$ to $W$ (see Figure~\ref{fig:W-graphs}).
\end{definition}

For each oriented graph $g \subseteq E \times E$, we define the transition weight $P_\beta(g)$ and the communication cost $V(g)$ by
\begin{equation}\lbeq{pV-graph}
P_\beta(g) = \prod_{(\etavec, \xivec) \in g} P_\beta(\etavec, \xivec), \qquad V(g) = \sum_{(\etavec, \xivec) \in g} V(\etavec, \xivec).
\end{equation}
By Lemma~3.2 of Catoni~\cite{Cat99} (see also Freidlin and Wentzell~\cite[Chapter~6, Lemma~3.1]{FW84}), the unique invariant probability measure $\pi_\beta$ of $((X_n)_{n \in \mN_0}, \mP_\beta)$ is given at each $\sigmavec$ in $E$ by
\begin{equation}\lbeq{mu-beta-graph}
\pi_\beta(\sigmavec) = \frac{\sum_{g \in G(\{\sigmavec\})} P_\beta(g)}{\sum_{\tauvec \in E} \sum_{g \in G(\{\tauvec\})} P_\beta(g)}.
\end{equation}
Combining the representation~\Rfeq{mu-beta-graph} with Hypothesis $\mathrm{LDP}(a)$ yields an approximate Gibbs formula for $\pi_\beta$ in which a function derived from $V$ plays the role of the energy.

\begin{lemma}[{Cot and Catoni~\cite[Lemma~2.1]{CC98}}]\label{lem:gibbs}
Suppose that Hypothesis $\mathrm{LDP}(a)$ holds and that $V$ is irreducible. Then there exists a constant $b$ in $(0, 1]$, depending only on $a$ and $|E|$, such that the inequalities
\begin{equation}\lbeq{gibbs-bound}
b \exp(-\beta U(\sigmavec)) \le \pi_\beta(\sigmavec) \le b^{-1} \exp(-\beta U(\sigmavec))
\end{equation}
hold for each $\sigmavec$ in $E$ and each $\beta$ in $\Rp$, where the function $U \colon E \to \Rp$, called the \textit{virtual energy}, is defined by
\begin{equation}\lbeq{virtual-energy}
U(\sigmavec) = \min_{g \in G(\{\sigmavec\})} V(g) - \min_{\tauvec \in E} \min_{g \in G(\{\tauvec\})} V(g).
\end{equation}
In particular, $\lim_{\beta \to \infty} -\beta^{-1} \log \pi_\beta(\sigmavec) = U(\sigmavec)$ for each $\sigmavec$ in $E$.
\end{lemma}

By construction, $\min_{\sigmavec \in E} U(\sigmavec) = 0$, and we denote the set of global minimizers (or \textit{ground states}) of $U$ by $\arg\min U = \{\sigmavec \in E : U(\sigmavec) = 0\}$.

In order to relate the virtual energy $U$ to a given candidate energy function, we introduce the notion of path elevation~\cite{CC98, Cat99}. For $\sigmavec$ and $\tauvec$ in $E$, let $\Gamma_{\sigmavec, \tauvec}$ be the set of all finite paths $\gamma = (\sigmavec_0, \sigmavec_1, \dots, \sigmavec_r)$ in $E$ ($r \ge 1$) such that $\sigmavec_0 = \sigmavec$ and $\sigmavec_r = \tauvec$.

\begin{figure}[t]
\centering
\includegraphics[width=\linewidth]{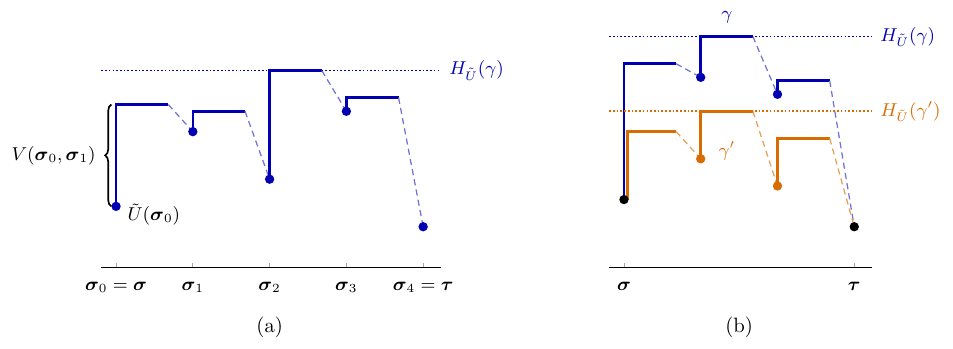}
\caption{Elevation of paths (Definition~\ref{def:elevation}). Dots indicate the values of $\tilde{U}$ along each path, and dotted lines mark the path elevations. (a)~For $\gamma = (\sigmavec_0, \dots, \sigmavec_4)$ in $\Gamma_{\sigmavec, \tauvec}$, each step $\sigmavec_{i-1} \to \sigmavec_i$ is drawn as a climb of height $V(\sigmavec_{i-1}, \sigmavec_i)$ from $\tilde{U}(\sigmavec_{i-1})$ to the level $\tilde{U}(\sigmavec_{i-1}) + V(\sigmavec_{i-1}, \sigmavec_i)$; here $H_{\tilde{U}}(\gamma)$ is attained at $\sigmavec_2 \to \sigmavec_3$. (b)~The paths $\gamma$ and $\gamma'$ in $\Gamma_{\sigmavec, \tauvec}$ satisfy $H_{\tilde{U}}(\gamma') < H_{\tilde{U}}(\gamma)$.}
\label{fig:elevation}
\end{figure}

\begin{definition}\label{def:elevation}
Given a function $\tilde{U} \colon E \to \mR$ and states $\sigmavec$ and $\tauvec$ in $E$, the \textit{elevation} of a path $\gamma = (\sigmavec_0, \sigmavec_1, \dots, \sigmavec_r)$ in $\Gamma_{\sigmavec, \tauvec}$ with respect to $\tilde{U}$ is defined by
\begin{equation}
H_{\tilde{U}}(\gamma) = \max_{1 \le i \le r} \bigl(\tilde{U}(\sigmavec_{i-1}) + V(\sigmavec_{i-1}, \sigmavec_i)\bigr),
\end{equation}
and the \textit{elevation} (or \textit{energy barrier}) from $\sigmavec$ to $\tauvec$ with respect to $\tilde{U}$ is defined by
\begin{equation}\lbeq{elevation-fn}
H_{\tilde{U}}(\sigmavec, \tauvec) = \min_{\gamma \in \Gamma_{\sigmavec, \tauvec}} H_{\tilde{U}}(\gamma).
\end{equation}
We call $H_{\tilde{U}}\colon E \times E \to \mR$ the \textit{elevation function} associated with $\tilde{U}$ (see Figure~\ref{fig:elevation}).
\end{definition}

As established by Trouv\'e~\cite{Tro93, Tro96a}, the virtual energy $U$ coincides with a function $\tilde{U} \colon E \to \mR$ up to an additive constant (that is, $U(\sigmavec) = \tilde{U}(\sigmavec) - \min_{\etavec \in E} \tilde{U}(\etavec)$ for each $\sigmavec$ in $E$) if and only if the elevation function $H_{\tilde{U}}$ satisfies the \textit{weak reversibility} (or symmetry) condition~\cite{Haj88}
\begin{equation}\lbeq{weak-rev}
H_{\tilde{U}}(\sigmavec, \tauvec) = H_{\tilde{U}}(\tauvec, \sigmavec)
\end{equation}
for all $\sigmavec$ and $\tauvec$ in $E$. The symmetry relation~\Rfeq{weak-rev} holds whenever $V$ is \textit{induced by} $\tilde{U}$, in the sense that
\begin{equation}\lbeq{V-induced}
\tilde{U}(\sigmavec) + V(\sigmavec, \tauvec) = \tilde{U}(\tauvec) + V(\tauvec, \sigmavec)
\end{equation}
for all distinct $\sigmavec$ and $\tauvec$ in $E$. In particular, condition~\Rfeq{V-induced} holds if, for all distinct $\sigmavec$ and $\tauvec$ in $E$, the relations $V(\sigmavec, \tauvec) < \infty$ and $V(\tauvec, \sigmavec) < \infty$ are equivalent and $V(\sigmavec, \tauvec) = (\tilde{U}(\tauvec) - \tilde{U}(\sigmavec))^+$ whenever $V(\sigmavec, \tauvec) < \infty$ (where $u^+ = \max\{u, 0\}$ for each $u$ in $\mR$), as in the classical Metropolis algorithm~\cite{CC98, Cat99}.

When $U$ is nonconstant on $E$, so that $\arg\min U \neq E$, the finite-time convergence rates of generalized Metropolis and simulated annealing chains toward $\arg\min U$ are governed by two constants of the energy landscape $(E, V)$.

\begin{definition}\label{def:H1-difficulty}
Assume that $\arg\min U \neq E$.
\begin{enumerate}[(i)]
\item The \textit{first critical depth} of $(E, V)$ is defined by
\begin{equation}\lbeq{H1V}
H_1(V) = \max_{\sigmavec \in E \setminus \arg\min U} \min_{\tauvec \in \arg\min U} \bigl(H_U(\sigmavec, \tauvec) - U(\sigmavec)\bigr).
\end{equation}
\item The \textit{difficulty} of $(E, V)$ is defined by
\begin{equation}\lbeq{difficulty}
D = D(E, V) = \max_{\sigmavec \in E \setminus \arg\min U} \min_{\tauvec \in \arg\min U} \frac{H_U(\sigmavec, \tauvec) - U(\sigmavec)}{U(\sigmavec)}.
\end{equation}
\end{enumerate}
\end{definition}

Although the description of the landscape constants in Definition~\ref{def:H1-difficulty} suffices for our purposes, the depth of subdomains and the hierarchical decomposition of the state space into cycles~\cite{FW84, Haj88, Tro93, Tro96a} provide an alternative characterization of $H_1(V)$ and $D(E, V)$~\cite{Cat91, Cat92, CC98, Cat99}. Combined with the Freidlin--Wentzell graphical formulas in terms of $G(W)$ for entrance distributions and expected hitting times~\cite{FW84, CC98, Cat99}, this cycle hierarchy underlies exit-path asymptotics~\cite{CC97} as well as large deviation estimates and optimal cooling schedules~\cite{Cat91, Cat92, Aze92, Tro96b, CC98, Cat99}.

Let $\beta_\cdot = (\beta_n)_{n \ge 1}$ be a nondecreasing sequence of nonnegative inverse temperatures, called a \textit{cooling schedule}, and consider a time-inhomogeneous Markov chain $(E^{\mN_0}, (X_n)_{n \in \mN_0}, \cB, \mP_{(\beta_\cdot)})$ on $E$ whose transition probabilities at step $n \ge 1$ are given by
\begin{equation}\lbeq{GSA-transitions}
\mP_{(\beta_\cdot)}(X_n = \tauvec \mid X_{n-1} = \sigmavec) = P_{\beta_n}(\sigmavec, \tauvec)
\end{equation}
for all $\sigmavec$ and $\tauvec$ in $E$. Such a process is called a \textit{generalized simulated annealing chain}~\cite{CC98, Cat99}.

Given a computational horizon $N \ge 1$ and an integer $r \ge 1$ dividing $N$, a \textit{piecewise constant triangular cooling schedule} with $r$ plateaus of equal length $N / r$ is a finite sequence of inverse temperatures $\beta^N = (\beta_n^N)_{1 \le n \le N}$ defined by
\begin{equation}\lbeq{piecewise-schedule}
\beta_n^N = \gamma_k \quad \text{for } k \frac{N}{r} < n \le (k + 1)\frac{N}{r}, \quad k = 0, 1, \dots, r - 1,
\end{equation}
where $0 < \gamma_0 < \gamma_1 < \dots < \gamma_{r-1}$, and both $r$ and $(\gamma_k)_{0 \le k \le r-1}$ may depend on $N$. We write $\mP_{(\beta^N)}$ when the first $N$ transitions in~\Rfeq{GSA-transitions} are governed by $\beta^N$.

\begin{theorem}[Universally robust cooling schedule~{\cite[Theorem~6.3]{CC98}}]\label{thm:GSA-universal}
For every nonempty finite state space $E$ and every $a$ in $(0, 1]$, there exists a constant $C > 0$ with the following property. Let $(P_\beta)_{\beta \in \Rp}$ be a family of transition matrices on $E$ satisfying Hypothesis $\mathrm{LDP}(a)$ with irreducible rate function $V$, virtual energy $U$, and difficulty $D = D(E, V) > 0$, and let $\eta > 0$, $\gamma_0 > 0$, and $\vep > 0$. For every sufficiently large integer $M$, if the cooling schedule $\beta^N$ in~\Rfeq{piecewise-schedule} is defined by
\begin{equation}\lbeq{universal-schedule}
\gamma_k = \gamma_0 \bigl(1 + (\log M)^{-1 - \vep}\bigr)^k, \qquad
r = \bigl\lfloor (\log M)^{1 + 2\vep} \bigr\rfloor, \qquad
N = M r,
\end{equation}
then the generalized simulated annealing chain satisfies
\begin{equation}\lbeq{thm63-bound-N}
\max_{\sigmavec \in E} \mP_{(\beta^N)}(U(X_N) \ge \eta \mid X_0 = \sigmavec) \le N^{-1/D} C^{1 + 1/D} (\log N)^{2(1 + \vep)(1 + 1/D)}.
\end{equation}
\end{theorem}

\begin{remark}\label{rem:GSA-remarks}
Assume that $D = D(E, V) > 0$.
\begin{enumerate}[(a)]
\item \textit{Fixed-temperature chains and triangular schedules.} By Theorem~5.1 of Cot and Catoni~\cite{CC98}, for each sufficiently small $\eta$ in $\{U(\sigmavec) : \sigmavec \in E \setminus \arg\min U\}$, running the time-homogeneous generalized Metropolis chain for $N$ steps at an optimally tuned constant inverse temperature $\beta(N)$ yields
\begin{equation}\lbeq{fixed-temp-rate}
\lim_{N \to \infty} -\frac{1}{\log N} \log \max_{\sigmavec \in E} \mP_{\beta(N)}(U(X_N) \ge \eta \mid X_0 = \sigmavec) = \frac{\eta}{H_1(V)}.
\end{equation}
Setting $\eta = \eta_{\min} = \min_{\sigmavec \in E \setminus \arg\min U} U(\sigmavec)$ gives the fixed-temperature ground-state convergence exponent $\eta_{\min} / H_1(V)$, which satisfies $\eta_{\min} / H_1(V) \le 1 / D$ by Definition~\ref{def:H1-difficulty}. Moreover, for any single infinite nondecreasing sequence $(\beta_n)_{n \ge 1}$, the uniform convergence exponent cannot exceed $\eta_{\min} / H_1(V)$~\cite{Cat91, Cat92, Cat99}; hence a triangular schedule $(\beta_n^N)_{1 \le n \le N}$ depending on $N$ is necessary whenever $\eta_{\min} / H_1(V) < 1 / D$ to attain the optimal exponent $1 / D$~\cite{Tro96b, Cat99}.
\item \textit{Fixed number of plateaus.} Unlike the schedule~\Rfeq{universal-schedule}, where $r$ grows with $N$ and no prior knowledge of the landscape constants is needed, a schedule with a fixed number of plateaus can be used when prior bounds $\bar{H} \ge H_1(V)$ and $0 < \underline{D} \le D$ are available. For $0 < \eta \le H_1(V) / D$ (with $\bar{H} > \eta \underline{D}$) and $\alpha > 0$, Cot and Catoni~\cite[Theorem~6.2]{CC98} show that taking $\gamma_k = \gamma_0(N) (\bar{H} / (\eta \underline{D}))^{k / r}$ in~\Rfeq{piecewise-schedule} with $r = \lceil \log(\bar{H} / (\eta \underline{D})) / \log(1 + \alpha) \rceil$ and suitably tuned $\gamma_0(N) \to \infty$ gives $\max_{\sigmavec \in E} \mP_{(\beta^N)}(U(X_N) \ge \eta \mid X_0 = \sigmavec) = O\bigl(N^{-1 / (D(1 + \alpha))} (\log N)^{(1 + 1/D) / (1 + \alpha)}\bigr)$ as $N \to \infty$ through multiples of $r$, yielding a convergence exponent arbitrarily close to $1 / D$ for small $\alpha$.
\end{enumerate}
\end{remark}

\section{The Digital Annealer's algorithm}\label{sec:DA}

The Digital Annealer (DA), developed by Fujitsu Laboratories, is a dedicated CMOS hardware architecture designed to solve fully connected QUBO problems, or equivalently ground-state search problems for Ising Hamiltonians~\cite{DA2019}. In order to accelerate exploration of the state space while updating at most one spin per iteration, the first-generation DA algorithm~\cite{DA2019} combines a parallel-trial spin-flip proposal with a heuristic escape mechanism known as a \textit{dynamic offset} (variants and subsequent generations also incorporate replica exchange~\cite{DA2019, DA3rd}). Following~\cite{DA2023}, we omit the dynamic offset and restrict our attention to the parallel-trial dynamics of the DA, which defines a Markov chain on the spin configuration space. As we mentioned in Section~\ref{sec:introduction}, here we formulate the algorithm for an arbitrary Hamiltonian $\cH \colon E \to \mR$ defined on $E = \{-1, 1\}^\Lambda$, where $\Lambda$ is a nonempty finite set of vertices.

\begin{figure}[t]
\centering
\includegraphics{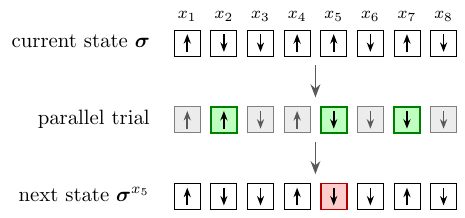}
\caption{One iteration of the DA algorithm on $\Lambda = \{x_1, \dots, x_8\}$. From the current state $\sigmavec$ (top row), independent parallel trials across $x$ in $\Lambda$ with probabilities $e^{-\beta(\Delta_x \cH(\sigmavec))^+}$ determine the eligible set $S = \{x_2, x_5, x_7\}$ (middle row, with candidate flips in green and ineligible spins in gray). Selecting a vertex uniformly at random from $S$ (here $x_5$) flips only its spin to yield $\sigmavec^{x_5}$ (bottom row, flipped spin in red); if $S = \vno$, the chain remains at $\sigmavec$.}
\label{fig:PDA}
\end{figure}

To describe the transition mechanism at inverse temperature $\beta$ in $\Rp$, suppose that the current state is $X_{n-1} = \sigmavec$ in $E$. A parallel trial is then performed across all vertices in $\Lambda$: each vertex $x$ in $\Lambda$ is independently declared eligible to flip its spin with the Metropolis probability
\begin{equation}
\exp\bigl(-\beta (\Delta_x \cH(\sigmavec))^+\bigr) = \min\Bigl\{\exp\bigl(-\beta \Delta_x \cH(\sigmavec)\bigr), \, 1\Bigr\}.
\end{equation}
Let $S$ be the random subset of $\Lambda$ consisting of the eligible vertices. If $S$ is nonempty, then a vertex $x$ in $S$ is chosen uniformly at random and the chain moves to the neighbor $X_n = \sigmavec^x$; if $S$ is empty, then the spin configuration remains unchanged, so that $X_n = \sigmavec$ (see Figure~\ref{fig:PDA}).

Accordingly, at each inverse temperature $\beta$ in $\Rp$, the transition matrix $\PDA_\beta$ of the Digital Annealer's algorithm on $E$ is given for all $\sigmavec$ and $\tauvec$ in $E$ by
\begin{equation}\lbeq{DA-trans}
\PDA_\beta(\sigmavec, \tauvec) =
\begin{cases}
\dpst \sum_{\substack{S \subseteq \Lambda \\ S \ni x}} \frac{1}{|S|} \prod_{y \in S} e^{-\beta (\Delta_y \cH(\sigmavec))^+} \prod_{y \in \Lambda \setminus S} \bigl(1 - e^{-\beta (\Delta_y \cH(\sigmavec))^+}\bigr) & \text{if } \tauvec = \sigmavec^x \text{ for some } x \in \Lambda, \\[20pt]
\dpst \prod_{y \in \Lambda} \bigl(1 - e^{-\beta (\Delta_y \cH(\sigmavec))^+}\bigr) & \text{if } \tauvec = \sigmavec, \\[12pt]
0 & \text{otherwise}.
\end{cases}
\end{equation}

In a previous study~\cite{DA2023} devoted to the Ising Hamiltonian~\Rfeq{Ising-Hamiltonian}, two properties of this dynamics were established. First, at each fixed inverse temperature $\beta > 0$, the unique invariant probability measure $\piDA_\beta$ of $\PDA_\beta$ differs in general from the Gibbs distribution $\piG_\beta$, defined at each $\sigmavec$ in $E$ by $\piG_\beta(\sigmavec) = Z_\beta^{-1} \exp(-\beta \cH(\sigmavec))$, with partition function $Z_\beta = \sum_{\tauvec \in E} \exp(-\beta \cH(\tauvec))$. For instance, $\piDA_\beta = \piG_\beta$ holds in the absence of pairwise interactions ($\Jvec = \zerovec$), whereas we have $\piDA_\beta \neq \piG_\beta$ in every nonconstant zero-field ferromagnetic model (where $\hvec = \zerovec$ and $\Jvec \neq \zerovec$, with $J_{x, y} \ge 0$ for all $x$ and $y$ in $\Lambda$). Second, for the time-inhomogeneous chain under a nondecreasing cooling schedule $\beta_\cdot = (\beta_n)_{n \ge 1}$ of positive inverse temperatures with $\lim_{n \to \infty} \beta_n = \infty$, Hajek's theorem~\cite{Haj88} characterizes asymptotic convergence to $\GS$: when $\cH$ has at least one nonglobal local minimum (in the sense of~\cite{Haj88}), the relation $\lim_{n \to \infty} \mP_{(\beta_\cdot)}(X_n \in \GS \mid X_0 = \sigmavec) = 1$ holds for all $\sigmavec$ in $E$ if and only if $\sum_{n=1}^{\infty} e^{-\beta_n \gamma^\ast} = \infty$, where $\gamma^\ast > 0$ is the depth of the deepest such local minimum.

However, this asymptotic criterion excludes cooling schedules that grow faster than logarithmically, requiring $c \ge \gamma^\ast$ for schedules of the form $\beta_n = c^{-1} \log(n + 1)$, and provides no finite-time convergence bounds. Moreover, the analysis in~\cite{DA2023} left open the analytical form of $\piDA_\beta$, its zero-temperature limit on $\GS$, and conditions for the reversibility of $\PDA_\beta$.

\subsection{Large deviation principle, virtual energy, and cooling schedules}\label{sec:DA-LDP}

In this subsection, we show that for an arbitrary Hamiltonian $\cH \colon E \to \mR$ and each $\beta_0 > 0$, the family of transition matrices $(\PDA_\beta)_{\beta \ge \beta_0}$ defined in~\Rfeq{DA-trans} satisfies Hypothesis $\mathrm{LDP}(a_{\sss\mathrm{DA}})$ with an irreducible rate function induced by $\cH$. Using this property, we determine the virtual energy $\UDA$ and establish finite-horizon ground-state convergence under piecewise constant triangular cooling schedules. It is worth mentioning that bounding $\beta$ away from $0$ is necessary in general, just as in the classical single-spin-flip Metropolis dynamics. Indeed, at any strict local minimum $\sigmavec$ of $\cH$ (where $\Delta_y \cH(\sigmavec) > 0$ holds for all $y$ in $\Lambda$), the entry $\PDA_\beta(\sigmavec, \sigmavec)$ tends to $1$ as $\beta \to \infty$, which forces the rate function to vanish at $(\sigmavec, \sigmavec)$ (see Remark~\ref{rem:LDP-remarks}). On the other hand, at $\beta = 0$ every vertex is declared eligible to flip with probability $1$, so $\PDA_\beta(\sigmavec, \sigmavec) \to \PDA_0(\sigmavec, \sigmavec) = 0$ as $\beta \downarrow 0$, and therefore the uniform lower bound in~\Rfeq{LDPa} cannot hold down to $\beta = 0$.

\begin{proposition}\label{prop:DA-LDP}
Given a Hamiltonian $\cH \colon E \to \mR$, let $\VDA \colon E \times E \to \Rp \cup \{\infty\}$ be the communication cost function defined for all $\sigmavec$ and $\tauvec$ in $E$ by
\begin{equation}\lbeq{DA-rate}
\VDA(\sigmavec, \tauvec) =
\begin{cases}
(\Delta_x \cH(\sigmavec))^+ & \text{if } \tauvec = \sigmavec^x \text{ for some } x \in \Lambda, \\
0 & \text{if } \tauvec = \sigmavec \text{ and } \min_{y \in \Lambda} \Delta_y \cH(\sigmavec) > 0, \\
\infty & \text{otherwise}.
\end{cases}
\end{equation}
Then the following statements hold:
\begin{enumerate}[(i)]
\item For all distinct configurations $\sigmavec$ and $\tauvec$ in $E$ and all $\beta$ in $\Rp$, we have
\begin{equation}\lbeq{DA-offdiag-LDP}
\frac{1}{|\Lambda|} \exp\bigl(-\beta \VDA(\sigmavec, \tauvec)\bigr) \le \PDA_\beta(\sigmavec, \tauvec) \le \exp\bigl(-\beta \VDA(\sigmavec, \tauvec)\bigr).
\end{equation}
\item For each fixed $\beta_0 > 0$, the family $(\PDA_\beta)_{\beta \ge \beta_0}$ satisfies Hypothesis $\mathrm{LDP}(a_{\sss\mathrm{DA}})$ on $E$ with rate function $\VDA$ and constant $a_{\sss\mathrm{DA}}$ in $(0, 1]$ given by
\begin{equation}\lbeq{DA-constant-a}
a_{\sss\mathrm{DA}} = \min\Bigl\{\frac{1}{|\Lambda|}, \, \bigl(1 - e^{-\beta_0 \Delta_{\min}}\bigr)^{|\Lambda|}\Bigr\},
\end{equation}
where $\Delta_{\min} = \inf\bigl\{\Delta_y \cH(\sigmavec) : \sigmavec \in E, \, y \in \Lambda, \, \Delta_y \cH(\sigmavec) > 0\bigr\}$.
\end{enumerate}
In addition, $\VDA$ is irreducible and is induced by $\cH$.
\end{proposition}

\begin{proof}
(i) Let $\sigmavec$ and $\tauvec$ be distinct configurations in $E$, and let $\beta$ belong to $\Rp$. First suppose that $\tauvec \notin N(\sigmavec)$. By~\Rfeq{DA-trans} and~\Rfeq{DA-rate}, we have $\PDA_\beta(\sigmavec, \tauvec) = 0$ and $\VDA(\sigmavec, \tauvec) = \infty$, and so~\Rfeq{DA-offdiag-LDP} holds under the convention that $\exp(-\beta \VDA(\sigmavec, \tauvec)) = 0$ whenever $\VDA(\sigmavec, \tauvec) = \infty$. Next suppose that $\tauvec = \sigmavec^x$ for some $x$ in $\Lambda$. Factoring $e^{-\beta (\Delta_x \cH(\sigmavec))^+}$ out of~\Rfeq{DA-trans}, we find
\begin{equation}\lbeq{DA-factored}
\PDA_\beta(\sigmavec, \sigmavec^x) = e^{-\beta (\Delta_x \cH(\sigmavec))^+} \sum_{S \subseteq \Lambda \setminus \{x\}} \frac{1}{|S| + 1} \prod_{y \in S} e^{-\beta (\Delta_y \cH(\sigmavec))^+} \prod_{y \in \Lambda \setminus (S \cup \{x\})} \bigl(1 - e^{-\beta (\Delta_y \cH(\sigmavec))^+}\bigr).
\end{equation}
Since $|\Lambda|^{-1} \le {1}/{(|S| + 1)} \le 1$ for every subset $S$ of $\Lambda \setminus \{x\}$ and the product weights sum to $1$ as $S$ ranges over the subsets of $\Lambda \setminus \{x\}$, it follows from~\Rfeq{DA-rate} that $|\Lambda|^{-1} \exp\bigl(-\beta \VDA(\sigmavec, \sigmavec^x)\bigr) \le \PDA_\beta(\sigmavec, \sigmavec^x) \le \exp\bigl(-\beta \VDA(\sigmavec, \sigmavec^x)\bigr)$. Combining these two cases establishes~\Rfeq{DA-offdiag-LDP}.

(ii) Because $E$ and $\Lambda$ are finite, $\Delta_{\min}$ takes a value in $(0, \infty]$ (with $\Delta_{\min} = \infty$ when $\cH$ is constant), and hence $a_{\sss\mathrm{DA}}$ in~\Rfeq{DA-constant-a} belongs to $(0, 1]$ for each $\beta_0 > 0$. Fix $\beta_0 > 0$ and $\beta \ge \beta_0$. For all distinct $\sigmavec$ and $\tauvec$ in $E$, combining~\Rfeq{DA-offdiag-LDP} with the inequalities $a_{\sss\mathrm{DA}} \le |\Lambda|^{-1} \le 1 \le a_{\sss\mathrm{DA}}^{-1}$ yields~\Rfeq{LDPa}. Now consider the diagonal case, where $\tauvec = \sigmavec$. If $\min_{y \in \Lambda} \Delta_y \cH(\sigmavec) \le 0$, then $(\Delta_y \cH(\sigmavec))^+ = 0$ for some $y$ in $\Lambda$; consequently, we have $\PDA_\beta(\sigmavec, \sigmavec) = 0$ and $\VDA(\sigmavec, \sigmavec) = \infty$, and so~\Rfeq{LDPa} holds. If instead $\min_{y \in \Lambda} \Delta_y \cH(\sigmavec) > 0$, then $\VDA(\sigmavec, \sigmavec) = 0$, and $(\Delta_y \cH(\sigmavec))^+ = \Delta_y \cH(\sigmavec) \ge \Delta_{\min} > 0$ for each $y$ in $\Lambda$. It then follows from~\Rfeq{DA-trans} that $a_{\sss\mathrm{DA}} \le \bigl(1 - e^{-\beta_0 \Delta_{\min}}\bigr)^{|\Lambda|} \le \PDA_\beta(\sigmavec, \sigmavec) \le 1 \le a_{\sss\mathrm{DA}}^{-1}$, which shows that~\Rfeq{LDPa} holds on the diagonal as well. Combining the off-diagonal and diagonal cases shows that $(\PDA_\beta)_{\beta \ge \beta_0}$ satisfies Hypothesis $\mathrm{LDP}(a_{\sss\mathrm{DA}})$.

To see that $\VDA$ is irreducible, note that by~\Rfeq{DA-rate} the relation $\VDA(\etavec, \etavec^x) < \infty$ holds for every $\etavec$ in $E$ and every $x$ in $\Lambda$. Consequently, any two distinct configurations $\sigmavec$ and $\tauvec$ in $E$ are connected by a finite-cost path obtained by flipping the spins at the vertices in $\{x \in \Lambda : \sigma_x \neq \tau_x\}$ one at a time; for $\tauvec = \sigmavec$, the configuration $\sigmavec$ is connected to itself by the two-step path $(\sigmavec, \sigmavec^x, \sigmavec)$ for any choice of $x$ in $\Lambda$. Hence $\VDA$ is irreducible.

Finally, to see that $\VDA$ is induced by $\cH$, note that for all distinct $\sigmavec$ and $\tauvec$ in $E$ we have $\VDA(\sigmavec, \tauvec) < \infty$ if and only if $\tauvec$ belongs to $N(\sigmavec)$, a condition that is symmetric in $\sigmavec$ and $\tauvec$. When $\tauvec = \sigmavec^x$ for some $x$ in $\Lambda$, we also have
\begin{equation}\lbeq{DA-V-induced}
\cH(\sigmavec) + \VDA(\sigmavec, \sigmavec^x) = \cH(\sigmavec) + \bigl(\cH(\sigmavec^x) - \cH(\sigmavec)\bigr)^+ = \max\{\cH(\sigmavec), \cH(\sigmavec^x)\} = \cH(\sigmavec^x) + \VDA(\sigmavec^x, \sigmavec).
\end{equation}
It follows that $\VDA$ satisfies~\Rfeq{V-induced} and hence is induced by $\cH$.
\end{proof}

Proposition~\ref{prop:DA-LDP} and the weak reversibility criterion~\Rfeq{weak-rev}--\Rfeq{V-induced} provide us with an explicit expression for the virtual energy $\UDA$. Moreover, for each $\beta$ in $\Rp$, the off-diagonal lower bound in Proposition~\ref{prop:DA-LDP}(i) ensures that $\PDA_\beta$ assigns strictly positive probability to every single-spin flip and is therefore irreducible on $E$, admitting a unique invariant probability measure $\piDA_\beta$ given by the Freidlin--Wentzell graphical representation~\Rfeq{mu-beta-graph}. Applying Lemma~\ref{lem:gibbs} to $\piDA_\beta$ via Proposition~\ref{prop:DA-LDP}(ii) and Remark~\ref{rem:LDP-remarks} would restrict $\beta$ to $[\beta_0, \infty)$ and produce a constant $b$ depending on $|\Lambda|$ and $a_{\sss\mathrm{DA}}$ (and hence on $\beta_0$ and $\Delta_{\min}$). Instead, applying the off-diagonal bounds of Proposition~\ref{prop:DA-LDP}(i) directly to~\Rfeq{mu-beta-graph} yields uniform exponential bounds on $\piDA_\beta$ for all $\beta$ in $\Rp$ with a constant $b$ depending only on $|\Lambda|$. In particular, $\piDA_\beta$ concentrates on the ground-state set $\GS$ as $\beta \to \infty$, even though it does not in general coincide with the Gibbs distribution $\piG_\beta$~\cite{DA2023}.

\begin{proposition}\label{prop:DA-virtual-energy}
For each Hamiltonian $\cH \colon E \to \mR$, the virtual energy $\UDA \colon E \to \Rp$ associated with $(E, \VDA)$ satisfies
\begin{equation}\lbeq{UDA-H}
\UDA(\sigmavec) = \cH(\sigmavec) - \min_{\tauvec \in E} \cH(\tauvec)
\end{equation}
for each $\sigmavec$ in $E$, and hence
\begin{equation}
\arg\min \UDA = \GS.
\end{equation}
In addition, there exists a constant $b$ in $(0, 1]$, depending only on $|\Lambda|$, such that the unique invariant probability measure $\piDA_\beta$ of $\PDA_\beta$ satisfies the inequalities
\begin{equation}\lbeq{piDA-gibbs-bound}
b \exp\bigl(-\beta \UDA(\sigmavec)\bigr) \le \piDA_\beta(\sigmavec) \le b^{-1} \exp\bigl(-\beta \UDA(\sigmavec)\bigr)
\end{equation}
for each $\sigmavec$ in $E$ and each $\beta$ in $\Rp$. Consequently, we have $\lim_{\beta \to \infty} \piDA_\beta(\GS) = 1$.
\end{proposition}

\begin{proof}
By Proposition~\ref{prop:DA-LDP}, the rate function $\VDA$ is irreducible and is induced by $\cH$, so the weak reversibility criterion~\Rfeq{weak-rev}--\Rfeq{V-induced} yields~\Rfeq{UDA-H}, from which the identity $\arg\min \UDA = \GS$ follows.

For each $\sigmavec$ in $E$, set $G_{\sss\mathrm{f}}(\sigmavec) = \{g \in G(\{\sigmavec\}) : \VDA(g) < \infty\}$, which is nonempty by the irreducibility of $\VDA$. Fix $\sigmavec$ in $E$. By Definition~\ref{def:W-graphs}, every oriented graph $g$ in $G(\{\sigmavec\})$ contains no loop, has no arrow starting at $\sigmavec$, and assigns to each of the $|E| - 1$ configurations $\etavec$ in $E \setminus \{\sigmavec\}$ a unique outgoing arrow $(\etavec, \xivec)$ with $\xivec \neq \etavec$. In particular, if $g$ belongs to $G_{\sss\mathrm{f}}(\sigmavec)$, then every arrow $(\etavec, \xivec)$ in $g$ has $\VDA(\etavec, \xivec) < \infty$, and therefore satisfies $\xivec \in N(\etavec)$ by~\Rfeq{DA-rate} and $\VDA(\etavec, \xivec) = \max\{\cH(\etavec), \cH(\xivec)\} - \cH(\etavec)$ by~\Rfeq{DA-V-induced}. Summing over the $|E| - 1$ arrows of $g$ gives
\begin{equation}\lbeq{VDA-graph-decomp}
\VDA(g) - \cH(\sigmavec) = \sum_{(\etavec, \xivec) \in g} \VDA(\etavec, \xivec) - \cH(\sigmavec) = \sum_{(\etavec, \xivec) \in g} \max\{\cH(\etavec), \cH(\xivec)\} - \sum_{\etavec \in E} \cH(\etavec),
\end{equation}
where the rightmost expression depends only on the underlying set of undirected edges of $g$.

For each $\tauvec$ in $E \setminus \{\sigmavec\}$ and each $g$ in $G_{\sss\mathrm{f}}(\sigmavec)$, reversing the orientation of every arrow along the unique directed path in $g$ from $\tauvec$ to $\sigmavec$ produces an oriented graph $g'$ in $G(\{\tauvec\})$ with the same underlying set of undirected edges as $g$. Because the relation $\xivec \in N(\etavec)$ is symmetric in $\etavec$ and $\xivec$, the graph $g'$ belongs to $G_{\sss\mathrm{f}}(\tauvec)$ and satisfies $\VDA(g') - \cH(\tauvec) = \VDA(g) - \cH(\sigmavec)$ by~\Rfeq{VDA-graph-decomp}. Moreover, the map $g \mapsto g'$ is a bijection from $G_{\sss\mathrm{f}}(\sigmavec)$ onto $G_{\sss\mathrm{f}}(\tauvec)$, since reversing the unique directed path in $g'$ from $\sigmavec$ to $\tauvec$ recovers $g$. Thus, for each $\beta$ in $\Rp$, the positive quantity
\begin{equation}
c_\beta = \sum_{g \in G_{\sss\mathrm{f}}(\sigmavec)} \exp\bigl(-\beta \bigl(\VDA(g) - \cH(\sigmavec)\bigr)\bigr)
\end{equation}
does not depend on $\sigmavec$ in $E$.

Now fix $\beta$ in $\Rp$. For each $\tauvec$ in $E$, every graph $g$ in $G(\{\tauvec\}) \setminus G_{\sss\mathrm{f}}(\tauvec)$ contains an arrow $(\etavec, \xivec)$ with $\xivec \neq \etavec$ and $\VDA(\etavec, \xivec) = \infty$, so $\PDA_\beta(\etavec, \xivec) = 0$ by~\Rfeq{DA-offdiag-LDP} and hence $\PDA_\beta(g) = 0$ by~\Rfeq{pV-graph}. Multiplying the off-diagonal bounds~\Rfeq{DA-offdiag-LDP} over the $|E| - 1$ arrows of each $g$ in $G_{\sss\mathrm{f}}(\tauvec)$ gives $|\Lambda|^{-(|E| - 1)} \exp(-\beta \VDA(g)) \le \PDA_\beta(g) \le \exp(-\beta \VDA(g))$, and summing over $g$ in $G(\{\tauvec\})$ yields
\begin{equation}
|\Lambda|^{-(|E| - 1)} c_\beta e^{-\beta \cH(\tauvec)} \le \sum_{g \in G(\{\tauvec\})} \PDA_\beta(g) \le c_\beta e^{-\beta \cH(\tauvec)}
\end{equation}
for every $\tauvec$ in $E$. For each $\sigmavec$ in $E$, substituting these bounds into the numerator and denominator of~\Rfeq{mu-beta-graph}, canceling $c_\beta$, and rewriting $\cH$ in terms of $\UDA$ via~\Rfeq{UDA-H}, we obtain
\begin{equation}
|\Lambda|^{-(|E| - 1)} \frac{\exp\bigl(-\beta \UDA(\sigmavec)\bigr)}{\tilde{Z}_\beta} \le \piDA_\beta(\sigmavec) \le |\Lambda|^{|E| - 1} \frac{\exp\bigl(-\beta \UDA(\sigmavec)\bigr)}{\tilde{Z}_\beta},
\end{equation}
where $\tilde{Z}_\beta = \sum_{\tauvec \in E} \exp(-\beta \UDA(\tauvec))$. Since $\min_{\tauvec \in E} \UDA(\tauvec) = 0$, we have $1 \le \tilde{Z}_\beta \le |E| = 2^{|\Lambda|}$. Setting $b = 2^{-|\Lambda|} |\Lambda|^{-(2^{|\Lambda|} - 1)}$ in $(0, 1]$, which depends only on $|\Lambda|$, and noting that $|\Lambda|^{|E| - 1} \le b^{-1}$, we obtain~\Rfeq{piDA-gibbs-bound} for all $\sigmavec$ in $E$ and all $\beta$ in $\Rp$. Finally, for every $\sigmavec$ in $E \setminus \GS$, we have $\UDA(\sigmavec) > 0$, so the upper bound in~\Rfeq{piDA-gibbs-bound} gives $\lim_{\beta \to \infty} \piDA_\beta(\sigmavec) = 0$, and the finiteness of $E$ yields $\lim_{\beta \to \infty} \piDA_\beta(\GS) = 1$.
\end{proof}

By~\Rfeq{DA-rate} and Proposition~\ref{prop:DA-virtual-energy}, the DA algorithm and the classical single-spin-flip Metropolis dynamics on $E$ have the same off-diagonal communication costs and virtual energy $\cH - \min \cH$. Although their diagonal costs may differ, omitting self-transitions from any path between distinct configurations does not increase its elevation with respect to $\UDA$. On the diagonal, the elevation from each $\sigmavec$ in $E$ to itself equals $\UDA(\sigmavec)$ under both dynamics (attained by $(\sigmavec, \sigmavec)$ when $\min_{y \in \Lambda} \Delta_y \cH(\sigmavec) > 0$, and by $(\sigmavec, \sigmavec^y, \sigmavec)$ for any $y$ in $\Lambda$ with $\Delta_y \cH(\sigmavec) \le 0$). Consequently, the elevation function $H_{\UDA}$ defined by~\Rfeq{elevation-fn} coincides with that of the Metropolis dynamics; when $\cH$ is nonconstant, both dynamics share the landscape constants $H_1(\VDA)$ and $D(E, \VDA)$.

\begin{figure}[t]
\centering
\begin{minipage}[t]{0.485\textwidth}
  \centering
  \includegraphics[width=\linewidth]{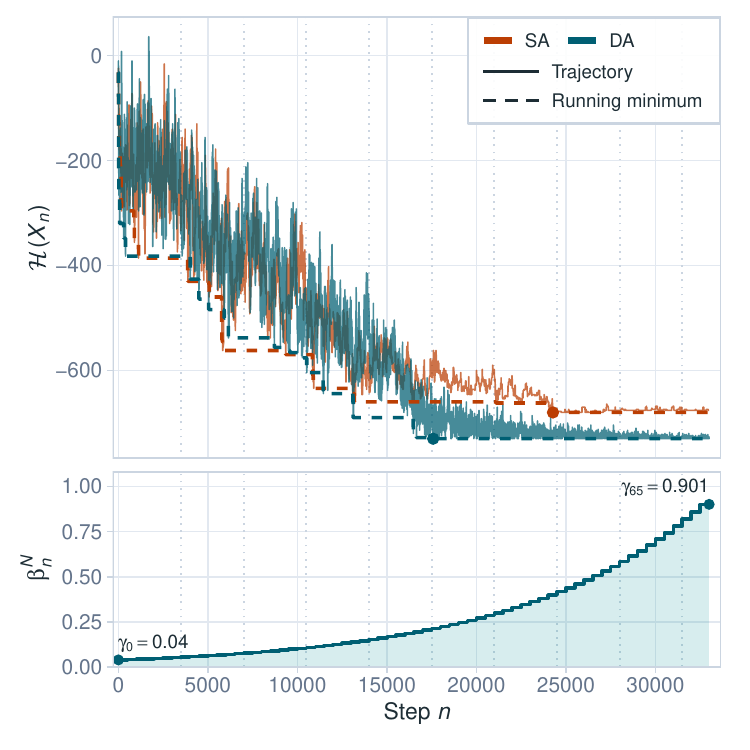}\\[2pt]
  {\small (a)}
\end{minipage}\hfill
\begin{minipage}[t]{0.485\textwidth}
  \centering
  \includegraphics[width=\linewidth]{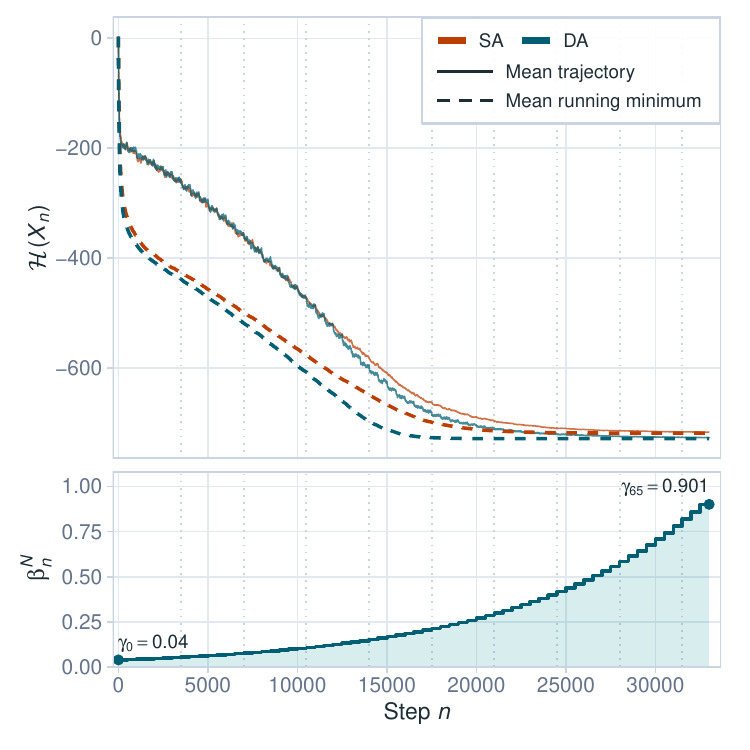}\\[2pt]
  {\small (b)}
\end{minipage}
\caption{Comparison of classical Metropolis simulated annealing (SA) and the DA algorithm under the universally robust cooling schedule~\Rfeq{universal-schedule} for a single realization of the zero-field Ising Hamiltonian~\Rfeq{Ising-Hamiltonian} on $|\Lambda| = 100$ vertices, with symmetric couplings $J_{x, y} = J_{y, x}$ drawn independently and uniformly from $\{-1, 1\}$ over all unordered pairs $\{x, y\}$ of distinct vertices. With $M = 500$, $\gamma_0 = 0.04$, and $\vep = 0.65$, the schedule $\beta^N$ (bottom panels) has $r = 66$ plateaus, horizon $N = 33{,}000$, and final inverse temperature $\gamma_{65} \approx 0.901$. (a)~A single run of each chain from a shared initial configuration $X_0$ drawn uniformly from $E$, showing $\cH(X_n)$ (solid) and the running minimum $\min_{0 \le m \le n} \cH(X_m)$ (dashed), with dots marking the first step at which each run attains its minimum; the minimum and terminal ($n = N$) energies are $-680$ and $-676$ for SA, whereas DA attains $-730$ for both. (b)~Sample means of $\cH(X_n)$ and of the running minimum over $500$ runs of each chain from shared initial configurations drawn independently and uniformly from $E$; the mean minimum and mean terminal energies are $-718.5$ and $-716.4$ for SA, compared with $-728.5$ and $-726.5$ for DA.}
\label{fig:DA-universal}
\end{figure}

Suppose now that $D(E, \VDA) > 0$. For every initial inverse temperature $\gamma_0 > 0$, Proposition~\ref{prop:DA-LDP}(ii) (with $\beta_0 = \gamma_0$) implies that $(\PDA_\beta)_{\beta \ge \gamma_0}$ satisfies Hypothesis $\mathrm{LDP}(a_{\sss\mathrm{DA}})$, and the Metropolis transition matrices on $[\gamma_0, \infty)$ likewise satisfy Hypothesis $\mathrm{LDP}(a)$ for some $a$ in $(0, 1]$. By Remark~\ref{rem:LDP-remarks}, Theorem~\ref{thm:GSA-universal} applies to both the DA algorithm and classical Metropolis simulated annealing (SA) under the universally robust schedule~\Rfeq{universal-schedule}. In particular, choosing $\eta$ in $\bigl(0, \min_{\tauvec \in E \setminus \GS} \UDA(\tauvec)\bigr]$, we obtain from~\Rfeq{thm63-bound-N} an upper bound on $\max_{\sigmavec \in E} \mP_{(\beta^N)}(X_N \notin \GS \mid X_0 = \sigmavec)$ for each chain with the same optimal polynomial decay exponent $1 / D(E, \VDA)$. At each inverse temperature $\beta$ in $\Rp$, however, the off-diagonal Metropolis transition probabilities coincide with the lower bound in~\Rfeq{DA-offdiag-LDP}, whereas parallel trials in the DA algorithm increase the spin-flip probabilities by up to a factor of $|\Lambda|$ and reduce stagnation at low temperatures. Figure~\ref{fig:DA-universal} illustrates this effect over a finite horizon under the schedule~\Rfeq{universal-schedule}.

\subsection{Invariant measure and reversibility}\label{sec:DA-invariant-rev}

In this subsection, we derive an analytical expression for the invariant probability measure $\piDA_\beta$ of the DA algorithm as a deformed Gibbs measure. We then determine its zero-temperature limit on the set of ground states and characterize the reversibility of $\PDA_\beta$.

Let $\sigmavec$ be a configuration in $E$, let $x$ be a vertex in $\Lambda$, and let $\beta$ belong to $\Rp$. We write the transition probability from $\sigmavec$ to its neighbor $\sigmavec^x$ as
\begin{equation}\lbeq{DA-R-factor}
\PDA_\beta(\sigmavec, \sigmavec^x) = R_\beta(\sigmavec, \sigmavec^x) e^{-\beta (\Delta_x \cH(\sigmavec))^+},
\end{equation}
where the prefactor $R_\beta(\sigmavec, \sigmavec^x)$ is given by the sum over $S \subseteq \Lambda \setminus \{x\}$ in~\Rfeq{DA-factored} and, by Proposition~\ref{prop:DA-LDP}(i), satisfies
\begin{equation}\lbeq{R-beta-bounds}
\frac{1}{|\Lambda|} \le R_\beta(\sigmavec, \sigmavec^x) \le 1.
\end{equation}

Let $\mathcal{E} = \{\{\etavec, \xivec\} \subseteq E : \xivec \in N(\etavec)\}$ be the set of undirected edges of the $|\Lambda|$-dimensional hypercube $E = \{-1, 1\}^\Lambda$, and let $\cT(E)$ be the collection of all undirected spanning trees of the hypercube graph $(E, \mathcal{E})$. For each undirected spanning tree $T$ in $\cT(E)$ and each configuration $\sigmavec$ in $E$, we obtain an oriented spanning tree $g_T(\sigmavec)$ in $G(\{\sigmavec\})$ by orienting every edge of $T$ along the unique path in $T$ toward the root $\sigmavec$.

We define the symmetric barrier weight $M(T)$ of each tree $T$ in $\cT(E)$ and the minimum barrier $M^\ast$ by
\begin{equation}\lbeq{MT-def}
M(T) = \sum_{\{\etavec, \xivec\} \in T} \max\{\cH(\etavec), \cH(\xivec)\}, \qquad M^\ast = \min_{T \in \cT(E)} M(T),
\end{equation}
and we denote the set of minimum-barrier undirected spanning trees by
\begin{equation}\lbeq{Tstar-def}
\cT^\ast(E) = \bigl\{T \in \cT(E) : M(T) = M^\ast\bigr\}.
\end{equation}

\begin{theorem}\label{thm:w-beta-exact}
For each Hamiltonian $\cH \colon E \to \mR$ and each inverse temperature $\beta$ in $\Rp$, the unique invariant probability measure $\piDA_\beta$ of $\PDA_\beta$ is given at each $\sigmavec$ in $E$ by
\begin{equation}\lbeq{deformed-Gibbs}
\piDA_\beta(\sigmavec) = \frac{w_\beta(\sigmavec) e^{-\beta \cH(\sigmavec)}}{\sum_{\tauvec \in E} w_\beta(\tauvec) e^{-\beta \cH(\tauvec)}},
\end{equation}
where the pre-exponential weight $w_\beta(\sigmavec)$ is defined by
\begin{equation}\lbeq{w-beta-formula}
w_\beta(\sigmavec) = \sum_{T \in \cT(E)} \biggl(\prod_{(\etavec, \xivec) \in g_T(\sigmavec)} R_\beta(\etavec, \xivec)\biggr) \exp\bigl(-\beta (M(T) - M^\ast)\bigr).
\end{equation}
In addition, the weight $w_\beta(\sigmavec)$ satisfies the uniform bounds
\begin{equation}\lbeq{w-beta-bounds}
\frac{|\cT^\ast(E)|}{|\Lambda|^{|E| - 1}} \le w_\beta(\sigmavec) \le |\cT(E)|
\end{equation}
for all $\sigmavec$ in $E$ and all $\beta$ in $\Rp$.
\end{theorem}

\begin{proof}
Let $\beta$ belong to $\Rp$, and let $\sigmavec$ be a configuration in $E$. By~\Rfeq{DA-rate} and Proposition~\ref{prop:DA-LDP}(i), for all distinct $\etavec$ and $\xivec$ in $E$ the conditions $\PDA_\beta(\etavec, \xivec) > 0$, $\VDA(\etavec, \xivec) < \infty$, and $\{\etavec, \xivec\} \in \mathcal{E}$ are equivalent. By Definition~\ref{def:W-graphs}, every $g$ in $G(\{\sigmavec\})$ contains no loop and consists of $|E| - 1$ arrows with a unique directed path from each configuration in $E \setminus \{\sigmavec\}$ to $\sigmavec$. In view of~\Rfeq{pV-graph}, disregarding arrow orientations shows that $T \mapsto g_T(\sigmavec)$ is a bijection from $\cT(E)$ onto $\{g \in G(\{\sigmavec\}) : \PDA_\beta(g) > 0\} = \{g \in G(\{\sigmavec\}) : \VDA(g) < \infty\}$.

For each $T$ in $\cT(E)$, every arrow $(\etavec, \xivec)$ in $g_T(\sigmavec)$ satisfies $\xivec \in N(\etavec)$, so~\Rfeq{DA-rate} and~\Rfeq{DA-R-factor} give $\PDA_\beta(\etavec, \xivec) = R_\beta(\etavec, \xivec) e^{-\beta \VDA(\etavec, \xivec)}$. Moreover, since $\VDA(g_T(\sigmavec)) < \infty$ and $g_T(\sigmavec)$ assigns a unique orientation to each edge of $T$, equations~\Rfeq{VDA-graph-decomp} and~\Rfeq{MT-def} yield $\VDA(g_T(\sigmavec)) = M(T) + \cH(\sigmavec) - \sum_{\etavec \in E} \cH(\etavec)$. By~\Rfeq{pV-graph} and~\Rfeq{w-beta-formula}, we therefore obtain
\begin{align}
\sum_{g \in G(\{\sigmavec\})} \PDA_\beta(g)
&= \sum_{T \in \cT(E)} \biggl(\prod_{(\etavec, \xivec) \in g_T(\sigmavec)} R_\beta(\etavec, \xivec)\biggr) e^{-\beta \VDA(g_T(\sigmavec))} \nn \\
&= \exp\biggl(\beta \sum_{\etavec \in E} \cH(\etavec) - \beta M^\ast\biggr) w_\beta(\sigmavec) e^{-\beta \cH(\sigmavec)}.
\end{align}
Since this identity holds for each $\sigmavec$ in $E$, substituting it into the numerator and denominator of~\Rfeq{mu-beta-graph} and canceling the common factor $\exp\bigl(\beta \sum_{\etavec \in E} \cH(\etavec) - \beta M^\ast\bigr)$ yields~\Rfeq{deformed-Gibbs}. Finally, for every $T$ in $\cT(E)$, each of the $|E| - 1$ arrows $(\etavec, \xivec)$ of $g_T(\sigmavec)$ satisfies $|\Lambda|^{-1} \le R_\beta(\etavec, \xivec) \le 1$ by~\Rfeq{R-beta-bounds}, and we have $M(T) \ge M^\ast$, with equality when $T$ belongs to $\cT^\ast(E)$. Applying these bounds in~\Rfeq{w-beta-formula} establishes~\Rfeq{w-beta-bounds}.
\end{proof}

\begin{corollary}\label{cor:w-infty}
For $\etavec$ in $E$, let $d(\etavec)$ be the number of neighbors of $\etavec$ with energy less than or equal to $\cH(\etavec)$. For each $\etavec$ in $E$ and each $x$ in $\Lambda$, the limit $R_\infty(\etavec, \etavec^x) = \lim_{\beta \to \infty} R_\beta(\etavec, \etavec^x)$ exists and is given by
\begin{equation}\lbeq{R-infty}
R_\infty(\etavec, \etavec^x) =
\begin{cases}
1 / d(\etavec) & \text{if } \Delta_x \cH(\etavec) \le 0, \\
1 / (d(\etavec) + 1) & \text{if } \Delta_x \cH(\etavec) > 0.
\end{cases}
\end{equation}
Thus, for each $\sigmavec$ in $E$, the weight $w_\beta(\sigmavec)$ converges as $\beta \to \infty$ to
\begin{equation}\lbeq{w-infty-formula}
w_\infty(\sigmavec) = \sum_{T \in \cT^\ast(E)} \prod_{(\etavec, \xivec) \in g_T(\sigmavec)} R_\infty(\etavec, \xivec),
\end{equation}
which satisfies $|\cT^\ast(E)| / |\Lambda|^{|E| - 1} \le w_\infty(\sigmavec) \le |\cT^\ast(E)|$. As $\beta \to \infty$, the invariant probability measure $\piDA_\beta$ therefore converges to a probability measure $\piDA_\infty$ supported on $\GS$, with
\begin{equation}\lbeq{piDA-infty}
\lim_{\beta \to \infty} \piDA_\beta(\sigmavec) = \piDA_\infty(\sigmavec) = \frac{w_\infty(\sigmavec)}{\sum_{\tauvec \in \GS} w_\infty(\tauvec)} \ind{\sigmavec \in \GS}
\end{equation}
for each $\sigmavec$ in $E$.
\end{corollary}

\begin{proof}
Fix a configuration $\etavec$ in $E$ and a vertex $x$ in $\Lambda$. For each $y$ in $\Lambda$, the factor $e^{-\beta (\Delta_y \cH(\etavec))^+}$ equals $1$ for all $\beta$ in $\Rp$ if $\Delta_y \cH(\etavec) \le 0$, and converges to $0$ as $\beta \to \infty$ if $\Delta_y \cH(\etavec) > 0$. Consequently, as $\beta \to \infty$ in the sum representation of $R_\beta(\etavec, \etavec^x)$ from~\Rfeq{DA-factored} and~\Rfeq{DA-R-factor}, only the summand with $S = \{y \in \Lambda \setminus \{x\} : \Delta_y \cH(\etavec) \le 0\}$ has a nonzero limit, namely $1 / (|S| + 1)$. Since $d(\etavec) = |\{y \in \Lambda : \Delta_y \cH(\etavec) \le 0\}|$, we have $|S| = d(\etavec) - 1$ if $\Delta_x \cH(\etavec) \le 0$ and $|S| = d(\etavec)$ if $\Delta_x \cH(\etavec) > 0$, from which~\Rfeq{R-infty} follows.

Next, fix $\sigmavec$ in $E$. In~\Rfeq{w-beta-formula}, we have $M(T) - M^\ast = 0$ for each $T$ in $\cT^\ast(E)$ and $M(T) - M^\ast > 0$ for each $T$ in $\cT(E) \setminus \cT^\ast(E)$, so applying~\Rfeq{R-infty} and letting $\beta \to \infty$ gives~\Rfeq{w-infty-formula}. For each $T$ in $\cT^\ast(E)$, passing to the limit in~\Rfeq{R-beta-bounds} shows that each of the $|E| - 1$ arrows $(\etavec, \xivec)$ of $g_T(\sigmavec)$ satisfies $|\Lambda|^{-1} \le R_\infty(\etavec, \xivec) \le 1$, and we obtain $|\cT^\ast(E)| / |\Lambda|^{|E| - 1} \le w_\infty(\sigmavec) \le |\cT^\ast(E)|$ from~\Rfeq{w-infty-formula}. Finally, by Proposition~\ref{prop:DA-virtual-energy}, we may replace $\cH$ with $\UDA$ in~\Rfeq{deformed-Gibbs}; since $\lim_{\beta \to \infty} w_\beta(\tauvec) e^{-\beta \UDA(\tauvec)} = w_\infty(\tauvec) \ind{\tauvec \in \GS}$ for each $\tauvec$ in $E$ and $\sum_{\tauvec \in \GS} w_\infty(\tauvec) > 0$, letting $\beta \to \infty$ establishes~\Rfeq{piDA-infty}.
\end{proof}

\begin{figure}[t]
\centering
\includegraphics{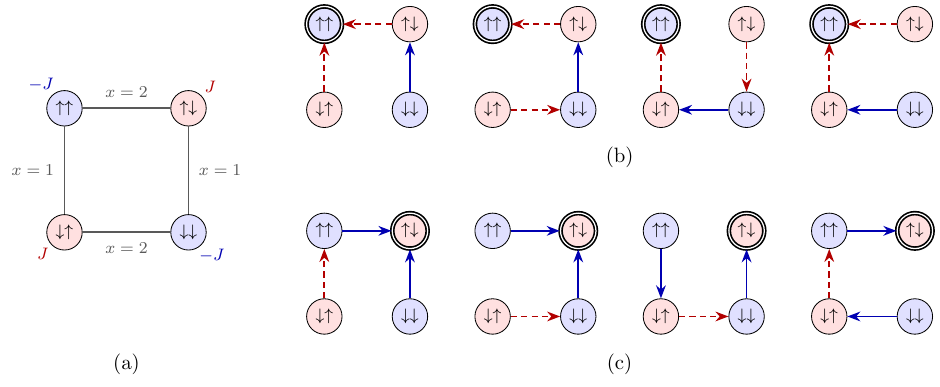}
\caption{Hypercube graph and oriented spanning trees for Example~\ref{ex:DA-two-spin}: (a)~the four-cycle $(E, \mathcal{E})$ on $E = \{-1, 1\}^{\{1, 2\}}$, with edges labeled by the flipped vertex $x$ and configurations colored by energy; (b)~the oriented trees $g_T(\uparrow\uparrow)$ directed toward the root $\uparrow\uparrow$ (double circle) for the four spanning trees $T$ in $\cT(E)$; (c)~the corresponding oriented trees $g_T(\uparrow\downarrow)$ rooted at $\uparrow\downarrow$. Solid blue arrows leave configurations of energy $-J$ and carry prefactor $1 - \frac{1}{2}e^{-2\beta J}$, whereas dashed red arrows leave configurations of energy $J$ and carry prefactor $\frac{1}{2}$.}
\label{fig:DA-two-spin}
\end{figure}

\begin{example}\label{ex:DA-two-spin}
Consider the zero-field ferromagnetic Ising model on $\Lambda = \{1, 2\}$, where we write $\uparrow$ and $\downarrow$ for the spin values $+1$ and $-1$, respectively, and define $\cH$ by letting $\cH(\uparrow\uparrow) = \cH(\downarrow\downarrow) = -J$ and $\cH(\uparrow\downarrow) = \cH(\downarrow\uparrow) = J$ with $J > 0$. Each of the four spanning trees $T$ in $\cT(E)$ has three edges, each connecting a configuration of energy $-J$ to one of energy $+J$, and so $M(T) = 3J = M^\ast$ holds for every $T$ in $\cT(E)$; see Figure~\ref{fig:DA-two-spin}. For each $\beta$ in $\Rp$ and each nearest-neighbor arrow $(\etavec, \xivec)$, we have $R_\beta(\etavec, \xivec) = 1 - \frac{1}{2}e^{-2\beta J}$ when $\etavec$ belongs to $\{\uparrow\uparrow, \downarrow\downarrow\}$ and $R_\beta(\etavec, \xivec) = \frac{1}{2}$ when $\etavec$ belongs to $\{\uparrow\downarrow, \downarrow\uparrow\}$. Because $R_\beta(\etavec, \xivec)$ depends only on $\etavec$ and each oriented tree $g_T(\sigmavec)$ has one outgoing arrow from every configuration in $E \setminus \{\sigmavec\}$, all four trees in $\cT(E)$ contribute equally to~\Rfeq{w-beta-formula}, giving
\begin{align}
w_\beta(\uparrow\uparrow) = w_\beta(\downarrow\downarrow) &= 4 \Bigl(\frac{1}{2}\Bigr)^2 \Bigl(1 - \frac{1}{2}e^{-2\beta J}\Bigr) = 1 - \frac{1}{2}e^{-2\beta J}, \nn \\
w_\beta(\uparrow\downarrow) = w_\beta(\downarrow\uparrow) &= 4 \Bigl(\frac{1}{2}\Bigr) \Bigl(1 - \frac{1}{2}e^{-2\beta J}\Bigr)^2 = \Bigl(1 - \frac{1}{2}e^{-2\beta J}\Bigr)\bigl(2 - e^{-2\beta J}\bigr).
\end{align}
Substituting these weights into~\Rfeq{deformed-Gibbs} and canceling the common factor $1 - \frac{1}{2}e^{-2\beta J}$, we find
\begin{align}
\piDA_\beta(\uparrow\uparrow) = \piDA_\beta(\downarrow\downarrow) &= \frac{e^{-\beta \cH(\uparrow\uparrow)}}{Z_\beta + 2e^{-\beta J}(1 - e^{-2\beta J})}, \nn \\[4pt]
\piDA_\beta(\uparrow\downarrow) = \piDA_\beta(\downarrow\uparrow) &= \frac{e^{-\beta \cH(\uparrow\downarrow)} + e^{-\beta J}(1 - e^{-2\beta J})}{Z_\beta + 2e^{-\beta J}(1 - e^{-2\beta J})},
\end{align}
recovering the expressions obtained in~\cite{DA2023}.
\end{example}

\begin{remark}\label{rem:w-beta-examples}
Theorem~\ref{thm:w-beta-exact} shows how $\piDA_\beta$ departs from the Gibbs distribution $\piG_\beta$:
\begin{enumerate}[(a)]
\item In the classical single-spin-flip Metropolis dynamics, the nearest-neighbor prefactor is constant and equal to $|\Lambda|^{-1}$. For every $T$ in $\cT(E)$ and every $\sigmavec$ in $E$, the product of the prefactors over $g_T(\sigmavec)$ is $|\Lambda|^{-(|E| - 1)}$; hence the corresponding weight in~\Rfeq{w-beta-formula} is independent of $\sigmavec$ and cancels in~\Rfeq{deformed-Gibbs}, which reduces to $\piG_\beta$.
\item In the DA algorithm, on the other hand, the product of prefactors depends on the root in general. Fix $\sigmavec$ in $E$ and $x$ in $\Lambda$. For every $T$ in $\cT(E)$ containing the edge $\{\sigmavec, \sigmavec^x\}$, the oriented trees $g_T(\sigmavec)$ and $g_T(\sigmavec^x)$ differ only in the orientation of this edge. Since this edge carries the prefactor $R_\beta(\sigmavec^x, \sigmavec)$ in $g_T(\sigmavec)$ and $R_\beta(\sigmavec, \sigmavec^x)$ in $g_T(\sigmavec^x)$, we have
\begin{equation}\lbeq{R-ratio-neighbor}
\frac{\prod_{(\etavec, \xivec) \in g_T(\sigmavec)} R_\beta(\etavec, \xivec)}{\prod_{(\etavec, \xivec) \in g_T(\sigmavec^x)} R_\beta(\etavec, \xivec)} = \frac{R_\beta(\sigmavec^x, \sigmavec)}{R_\beta(\sigmavec, \sigmavec^x)}.
\end{equation}
For $\beta > 0$, whenever the remaining vertices $y$ in $\Lambda \setminus \{x\}$ have eligibility probabilities at $\sigmavec$ no larger than at $\sigmavec^x$, with strict inequality for at least one $y$ (as occurs in a nonconstant zero-field ferromagnetic Ising model for $\sigmavec$ in $\GS$ and $\sigmavec^x$ in $E \setminus \GS$~\cite{DA2023}), we have $R_\beta(\sigmavec, \sigmavec^x) > R_\beta(\sigmavec^x, \sigmavec)$. By~\Rfeq{R-ratio-neighbor}, every tree $T$ in $\cT(E)$ containing $\{\sigmavec, \sigmavec^x\}$ contributes strictly less to $w_\beta(\sigmavec)$ than to $w_\beta(\sigmavec^x)$ in~\Rfeq{w-beta-formula}; in Example~\ref{ex:DA-two-spin}, for instance, $w_\beta(\uparrow\uparrow) < w_\beta(\uparrow\downarrow)$ holds for all $\beta > 0$.
\end{enumerate}
\end{remark}

Unlike the transition matrix of the classical single-spin-flip Metropolis dynamics, $\PDA_\beta$ is in general nonreversible with respect to $\piDA_\beta$. When $|\Lambda| \ge 2$, for $\sigmavec$ in $E$ and distinct vertices $x$ and $y$ in $\Lambda$, let $\sigmavec^{x, y} = (\sigmavec^x)^y$ be the configuration obtained from $\sigmavec$ by flipping its spins at $x$ and $y$.

\begin{proposition}\label{prop:DA-reversibility}
Assume that $|\Lambda| \ge 2$. At each inverse temperature $\beta$ in $\Rp$, the transition matrix $\PDA_\beta$ is reversible with respect to $\piDA_\beta$ if and only if $R_\beta$ satisfies the four-cycle (or plaquette) condition
\begin{equation}\lbeq{plaquette-condition}
\begin{split}
&R_\beta(\sigmavec, \sigmavec^x) R_\beta(\sigmavec^x, \sigmavec^{x, y}) R_\beta(\sigmavec^{x, y}, \sigmavec^y) R_\beta(\sigmavec^y, \sigmavec) \\
&\quad = R_\beta(\sigmavec, \sigmavec^y) R_\beta(\sigmavec^y, \sigmavec^{x, y}) R_\beta(\sigmavec^{x, y}, \sigmavec^x) R_\beta(\sigmavec^x, \sigmavec)
\end{split}
\end{equation}
for all $\sigmavec$ in $E$ and all distinct $x$ and $y$ in $\Lambda$.
\end{proposition}

\begin{proof}
Let $\beta$ belong to $\Rp$. By Proposition~\ref{prop:DA-LDP}, $\PDA_\beta$ is irreducible and its off-diagonal transition probabilities are positive precisely along the edges of $(E, \mathcal{E})$. Kolmogorov's cycle criterion implies that $\PDA_\beta$ is reversible with respect to $\piDA_\beta$ if and only if the product of transition probabilities along every closed walk in $(E, \mathcal{E})$ equals the product along the reversed walk. For all $\etavec$ and $\xivec$ in $E$ with $\{\etavec, \xivec\}$ in $\mathcal{E}$, the factorization~\Rfeq{DA-R-factor} gives
\begin{equation}
\frac{\PDA_\beta(\etavec, \xivec)}{\PDA_\beta(\xivec, \etavec)} = \frac{R_\beta(\etavec, \xivec)}{R_\beta(\xivec, \etavec)} \frac{e^{-\beta(\cH(\xivec) - \cH(\etavec))^+}}{e^{-\beta(\cH(\etavec) - \cH(\xivec))^+}} = \frac{R_\beta(\etavec, \xivec)}{R_\beta(\xivec, \etavec)} e^{-\beta(\cH(\xivec) - \cH(\etavec))}.
\end{equation}
Along every closed walk in $(E, \mathcal{E})$, the product of the exponential factors $e^{-\beta(\cH(\xivec) - \cH(\etavec))}$ telescopes to $1$. In the remaining product of prefactor ratios $R_\beta(\etavec, \xivec) / R_\beta(\xivec, \etavec)$, opposite traversals $(\etavec, \xivec)$ and $(\xivec, \etavec)$ of any edge contribute reciprocal factors and cancel, so the product depends only on the net signed edge multiplicities of the walk. Since the integral cycle space of $(E, \mathcal{E})$ is generated by the elementary four-cycles $\sigmavec \to \sigmavec^x \to \sigmavec^{x, y} \to \sigmavec^y \to \sigmavec$ with $\sigmavec$ in $E$ and distinct $x$ and $y$ in $\Lambda$, Kolmogorov's criterion reduces to~\Rfeq{plaquette-condition}.
\end{proof}

\begin{example}
Consider $\Lambda = \{1, 2\}$ with the Ising Hamiltonian $\cH(\sigma_1, \sigma_2) = -\sigma_1 \sigma_2 - 2\sigma_1 - \frac{1}{2}\sigma_2$ for $(\sigma_1, \sigma_2)$ in $E$. For this Hamiltonian, we have $\Delta_1 \cH(\sigma_1, \sigma_2) = 2(\sigma_2 + 2)\sigma_1$ and $\Delta_2 \cH(\sigma_1, \sigma_2) = 2(\sigma_1 + \frac{1}{2})\sigma_2$. For each $\sigmavec$ in $E$ and each $\beta$ in $\Rp$, we also have $R_\beta(\sigmavec, \sigmavec^1) = 1 - \frac{1}{2}e^{-\beta (\Delta_2 \cH(\sigmavec))^+}$ and $R_\beta(\sigmavec, \sigmavec^2) = 1 - \frac{1}{2}e^{-\beta (\Delta_1 \cH(\sigmavec))^+}$. Evaluating the products of these prefactors along the four-cycle $(\downarrow\downarrow) \to (\uparrow\downarrow) \to (\uparrow\uparrow) \to (\downarrow\uparrow) \to (\downarrow\downarrow)$ and its reversal, we find
\begin{align}
R_\beta(\downarrow\downarrow, \uparrow\downarrow) R_\beta(\uparrow\downarrow, \uparrow\uparrow) R_\beta(\uparrow\uparrow, \downarrow\uparrow) R_\beta(\downarrow\uparrow, \downarrow\downarrow) &= \frac{1}{2}\Bigl(1 - \frac{1}{2}e^{-\beta}\Bigr)\Bigl(1 - \frac{1}{2}e^{-2\beta}\Bigr)\Bigl(1 - \frac{1}{2}e^{-3\beta}\Bigr), \nn \\
R_\beta(\downarrow\downarrow, \downarrow\uparrow) R_\beta(\downarrow\uparrow, \uparrow\uparrow) R_\beta(\uparrow\uparrow, \uparrow\downarrow) R_\beta(\uparrow\downarrow, \downarrow\downarrow) &= \frac{1}{8}\Bigl(1 - \frac{1}{2}e^{-6\beta}\Bigr).
\end{align}
These two expressions are unequal for every $\beta > 0$ (and converge to $\frac{1}{2}$ and $\frac{1}{8}$, respectively, as $\beta \to \infty$), showing that condition~\Rfeq{plaquette-condition} fails for all $\beta > 0$.
\end{example}

\begin{example}\label{ex:DA-Curie-Weiss}
On the other hand, suppose that the Hamiltonian has the form $\cH(\sigmavec) = f\bigl(m(\sigmavec)\bigr)$, depending only on the number $m(\sigmavec)$ of $+1$ spins in $\sigmavec$ (for instance, in the Curie--Weiss model). Then, for each $\beta$ in $\Rp$, each $\sigmavec$ in $E$, and each $x$ in $\Lambda$, the prefactor $R_\beta(\sigmavec, \sigmavec^x)$ depends only on $k = m(\sigmavec)$ and the sign of $\sigma_x$: it takes a value $R_\beta^+(k)$ when $\sigma_x = -1$ and a value $R_\beta^-(k)$ when $\sigma_x = +1$. Consequently, the projection of $\PDA_\beta$ onto $\{0, 1, \dots, |\Lambda|\}$ under $m$ is a one-dimensional birth-and-death chain with upward transition probabilities $p_\beta^+(k) = (|\Lambda| - k) R_\beta^+(k) e^{-\beta (f(k+1) - f(k))^+}$ for $0 \le k < |\Lambda|$ and downward transition probabilities $p_\beta^-(k) = k R_\beta^-(k) e^{-\beta (f(k-1) - f(k))^+}$ for $1 \le k \le |\Lambda|$. Since every one-dimensional birth-and-death chain is reversible and, by permutation symmetry, $\piDA_\beta$ is uniform on each level set of $m$, it follows that $\PDA_\beta$ is reversible in this setting. In addition, $\piDA_\beta(\sigmavec)$ admits the closed-form product expression
\begin{equation}
\piDA_\beta(\sigmavec) = \frac{1}{Z_\beta^{\sss\mathrm{DA}}} \binom{|\Lambda|}{m(\sigmavec)}^{-1} \prod_{k=0}^{m(\sigmavec) - 1} \frac{p_\beta^+(k)}{p_\beta^-(k + 1)} = \frac{1}{\tilde{Z}_\beta^{\sss\mathrm{DA}}} \biggl(\prod_{k=0}^{m(\sigmavec) - 1} \frac{R_\beta^+(k)}{R_\beta^-(k + 1)}\biggr) e^{-\beta \cH(\sigmavec)}
\end{equation}
for each $\sigmavec$ in $E$, where $Z_\beta^{\sss\mathrm{DA}}$ and $\tilde{Z}_\beta^{\sss\mathrm{DA}} = e^{-\beta f(0)} Z_\beta^{\sss\mathrm{DA}}$ are normalizing constants.
\end{example}

\section{The Stochastic Cellular Automata}\label{sec:SCA}

The DA algorithm presented in Section~\ref{sec:DA} evaluates spin-flip proposals in parallel across $\Lambda$, but updates at most one spin per iteration. A natural way to further exploit parallel hardware is to allow multiple spins to flip simultaneously. In this section, we study the Stochastic Cellular Automata (SCA), which was originally introduced for approximate Gibbs sampling in pair-interaction spin systems~\cite{dss12} and later adapted to combinatorial optimization~\cite{st18, SCA2023} and dedicated CMOS annealing architectures~\cite{STATICA, IEEE2023, IEEE2025}. Since the conditional independence of simultaneous spin updates relies on a bilinear coupling between consecutive spin configurations, we restrict our attention here to the Ising Hamiltonian $\cH \colon E \to \mR$ defined in~\Rfeq{Ising-Hamiltonian} on $E = \{-1, 1\}^\Lambda$, with symmetric coupling matrix $\Jvec = (J_{x, y})_{x, y \in \Lambda}$ in $\mR^{\Lambda \times \Lambda}$ satisfying $J_{x, x} = 0$ for each $x$ in $\Lambda$ and external-field vector $\hvec = (h_x)_{x \in \Lambda}$ in $\mR^\Lambda$. We associate with $\Jvec$ the undirected interaction graph $(\Lambda, \mathcal{E}_\Lambda)$ with edge set $\mathcal{E}_\Lambda = \bigl\{\{x, y\} \subseteq \Lambda : J_{x, y} \neq 0\bigr\}$.

To control spin flips under simultaneous updates, we introduce a vector $\qvec = (q_x)_{x \in \Lambda}$ in $\mR^\Lambda$, whose entries are called \textit{pinning parameters}~\cite{STATICA, SCA2023}. Recall from~\Rfeq{Ising-flip-cost} that $\tilde{h}_x(\sigmavec) = \sum_{y \in \Lambda} J_{x, y} \sigma_y + h_x$ denotes the cavity field acting on $x$ in $\Lambda$, for which $\Delta_x \cH(\sigmavec) = 2 \tilde{h}_x(\sigmavec) \sigma_x$. Following~\cite{dss12, st18, osky19}, we define the \textit{extended Hamiltonian} $\tilde{\cH} \colon E \times E \to \mR$ for all $\sigmavec$ and $\tauvec$ in $E$ by
\begin{align}
\tilde{\cH}(\sigmavec, \tauvec)
&= -\frac{1}{2} \sum_{x, y \in \Lambda} J_{x, y} \sigma_x \tau_y - \frac{1}{2} \sum_{x \in \Lambda} h_x (\sigma_x + \tau_x) - \frac{1}{2} \sum_{x \in \Lambda} q_x \sigma_x \tau_x \nn \\
&= -\frac{1}{2} \sum_{x \in \Lambda} \bigl(\tilde{h}_x(\sigmavec) + q_x \sigma_x\bigr) \tau_x - \frac{1}{2} \sum_{x \in \Lambda} h_x \sigma_x. \lbeq{extended-H}
\end{align}
Since $\Jvec$ is symmetric, $\tilde{\cH}$ satisfies
\begin{equation}\lbeq{extended-H-sym}
\tilde{\cH}(\sigmavec, \tauvec) = \tilde{\cH}(\tauvec, \sigmavec)
\end{equation}
for all $\sigmavec$ and $\tauvec$ in $E$, and on the diagonal we have
\begin{equation}\lbeq{extended-H-diag}
\tilde{\cH}(\sigmavec, \sigmavec) = \cH(\sigmavec) - \frac{1}{2} \sum_{x \in \Lambda} q_x
\end{equation}
for each $\sigmavec$ in $E$. More generally, denoting by $D_{\sigmavec, \tauvec} = \{x \in \Lambda : \sigma_x \neq \tau_x\}$ the set of vertices at which $\sigmavec$ and $\tauvec$ disagree, so that $\sigma_x - \tau_x = 2 \sigma_x \ind{x \in D_{\sigmavec, \tauvec}}$, subtracting the diagonal value from the second line of~\Rfeq{extended-H} and applying~\Rfeq{Ising-flip-cost} yields the increment identity
\begin{equation}\lbeq{extended-H-increment}
\tilde{\cH}(\sigmavec, \tauvec) - \tilde{\cH}(\sigmavec, \sigmavec) = \sum_{x \in D_{\sigmavec, \tauvec}} \bigl(\tilde{h}_x(\sigmavec)\sigma_x + q_x\bigr) = \sum_{x \in D_{\sigmavec, \tauvec}} \Bigl(\frac{1}{2} \Delta_x \cH(\sigmavec) + q_x\Bigr)
\end{equation}
for all $\sigmavec$ and $\tauvec$ in $E$.

\begin{figure}[t]
\centering
\includegraphics{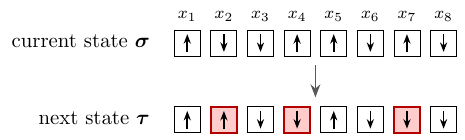}
\caption{One iteration of the SCA on $\Lambda = \{x_1, \dots, x_8\}$. From the current state $\sigmavec$ (top row), the spins at all vertices $x$ in $\Lambda$ are updated simultaneously and conditionally independently to form the next state $\tauvec$ (bottom row), each flipping with probability $\bigl(1 + \exp\bigl(\beta(\frac{1}{2}\Delta_x \cH(\sigmavec) + q_x)\bigr)\bigr)^{-1}$. Unlike the DA algorithm (Figure~\ref{fig:PDA}), the SCA can flip multiple spins in one iteration, here at the disagreement set $D_{\sigmavec, \tauvec} = \{x_2, x_4, x_7\}$ (flipped spins in red).}
\label{fig:PSCA}
\end{figure}

Fix an inverse temperature $\beta$ in $\Rp$ and a vector of pinning parameters $\qvec = (q_x)_{x \in \Lambda}$ in $\mR^\Lambda$. For each configuration $\sigmavec$ in $E$, we define the normalizing weight $\wSCA_{\beta, \qvec}(\sigmavec)$ by
\begin{equation}\lbeq{wSCA-def}
\wSCA_{\beta, \qvec}(\sigmavec) = \sum_{\tauvec \in E} e^{-\beta \tilde{\cH}(\sigmavec, \tauvec)} = \prod_{x \in \Lambda} 2 \exp\Bigl(\frac{\beta}{2} h_x \sigma_x\Bigr) \cosh\Bigl(\frac{\beta}{2}\bigl(\tilde{h}_x(\sigmavec) + q_x \sigma_x\bigr)\Bigr).
\end{equation}
The transition matrix $\PSCA_{\beta, \qvec}$ of the SCA on $E$ is then defined for all $\sigmavec$ and $\tauvec$ in $E$ by
\begin{equation}\lbeq{PSCA-def}
\PSCA_{\beta, \qvec}(\sigmavec, \tauvec) = \frac{e^{-\beta \tilde{\cH}(\sigmavec, \tauvec)}}{\wSCA_{\beta, \qvec}(\sigmavec)} = \prod_{x \in \Lambda} \frac{\exp\bigl(\frac{\beta}{2}(\tilde{h}_x(\sigmavec) + q_x \sigma_x)\tau_x\bigr)}{2\cosh\bigl(\frac{\beta}{2}(\tilde{h}_x(\sigmavec) + q_x \sigma_x)\bigr)}.
\end{equation}
As the product formula in~\Rfeq{PSCA-def} shows, given the current state $X_{n-1} = \sigmavec$ in $E$, the spins of the next state $X_n$ are updated simultaneously and conditionally independently across $\Lambda$ (see Figure~\ref{fig:PSCA}). In particular, by~\Rfeq{Ising-flip-cost}, the spin at each vertex $x$ in $\Lambda$ flips with probability
\begin{equation}\lbeq{PSCA-local-flip}
\frac{\exp\bigl(-\frac{\beta}{2}(\tilde{h}_x(\sigmavec)\sigma_x + q_x)\bigr)}{2\cosh\bigl(\frac{\beta}{2}(\tilde{h}_x(\sigmavec)\sigma_x + q_x)\bigr)} = \frac{1}{1 + \exp\bigl(\beta(\frac{1}{2}\Delta_x \cH(\sigmavec) + q_x)\bigr)}.
\end{equation}

Since $\PSCA_{\beta, \qvec}(\sigmavec, \tauvec) > 0$ for all $\sigmavec$ and $\tauvec$ in $E$, the chain can move between any two configurations in a single step and is therefore irreducible and aperiodic on $E$. Whereas $\PDA_\beta$ is nonreversible in general and $\piDA_\beta$ is given by the spanning-tree expansion of Theorem~\ref{thm:w-beta-exact}, the symmetry relation~\Rfeq{extended-H-sym} implies directly that $\PSCA_{\beta, \qvec}$ is reversible with respect to its unique invariant probability measure $\piSCA_{\beta, \qvec}$, given at each $\sigmavec$ in $E$ by
\begin{equation}\lbeq{piSCA-def}
\piSCA_{\beta, \qvec}(\sigmavec) = \frac{\wSCA_{\beta, \qvec}(\sigmavec)}{\sum_{\tauvec \in E} \wSCA_{\beta, \qvec}(\tauvec)} = \frac{\sum_{\tauvec \in E} e^{-\beta \tilde{\cH}(\sigmavec, \tauvec)}}{\sum_{\xivec, \etavec \in E} e^{-\beta \tilde{\cH}(\xivec, \etavec)}}.
\end{equation}
Like $\piDA_\beta$, the invariant measure $\piSCA_{\beta, \qvec}$ differs in general from the Gibbs distribution $\piG_\beta$, although for each fixed $\beta$ in $\Rp$ it converges in total variation to $\piG_\beta$ as $\min_{x \in \Lambda} q_x \to \infty$~\cite{dss12, SCA2023}. By~\Rfeq{PSCA-local-flip}, however, the local spin-flip probability is bounded above by $\exp\bigl(-\beta(\frac{1}{2}\Delta_x \cH(\sigmavec) + q_x)\bigr)$. For fixed $\beta > 0$, this probability is $O(e^{-\beta q_x})$ as $q_x \to \infty$, causing all off-diagonal entries of $\PSCA_{\beta, \qvec}$ to vanish as $\min_{x \in \Lambda} q_x \to \infty$ (which motivates the term \textit{pinning parameters}). Moreover, whenever $q_x > -\frac{1}{2}\Delta_x \cH(\sigmavec)$, this probability decays exponentially as $\beta \to \infty$ even when the flip decreases the energy ($\Delta_x \cH(\sigmavec) < 0$), slowing exploration of the state space at low temperatures.

In a previous study~\cite{SCA2023}, asymptotic ground-state convergence was established for the time-inhomogeneous SCA under logarithmic cooling: when $\qvec$ in $\Rp^\Lambda$ satisfies the sufficient condition of Okuyama et al.~\cite{osky19} (see Theorem~\ref{thm:Okuyama-corrected}) and the inverse temperature grows as $\beta_n = (\log n) / \Gamma$ for $n \ge 1$, where
\begin{equation}\lbeq{Gamma-SCA}
\Gamma = \sum_{x \in \Lambda} \biggl(q_x + |h_x| + \sum_{y \in \Lambda} |J_{x, y}|\biggr),
\end{equation}
an estimate based on Dobrushin's ergodic coefficient shows that the chain converges in total variation to the uniform distribution on $\GS$ as $n \to \infty$, uniformly over the initial state.

This cooling-schedule requirement, however, is too conservative for practical optimization. Because the one-step estimate of Dobrushin's ergodic coefficient in~\cite{SCA2023} bounds $\PSCA_{\beta, \qvec}(\sigmavec, \tauvec)$ uniformly from below over all pairs $(\sigmavec, \tauvec)$ in $E \times E$, the cooling constant $\Gamma$ in~\Rfeq{Gamma-SCA} sums the pinning parameters and worst-case cavity-field bounds $|h_x| + \sum_{y \in \Lambda} |J_{x, y}|$ across all vertices in $\Lambda$. Moreover, as noted in Section~\ref{sec:introduction}, logarithmic cooling schedules are prohibitively slow in dedicated CMOS implementations~\cite{STATICA, IEEE2023, IEEE2025} and numerical benchmarks~\cite{SCA2023}, where exponential or piecewise constant geometric schedules are used instead. We therefore analyze the SCA within the rare-transition framework of Section~\ref{sec:math-setting}, accounting in particular for how simultaneous updates and the pinning parameters $\qvec$ deform the virtual energy landscape.

\subsection{Large deviation principle and virtual energy}\label{sec:SCA-LDP}

In this subsection, we show that for each vector of pinning parameters $\qvec = (q_x)_{x \in \Lambda}$ in $\mR^\Lambda$, the family of transition matrices $(\PSCA_{\beta, \qvec})_{\beta \in \Rp}$ defined in~\Rfeq{PSCA-def} satisfies Hypothesis $\mathrm{LDP}(a_{\sss\mathrm{SCA}})$ on $E$ with $a_{\sss\mathrm{SCA}} = 2^{-|\Lambda|}$ and an irreducible communication cost function, from which we determine the virtual energy $\USCA$ and characterize when its global minimizers coincide with $\GS$. Unlike the large deviation bound for $(\PDA_\beta)_{\beta \ge \beta_0}$ in Section~\ref{sec:DA-LDP}, where $\beta_0 > 0$ is required in general, the bound obtained here holds down to $\beta = 0$ with a constant independent of $\cH$ and $\qvec$. To express the communication cost in terms of both the extended Hamiltonian and the local spin-flip costs, we define the \textit{effective potential} $\tilde{U} \colon E \to \mR$ at each $\sigmavec$ in $E$ by $\tilde{U}(\sigmavec) = \min_{\etavec \in E} \tilde{\cH}(\sigmavec, \etavec)$.

Let $\sigmavec$ be a configuration in $E$. From the second line of~\Rfeq{extended-H}, it follows that minimizing $\tilde{\cH}(\sigmavec, \etavec)$ over $\etavec$ in $E$ reduces to choosing each spin $\eta_x$ in $\{-1, 1\}$ independently so as to maximize $(\tilde{h}_x(\sigmavec) + q_x \sigma_x)\eta_x$, which gives
\begin{equation}\lbeq{tildeU-explicit}
\tilde{U}(\sigmavec) = -\frac{1}{2} \sum_{x \in \Lambda} \bigl|\tilde{h}_x(\sigmavec) + q_x \sigma_x\bigr| - \frac{1}{2} \sum_{x \in \Lambda} h_x \sigma_x.
\end{equation}
Alternatively, as $\etavec$ varies over $E$, the disagreement set $D_{\sigmavec, \etavec}$ ranges over all subsets of $\Lambda$. Minimizing $\tilde{\cH}(\sigmavec, \etavec)$ via the increment identity~\Rfeq{extended-H-increment} is therefore achieved by taking $D_{\sigmavec, \etavec} = \bigl\{x \in \Lambda : \frac{1}{2}\Delta_x \cH(\sigmavec) + q_x < 0\bigr\}$, and applying~\Rfeq{extended-H-diag} yields
\begin{align}
\tilde{U}(\sigmavec)
&= \tilde{\cH}(\sigmavec, \sigmavec) - \sum_{x \in \Lambda} \Bigl(-\frac{1}{2}\Delta_x \cH(\sigmavec) - q_x\Bigr)^+ \nn \\
&= \cH(\sigmavec) - \frac{1}{2} \sum_{x \in \Lambda} q_x - \sum_{x \in \Lambda} \Bigl(-\frac{1}{2}\Delta_x \cH(\sigmavec) - q_x\Bigr)^+. \lbeq{tildeU-from-H}
\end{align}

\begin{proposition}\label{prop:SCA-LDP}
For each vector of pinning parameters $\qvec = (q_x)_{x \in \Lambda}$ in $\mR^\Lambda$, let $\VSCA \colon E \times E \to \Rp$ be the communication cost function defined for all $\sigmavec$ and $\tauvec$ in $E$ by
\begin{equation}\lbeq{VSCA-def}
\VSCA(\sigmavec, \tauvec) = \tilde{\cH}(\sigmavec, \tauvec) - \tilde{U}(\sigmavec).
\end{equation}
Then, for all $\sigmavec$ and $\tauvec$ in $E$, we have
\begin{equation}\lbeq{VSCA-local}
\VSCA(\sigmavec, \tauvec) = \sum_{x \in D_{\sigmavec, \tauvec}} \Bigl(\frac{1}{2}\Delta_x \cH(\sigmavec) + q_x\Bigr)^+ + \sum_{x \in \Lambda \setminus D_{\sigmavec, \tauvec}} \Bigl(-\frac{1}{2}\Delta_x \cH(\sigmavec) - q_x\Bigr)^+,
\end{equation}
and the inequalities
\begin{equation}\lbeq{SCA-LDP-bounds}
\frac{1}{2^{|\Lambda|}} \exp\bigl(-\beta \VSCA(\sigmavec, \tauvec)\bigr) \le \PSCA_{\beta, \qvec}(\sigmavec, \tauvec) \le \exp\bigl(-\beta \VSCA(\sigmavec, \tauvec)\bigr)
\end{equation}
hold for all $\beta$ in $\Rp$. In particular, the family $(\PSCA_{\beta, \qvec})_{\beta \in \Rp}$ satisfies Hypothesis $\mathrm{LDP}(a_{\sss\mathrm{SCA}})$ on $E$ with rate function $\VSCA$ and constant $a_{\sss\mathrm{SCA}} = 2^{-|\Lambda|}$. In addition, $\VSCA$ is irreducible and is induced by $\tilde{U}$.
\end{proposition}

\begin{proof}
Fix $\qvec = (q_x)_{x \in \Lambda}$ in $\mR^\Lambda$, and let $\sigmavec$ and $\tauvec$ belong to $E$. Writing $\VSCA(\sigmavec, \tauvec) = \bigl(\tilde{\cH}(\sigmavec, \tauvec) - \tilde{\cH}(\sigmavec, \sigmavec)\bigr) + \bigl(\tilde{\cH}(\sigmavec, \sigmavec) - \tilde{U}(\sigmavec)\bigr)$ in~\Rfeq{VSCA-def} and substituting~\Rfeq{extended-H-increment} together with the first line of~\Rfeq{tildeU-from-H} gives
\begin{equation}
\VSCA(\sigmavec, \tauvec) = \sum_{x \in D_{\sigmavec, \tauvec}} \Bigl(\frac{1}{2}\Delta_x \cH(\sigmavec) + q_x\Bigr) + \sum_{x \in \Lambda} \Bigl(-\frac{1}{2}\Delta_x \cH(\sigmavec) - q_x\Bigr)^+.
\end{equation}
Splitting the second sum over $D_{\sigmavec, \tauvec}$ and $\Lambda \setminus D_{\sigmavec, \tauvec}$ and applying the identity $u + (-u)^+ = u^+$ to each summand with $x$ in $D_{\sigmavec, \tauvec}$ yields~\Rfeq{VSCA-local}.

Next, let $\beta$ belong to $\Rp$. Since $\beta \ge 0$ and $\tilde{U}(\sigmavec) = \min_{\etavec \in E} \tilde{\cH}(\sigmavec, \etavec)$, we have $e^{-\beta \tilde{\cH}(\sigmavec, \etavec)} \le e^{-\beta \tilde{U}(\sigmavec)}$ for all $\etavec$ in $E$, with equality for at least one $\etavec$ in $E$. Summing over the $|E| = 2^{|\Lambda|}$ configurations in~\Rfeq{wSCA-def} shows that the normalizing weight $\wSCA_{\beta, \qvec}(\sigmavec)$ satisfies
\begin{equation}\lbeq{wSCA-bounds}
e^{-\beta \tilde{U}(\sigmavec)} \le \wSCA_{\beta, \qvec}(\sigmavec) \le 2^{|\Lambda|} e^{-\beta \tilde{U}(\sigmavec)}.
\end{equation}
Combining~\Rfeq{wSCA-bounds} with~\Rfeq{PSCA-def} and~\Rfeq{VSCA-def} yields~\Rfeq{SCA-LDP-bounds} for all $\sigmavec$ and $\tauvec$ in $E$ and all $\beta$ in $\Rp$. Because $a_{\sss\mathrm{SCA}} = 2^{-|\Lambda|}$ belongs to $(0, 1]$ and $1 \le 2^{|\Lambda|} = a_{\sss\mathrm{SCA}}^{-1}$, it follows from~\Rfeq{LDPa} that $(\PSCA_{\beta, \qvec})_{\beta \in \Rp}$ satisfies Hypothesis $\mathrm{LDP}(a_{\sss\mathrm{SCA}})$ on $E$.

Finally, since $\VSCA(\sigmavec, \tauvec) < \infty$ for all $\sigmavec$ and $\tauvec$ in $E$, the rate function $\VSCA$ is irreducible. Moreover, combining~\Rfeq{VSCA-def} with the symmetry relation~\Rfeq{extended-H-sym} gives
\begin{equation}\lbeq{VSCA-induced}
\tilde{U}(\sigmavec) + \VSCA(\sigmavec, \tauvec) = \tilde{\cH}(\sigmavec, \tauvec) = \tilde{\cH}(\tauvec, \sigmavec) = \tilde{U}(\tauvec) + \VSCA(\tauvec, \sigmavec)
\end{equation}
for all $\sigmavec$ and $\tauvec$ in $E$. Thus $\VSCA$ satisfies~\Rfeq{V-induced} and hence is induced by $\tilde{U}$.
\end{proof}

Proposition~\ref{prop:SCA-LDP} and the weak reversibility criterion~\Rfeq{weak-rev}--\Rfeq{V-induced} provide a closed-form expression for the virtual energy $\USCA$. Moreover, whereas bounding $\piSCA_{\beta, \qvec}$ via the graphical representation~\Rfeq{mu-beta-graph} (as in Lemma~\ref{lem:gibbs} and the proof of Proposition~\ref{prop:DA-virtual-energy}) produces prefactors that are doubly exponential in $|\Lambda|$, using~\Rfeq{piSCA-def} directly gives uniform bounds on $\piSCA_{\beta, \qvec}$ with prefactors exponential in $|\Lambda|$.

\begin{proposition}\label{prop:SCA-virtual-energy}
For each vector of pinning parameters $\qvec = (q_x)_{x \in \Lambda}$ in $\mR^\Lambda$, the virtual energy $\USCA \colon E \to \Rp$ associated with $(E, \VSCA)$ is given at each $\sigmavec$ in $E$ by
\begin{equation}\lbeq{USCA-closed-form}
\USCA(\sigmavec) = \tilde{U}(\sigmavec) - \min_{\xivec \in E} \tilde{U}(\xivec) = \min_{\etavec \in E} \tilde{\cH}(\sigmavec, \etavec) - \min_{\xivec, \etavec \in E} \tilde{\cH}(\xivec, \etavec).
\end{equation}
In addition, for each $\beta$ in $\Rp$, the unique invariant probability measure $\piSCA_{\beta, \qvec}$ of $\PSCA_{\beta, \qvec}$ satisfies the inequalities
\begin{equation}\lbeq{piSCA-gibbs-bound}
\frac{1}{4^{|\Lambda|}} \exp\bigl(-\beta \USCA(\sigmavec)\bigr) \le \piSCA_{\beta, \qvec}(\sigmavec) \le 2^{|\Lambda|} \exp\bigl(-\beta \USCA(\sigmavec)\bigr)
\end{equation}
for all $\sigmavec$ in $E$. Consequently, we have $\lim_{\beta \to \infty} \piSCA_{\beta, \qvec}(\arg\min \USCA) = 1$.
\end{proposition}

\begin{proof}
It follows from Proposition~\ref{prop:SCA-LDP} that the rate function $\VSCA$ is irreducible and is induced by $\tilde{U}$, so the weak reversibility criterion~\Rfeq{weak-rev}--\Rfeq{V-induced} and the definition $\tilde{U}(\sigmavec) = \min_{\etavec \in E} \tilde{\cH}(\sigmavec, \etavec)$ yield~\Rfeq{USCA-closed-form}.

To establish~\Rfeq{piSCA-gibbs-bound}, fix $\beta$ in $\Rp$ and set $\tilde{U}^\ast = \min_{\xivec \in E} \tilde{U}(\xivec)$. Since $\beta \ge 0$ and $\tilde{U}$ attains its minimum $\tilde{U}^\ast$ on $E$, we have $e^{-\beta \tilde{U}(\tauvec)} \le e^{-\beta \tilde{U}^\ast}$ for every $\tauvec$ in $E$, with equality at each minimizer of $\tilde{U}$. Summing~\Rfeq{wSCA-bounds} over the $|E| = 2^{|\Lambda|}$ configurations $\tauvec$ in $E$ therefore gives
\begin{equation}
e^{-\beta \tilde{U}^\ast} \le \sum_{\tauvec \in E} \wSCA_{\beta, \qvec}(\tauvec) \le 4^{|\Lambda|} e^{-\beta \tilde{U}^\ast}.
\end{equation}
For each $\sigmavec$ in $E$, combining~\Rfeq{wSCA-bounds} with these denominator bounds in~\Rfeq{piSCA-def} and using the relation $\USCA(\sigmavec) = \tilde{U}(\sigmavec) - \tilde{U}^\ast$, we obtain~\Rfeq{piSCA-gibbs-bound}. Finally, for every $\sigmavec$ in $E \setminus \arg\min \USCA$, we have $\USCA(\sigmavec) > 0$, so the upper bound in~\Rfeq{piSCA-gibbs-bound} gives $\lim_{\beta \to \infty} \piSCA_{\beta, \qvec}(\sigmavec) = 0$, and the finiteness of $E$ yields $\lim_{\beta \to \infty} \piSCA_{\beta, \qvec}(\arg\min \USCA) = 1$.
\end{proof}

For both the classical single-spin-flip Metropolis dynamics and the DA algorithm, the virtual energy coincides with $\cH - \min \cH$, so its set of global minimizers is $\GS$ for every Hamiltonian $\cH$ (see Section~\ref{sec:DA-LDP}). In the SCA, by contrast, simultaneous spin updates can deform the virtual energy $\USCA$ and shift $\arg\min \USCA$ away from $\GS$. Increasing the pinning parameters counteracts this deformation but introduces a trade-off~\cite{SCA2023}: sufficiently large positive values are needed in general for simulated annealing to concentrate on $\GS$, whereas overly large values suppress spin flips and increase the energy barriers and difficulty of the landscape. We restrict our attention to nonnegative pinning parameters $\qvec$ in $\Rp^\Lambda$ and study the conditions under which $\arg\min \USCA$ coincides with $\GS$.

\begin{proposition}\label{prop:NSC-GS}
Let $\qvec = (q_x)_{x \in \Lambda}$ belong to $\Rp^\Lambda$. Then the following conditions are equivalent:
\begin{enumerate}[(i)]
\item $\arg\min \USCA = \GS$;
\item $\lim_{\beta \to \infty} \piSCA_{\beta, \qvec}(\GS) = 1$;
\item $\tilde{\cH}(\sigmavec, \tauvec) > \min_{\xivec \in E} \tilde{\cH}(\xivec, \xivec)$ for all $(\sigmavec, \tauvec)$ in $(E \times E) \setminus (\GS \times \GS)$;
\item every configuration $\sigmavec$ in $E \setminus \GS$ satisfies
\begin{equation}\lbeq{NSC-flip-gain}
\sum_{x \in \Lambda} \Bigl(-\frac{1}{2}\Delta_x \cH(\sigmavec) - q_x\Bigr)^+ < \cH(\sigmavec) - \min_{\xivec \in E} \cH(\xivec).
\end{equation}
\end{enumerate}
\end{proposition}

\begin{proof}
Let $\zetavec$ belong to $\GS$. For each $x$ in $\Lambda$, we have $\Delta_x \cH(\zetavec) = \cH(\zetavec^x) - \cH(\zetavec) \ge 0$ and $q_x \ge 0$, and hence $\bigl(-\frac{1}{2}\Delta_x \cH(\zetavec) - q_x\bigr)^+ = 0$. Substituting this identity into~\Rfeq{tildeU-from-H} and applying~\Rfeq{extended-H-diag} gives
\begin{equation}\lbeq{tildeU-on-GS}
\tilde{U}(\zetavec) = \min_{\xivec \in E} \cH(\xivec) - \frac{1}{2} \sum_{x \in \Lambda} q_x = \min_{\xivec \in E} \tilde{\cH}(\xivec, \xivec).
\end{equation}
Thus $\tilde{U}$ takes the constant value $m^\ast = \min_{\xivec \in E} \tilde{\cH}(\xivec, \xivec)$ on $\GS$. Since $\USCA$ differs from $\tilde{U}$ only by an additive constant in~\Rfeq{USCA-closed-form}, $\USCA$ is also constant on $\GS$ and satisfies $\arg\min \USCA = \arg\min \tilde{U}$.

To see that~(i) and~(ii) are equivalent, note first that~(i) implies~(ii) by Proposition~\ref{prop:SCA-virtual-energy}. Conversely, suppose that~(ii) holds. Every configuration $\sigmavec$ in $\arg\min \USCA$ satisfies $\USCA(\sigmavec) = 0$, so the lower bound in~\Rfeq{piSCA-gibbs-bound} gives $\piSCA_{\beta, \qvec}(\sigmavec) \ge 4^{-|\Lambda|}$ for all $\beta$ in $\Rp$; on the other hand, condition~(ii) implies that $\lim_{\beta \to \infty} \piSCA_{\beta, \qvec}(\sigmavec) = 0$ for every $\sigmavec$ in $E \setminus \GS$. Thus $\arg\min \USCA \subseteq \GS$. Since $\arg\min \USCA$ is nonempty and $\USCA$ is constant on $\GS$, it follows that $\arg\min \USCA = \GS$.

Because $\arg\min \USCA = \arg\min \tilde{U}$ and $\tilde{U}$ equals $m^\ast$ on $\GS$, condition~(i) holds if and only if $\tilde{U}(\sigmavec) > m^\ast$ for every $\sigmavec$ in $E \setminus \GS$. Since $\tilde{U}(\sigmavec) = \min_{\tauvec \in E} \tilde{\cH}(\sigmavec, \tauvec)$, this condition is equivalent to $\tilde{\cH}(\sigmavec, \tauvec) > m^\ast$ for all $\sigmavec$ in $E \setminus \GS$ and all $\tauvec$ in $E$. Moreover, $(\sigmavec, \tauvec)$ belongs to $(E \times E) \setminus (\GS \times \GS)$ if and only if at least one of $\sigmavec$ and $\tauvec$ belongs to $E \setminus \GS$, so the symmetry of $\tilde{\cH}$ in~\Rfeq{extended-H-sym} and the definition of $m^\ast$ imply that~(i) and~(iii) are equivalent. Finally, for each $\sigmavec$ in $E \setminus \GS$, combining~\Rfeq{tildeU-from-H} and~\Rfeq{tildeU-on-GS} gives $\tilde{U}(\sigmavec) - m^\ast = \cH(\sigmavec) - \min_{\xivec \in E} \cH(\xivec) - \sum_{x \in \Lambda} \bigl(-\frac{1}{2}\Delta_x \cH(\sigmavec) - q_x\bigr)^+$, so $\tilde{U}(\sigmavec) > m^\ast$ holds if and only if $\sigmavec$ satisfies~\Rfeq{NSC-flip-gain}; thus~(i) and~(iv) are also equivalent.
\end{proof}

If condition~(iii) of Proposition~\ref{prop:NSC-GS} fails for $\qvec$ in $\Rp^\Lambda$, then some off-diagonal pair $(\sigmavec, \tauvec)$ with $\sigmavec \notin \GS$ satisfies $\tilde{\cH}(\sigmavec, \tauvec) \le \min_{\xivec \in E} \tilde{\cH}(\xivec, \xivec)$, and by~\Rfeq{tildeU-on-GS} the set $\arg\min \USCA$ either strictly contains $\GS$ or is disjoint from $\GS$.

\begin{figure}[t]
\centering
\includegraphics{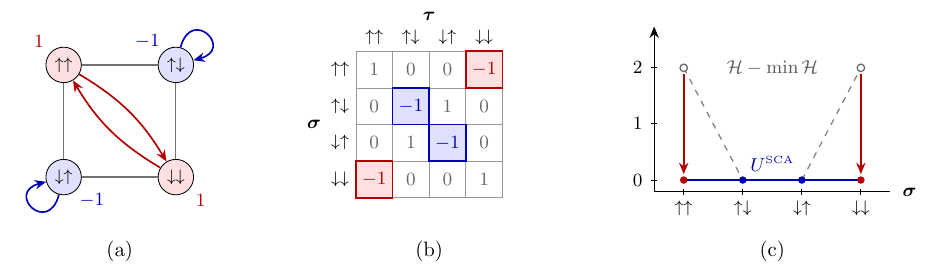}
\caption{Energy landscape for Example~\ref{ex:small-q-counterexample} with $\qvec = \zerovec$ (ground states in blue, other configurations in red): (a)~energies $\cH(\sigmavec)$ and transitions with $\VSCA(\sigmavec, \tauvec) = 0$ (arrows); (b)~values of $\tilde{\cH}(\sigmavec, \tauvec)$, with the global minimizers highlighted; (c)~virtual energy $\USCA \equiv 0$ (solid) compared with $\cH - \min \cH$ (dashed).}
\label{fig:SCA-two-spin}
\end{figure}

\begin{example}\label{ex:small-q-counterexample}
Consider the zero-field antiferromagnetic Ising model on $\Lambda = \{1, 2\}$ with couplings $J_{1, 2} = J_{2, 1} = -1$ (see Figure~\ref{fig:SCA-two-spin}). Here the Hamiltonian $\cH(\sigma_1, \sigma_2) = \sigma_1 \sigma_2$ has ground-state set $\GS = \{\uparrow\downarrow, \downarrow\uparrow\}$ and minimum value $\min_{\xivec \in E} \cH(\xivec) = -1$. When $\qvec = \zerovec$, the extended Hamiltonian $\tilde{\cH}(\sigmavec, \tauvec) = \frac{1}{2}(\sigma_1 \tau_2 + \sigma_2 \tau_1)$ attains its global minimum $-1$ not only at the diagonal ground-state pairs $(\uparrow\downarrow, \uparrow\downarrow)$ and $(\downarrow\uparrow, \downarrow\uparrow)$ but also at the off-diagonal pairs $(\uparrow\uparrow, \downarrow\downarrow)$ and $(\downarrow\downarrow, \uparrow\uparrow)$. Consequently, $\tilde{U}(\sigmavec) = -1$ and $\USCA(\sigmavec) = 0$ for all $\sigmavec$ in $E$, so $\arg\min \USCA = E \neq \GS$. In Section~\ref{sec:AF-complete}, we show further that for the zero-field antiferromagnetic Ising model on the complete graph $K_{|\Lambda|}$ with $|\Lambda| \ge 3$ and a uniform nonnegative pinning parameter below a positive critical threshold, the set $\arg\min \USCA = \{\uparrow\cdots\uparrow, \downarrow\cdots\downarrow\}$ is disjoint from $\GS$ and consists exclusively of the global \textit{maximizers} of $\cH$.
\end{example}

Directly verifying condition~(iii) or~(iv) of Proposition~\ref{prop:NSC-GS} requires prior knowledge of the ground-state set $\GS$ and the minimum value of $\cH$, which are the targets of the optimization and are unknown in practice. By~\Rfeq{extended-H-diag}, for each $\sigmavec$ in $E$ we have $\tilde{\cH}(\sigmavec, \sigmavec) = \min_{\xivec \in E} \tilde{\cH}(\xivec, \xivec)$ if and only if $\sigmavec$ belongs to $\GS$. Strengthening condition~(iii) to the strict off-diagonal inequality
\begin{equation}\lbeq{strict-off-diag-cond}
\tilde{\cH}(\sigmavec, \tauvec) > \min_{\xivec \in E} \tilde{\cH}(\xivec, \xivec)
\end{equation}
for all distinct configurations $\sigmavec$ and $\tauvec$ in $E$ removes $\GS$ from the restriction on $(\sigmavec, \tauvec)$, so that we can verify this inequality by establishing a positive lower bound on the off-diagonal gap $\tilde{\cH}(\sigmavec, \tauvec) - \min_{\xivec \in E} \tilde{\cH}(\xivec, \xivec)$ without knowing $\GS$ or $\min_{\xivec \in E} \cH(\xivec)$ (see Section~\ref{sec:SCA-GS}). Whenever condition~\Rfeq{strict-off-diag-cond} holds, this diagonal characterization and Proposition~\ref{prop:SCA-virtual-energy} give
\begin{equation}\lbeq{argmin-tildeH-diag}
\arg\min \tilde{\cH} = \bigl\{(\sigmavec, \sigmavec) : \sigmavec \in \GS\bigr\} \qquad \text{and} \qquad \arg\min \USCA = \GS.
\end{equation}
Under~\Rfeq{argmin-tildeH-diag}, multiplying the numerator and denominator of~\Rfeq{piSCA-def} by $\exp\bigl(\beta \min_{\xivec \in E} \tilde{\cH}(\xivec, \xivec)\bigr)$ shows that $\piSCA_{\beta, \qvec}$ converges to the uniform distribution on $\GS$ as $\beta \to \infty$, with
\begin{equation}\lbeq{piSCA-infty-unif}
\lim_{\beta \to \infty} \piSCA_{\beta, \qvec}(\sigmavec) = \frac{1}{|\GS|} \ind{\sigmavec \in \GS}
\end{equation}
for each $\sigmavec$ in $E$ (in contrast to Corollary~\ref{cor:w-infty}, where $\piDA_\infty$ weights ground states proportionally to $w_\infty$).

\subsection{Convergence to the ground states}\label{sec:SCA-GS}

In this subsection, we first refine a criterion of Okuyama et al.~\cite{osky19} to obtain a sufficient condition on the pinning parameters $\qvec$, expressed solely in terms of the coupling matrix $\Jvec$, for the strict off-diagonal inequality~\Rfeq{strict-off-diag-cond}. We then establish finite-horizon ground-state convergence bounds for the time-inhomogeneous SCA under piecewise constant triangular cooling schedules.

Let $\lambda = \lambda_{\max}(-\Jvec)$ be the largest eigenvalue of the symmetric matrix $-\Jvec$. Since $\operatorname{Tr}(-\Jvec) = 0$, we have $\lambda \ge 0$ (with $\lambda > 0$ whenever $\Jvec \neq \zerovec$). Following Okuyama et al.~\cite{osky19}, for each subset $C$ of $\Lambda$ we define the threshold pinning vector $\underline{\qvec}(C) = (\underline{q}_x(C))_{x \in \Lambda}$ in $\Rp^\Lambda$ by
\begin{equation}\lbeq{q-underline-def}
\underline{q}_x(C) =
\begin{cases}
\dpst \sum_{y \in \Lambda} |J_{x, y}| - \frac{1}{2} \sum_{y \in C} |J_{x, y}| & \text{if } x \in C, \\[14pt]
\dpst \frac{\lambda}{2} & \text{if } x \in \Lambda \setminus C.
\end{cases}
\end{equation}
In particular, the extreme choices $C = \vno$ and $C = \Lambda$ provide the uniform spectral threshold $\underline{q}_x(\vno) = \frac{\lambda}{2}$ and the local row-sum threshold $\underline{q}_x(\Lambda) = \frac{1}{2} \sum_{y \in \Lambda} |J_{x, y}|$, respectively, for each $x$ in $\Lambda$.

\begin{theorem}\label{thm:Okuyama-corrected}
Let $C$ be a subset of $\Lambda$, and let $\underline{\qvec}(C) = (\underline{q}_x(C))_{x \in \Lambda}$ be defined by~\Rfeq{q-underline-def}. If $\qvec = (q_x)_{x \in \Lambda}$ in $\Rp^\Lambda$ satisfies $q_x \ge \underline{q}_x(C)$ for all $x$ in $\Lambda$ and $q_x > 0$ for every isolated vertex $x$ of $(\Lambda, \mathcal{E}_\Lambda)$, then $\tilde{\cH}(\sigmavec, \tauvec) > \min_{\xivec \in E} \tilde{\cH}(\xivec, \xivec)$ for all distinct configurations $\sigmavec$ and $\tauvec$ in $E$. Consequently, we have
\begin{equation}
\arg\min \USCA = \GS,
\end{equation}
and $\piSCA_{\beta, \qvec}$ converges to the uniform distribution on $\GS$ as $\beta \to \infty$.
\end{theorem}

\begin{proof}
In view of~\Rfeq{argmin-tildeH-diag} and~\Rfeq{piSCA-infty-unif}, it suffices to establish the strict off-diagonal inequality~\Rfeq{strict-off-diag-cond}. Fix distinct configurations $\sigmavec$ and $\tauvec$ in $E$, and set $D = D_{\sigmavec, \tauvec} \neq \vno$. We prove that $\tilde{\cH}(\sigmavec, \tauvec) > \min_{\xivec \in E} \tilde{\cH}(\xivec, \xivec)$ in four steps.

\smallskip\noindent
\textit{Step~1.}
By the definition of $D$, we have $\tau_x = -\sigma_x$ for each $x$ in $D$ and $\tau_x = \sigma_x$ for each $x$ in $\Lambda \setminus D$. Partitioning $\Lambda$ into $D$ and $\Lambda \setminus D$ in the first line of~\Rfeq{extended-H}, we see from the symmetry $J_{x, y} = J_{y, x}$ that all cross-interactions between $D$ and $\Lambda \setminus D$ cancel, which gives
\begin{equation}\lbeq{Step1-decomp}
\tilde{\cH}(\sigmavec, \tauvec) = -\frac{1}{2} \sum_{x \in \Lambda} q_x + \sum_{x \in D} q_x + \frac{1}{2} \sum_{x, y \in D} J_{x, y} \sigma_x \sigma_y - \frac{1}{2} \sum_{x, y \in \Lambda \setminus D} J_{x, y} \sigma_x \sigma_y - \sum_{x \in \Lambda \setminus D} h_x \sigma_x.
\end{equation}

\smallskip\noindent
\textit{Step~2.}
For each $\etavec = (\eta_x)_{x \in D}$ in $\{-1, 1\}^D$, let $\xivec_+(\etavec)$ and $\xivec_-(\etavec)$ be the configurations in $E$ that agree with $\sigmavec$ on $\Lambda \setminus D$ and take the values $+\etavec$ and $-\etavec$, respectively, on $D$. By~\Rfeq{Ising-Hamiltonian} and~\Rfeq{extended-H-diag}, averaging $\tilde{\cH}(\xivec_+(\etavec), \xivec_+(\etavec))$ and $\tilde{\cH}(\xivec_-(\etavec), \xivec_-(\etavec))$ cancels both the external-field terms on $D$ and the cross-interactions between $D$ and $\Lambda \setminus D$. Comparing the resulting average with~\Rfeq{Step1-decomp} eliminates all terms on $\Lambda \setminus D$ and yields
\begin{align}
\tilde{\cH}(\sigmavec, \tauvec)
&= \frac{1}{2}\Bigl(\tilde{\cH}\bigl(\xivec_+(\etavec), \xivec_+(\etavec)\bigr) + \tilde{\cH}\bigl(\xivec_-(\etavec), \xivec_-(\etavec)\bigr)\Bigr) \nn \\
&\quad + \sum_{x \in D} q_x + \frac{1}{2} \sum_{x, y \in D} J_{x, y} \sigma_x \sigma_y + \frac{1}{2} \sum_{x, y \in D} J_{x, y} \eta_x \eta_y. \lbeq{Step2-exact}
\end{align}
Bounding both $\tilde{\cH}(\xivec_+(\etavec), \xivec_+(\etavec))$ and $\tilde{\cH}(\xivec_-(\etavec), \xivec_-(\etavec))$ from below by $\min_{\xivec \in E} \tilde{\cH}(\xivec, \xivec)$ in~\Rfeq{Step2-exact} and maximizing over $\etavec$ in $\{-1, 1\}^D$, we obtain
\begin{equation}\lbeq{Step2-lb}
\tilde{\cH}(\sigmavec, \tauvec) - \min_{\xivec \in E} \tilde{\cH}(\xivec, \xivec) \ge \sum_{x \in D} q_x + \frac{1}{2} \sum_{x, y \in D} J_{x, y} \sigma_x \sigma_y + M(D),
\end{equation}
where $M(D) = \max_{\etavec \in \{-1, 1\}^D} \frac{1}{2} \sum_{x, y \in D} J_{x, y} \eta_x \eta_y$.

\smallskip\noindent
\textit{Step~3.}
Following~\cite{osky19}, we partition $D$ into $D \setminus C$ and $D \cap C$ and use the symmetry $J_{x, y} = J_{y, x}$ to write
\begin{equation}\lbeq{Step3-split}
-\frac{1}{2} \sum_{x, y \in D} J_{x, y} \sigma_x \sigma_y = -\frac{1}{2} \sum_{x, y \in D \setminus C} J_{x, y} \sigma_x \sigma_y - \sum_{x \in D \cap C} \biggl(\sum_{y \in D \setminus C} J_{x, y} \sigma_x \sigma_y + \frac{1}{2} \sum_{y \in D \cap C} J_{x, y} \sigma_x \sigma_y\biggr).
\end{equation}
Define $\uvec = (u_x)_{x \in \Lambda}$ in $\mR^\Lambda$ by $u_x = \sigma_x \ind{x \in D \setminus C}$ for each $x$ in $\Lambda$. Since $\lambda = \lambda_{\max}(-\Jvec)$ and $\uvec^\top \uvec = |D \setminus C|$, the Rayleigh--Ritz theorem and~\Rfeq{q-underline-def} give
\begin{equation}\lbeq{Step3-spectral}
-\frac{1}{2} \sum_{x, y \in D \setminus C} J_{x, y} \sigma_x \sigma_y = \frac{1}{2} \uvec^\top (-\Jvec) \uvec \le \frac{\lambda}{2} \uvec^\top \uvec = \frac{\lambda}{2} |D \setminus C| = \sum_{x \in D \setminus C} \underline{q}_x(C).
\end{equation}
To bound the second term on the right-hand side of~\Rfeq{Step3-split}, we apply the triangle inequality with $|\sigma_x \sigma_y| = 1$, extend the inner sums to $\Lambda \setminus C$ and $C$, and use~\Rfeq{q-underline-def} to obtain
\begin{align}
-\sum_{x \in D \cap C} \biggl(\sum_{y \in D \setminus C} J_{x, y} \sigma_x \sigma_y + \frac{1}{2} \sum_{y \in D \cap C} J_{x, y} \sigma_x \sigma_y\biggr)
&\le \sum_{x \in D \cap C} \biggl(\sum_{y \in \Lambda \setminus C} |J_{x, y}| + \frac{1}{2} \sum_{y \in C} |J_{x, y}|\biggr) \nn \\
&= \sum_{x \in D \cap C} \biggl(\sum_{y \in \Lambda} |J_{x, y}| - \frac{1}{2} \sum_{y \in C} |J_{x, y}|\biggr) \nn \\
&= \sum_{x \in D \cap C} \underline{q}_x(C). \lbeq{Step3-rowsum}
\end{align}
Combining~\Rfeq{Step3-split}--\Rfeq{Step3-rowsum} gives $-\frac{1}{2}\sum_{x, y \in D} J_{x, y}\sigma_x \sigma_y \le \sum_{x \in D} \underline{q}_x(C)$, and substituting this bound into~\Rfeq{Step2-lb} yields
\begin{equation}\lbeq{tildeH-global-lb}
\tilde{\cH}(\sigmavec, \tauvec) - \min_{\xivec \in E} \tilde{\cH}(\xivec, \xivec) \ge \sum_{x \in D} \bigl(q_x - \underline{q}_x(C)\bigr) + M(D).
\end{equation}

\smallskip\noindent
\textit{Step~4.}
Let $\Jvec_D = (J_{x, y})_{x, y \in D}$ be the principal submatrix of $\Jvec$ on $D$. We consider the cases $\Jvec_D \neq \zerovec$ and $\Jvec_D = \zerovec$ separately.

First suppose that $\Jvec_D \neq \zerovec$. Since $J_{x, x} = 0$ for all $x$ in $D$, we can choose distinct vertices $u$ and $v$ in $D$ such that $|J_{u, v}| = \max_{x, y \in D} |J_{x, y}| > 0$. Fix $\eta_u$ and $\eta_v$ in $\{-1, 1\}$ with $J_{u, v} \eta_u \eta_v = |J_{u, v}|$, and let $(\eta_x)_{x \in D \setminus \{u, v\}}$ be independent Rademacher random variables. Then $\mE[\eta_x \eta_y] = 0$ for all distinct $x$ and $y$ in $D$ with $\{x, y\} \neq \{u, v\}$, and the symmetry $J_{u, v} = J_{v, u}$ gives
\begin{equation}\lbeq{MD-lb}
M(D) \ge \mE\biggl[\frac{1}{2} \sum_{x, y \in D} J_{x, y} \eta_x \eta_y\biggr] = J_{u, v} \eta_u \eta_v = \max_{x, y \in D} |J_{x, y}| > 0.
\end{equation}
Since $q_x \ge \underline{q}_x(C)$ for all $x$ in $\Lambda$, combining~\Rfeq{tildeH-global-lb} and~\Rfeq{MD-lb} yields $\tilde{\cH}(\sigmavec, \tauvec) > \min_{\xivec \in E} \tilde{\cH}(\xivec, \xivec)$.

Now suppose that $\Jvec_D = \zerovec$. Then both $\frac{1}{2} \sum_{x, y \in D} J_{x, y} \sigma_x \sigma_y$ and $M(D)$ vanish, so~\Rfeq{Step2-lb} reduces to $\tilde{\cH}(\sigmavec, \tauvec) - \min_{\xivec \in E} \tilde{\cH}(\xivec, \xivec) \ge \sum_{x \in D} q_x$. If a vertex $x$ of $(\Lambda, \mathcal{E}_\Lambda)$ is isolated, then $q_x > 0$ by hypothesis; if $x$ is not isolated, then $\sum_{y \in \Lambda} |J_{x, y}| > 0$ and $\lambda > 0$, so~\Rfeq{q-underline-def} gives $\underline{q}_x(C) > 0$ and hence $q_x \ge \underline{q}_x(C) > 0$. Since $D \neq \vno$, it follows that $\sum_{x \in D} q_x > 0$, which again yields $\tilde{\cH}(\sigmavec, \tauvec) > \min_{\xivec \in E} \tilde{\cH}(\xivec, \xivec)$.
\end{proof}

\begin{remark}\label{rem:Okuyama-remarks}
Theorem~\ref{thm:Okuyama-corrected} supplements the bound $q_x \ge \underline{q}_x(C)$ in~\cite{osky19} by requiring $q_x > 0$ at isolated vertices of $(\Lambda, \mathcal{E}_\Lambda)$. At every nonisolated vertex $x$, we have $\underline{q}_x(C) > 0$ and hence $q_x > 0$, and the extra condition is vacuous when $(\Lambda, \mathcal{E}_\Lambda)$ has no isolated vertices. If instead $x$ is isolated and either $x \in C$ or $\Jvec = \zerovec$, then $\underline{q}_x(C) = 0$; when $h_x = 0$, setting $q_x = 0$ gives $\tilde{\cH}(\zetavec, \zetavec^x) = \tilde{\cH}(\zetavec, \zetavec) = \min_{\xivec \in E} \tilde{\cH}(\xivec, \xivec)$ for every $\zetavec$ in $\GS$ by~\Rfeq{extended-H-diag} and~\Rfeq{extended-H-increment}, violating~\Rfeq{strict-off-diag-cond}. Moreover, for distinct $\sigmavec$ and $\tauvec$ in $E$, the principal submatrix $\Jvec_D = (J_{x, y})_{x, y \in D}$ vanishes whenever $D = D_{\sigmavec, \tauvec}$ is an independent set in $(\Lambda, \mathcal{E}_\Lambda)$, as occurs for every single-spin flip ($|D| = 1$). For such pairs, the subgraph bound in~\cite{osky19} fails to be strict and yields only $\tilde{\cH}(\sigmavec, \tauvec) \ge \min_{\xivec \in E} \tilde{\cH}(\xivec, \xivec)$ when $q_x = \underline{q}_x(C)$ for all $x$ in $D$, whereas applying~\Rfeq{Step2-lb} in Step~4 preserves the positive gap $\sum_{x \in D} q_x > 0$.
\end{remark}

\begin{figure}[t]
\centering
\begin{minipage}[t]{0.485\textwidth}
  \centering
  \includegraphics[width=\linewidth]{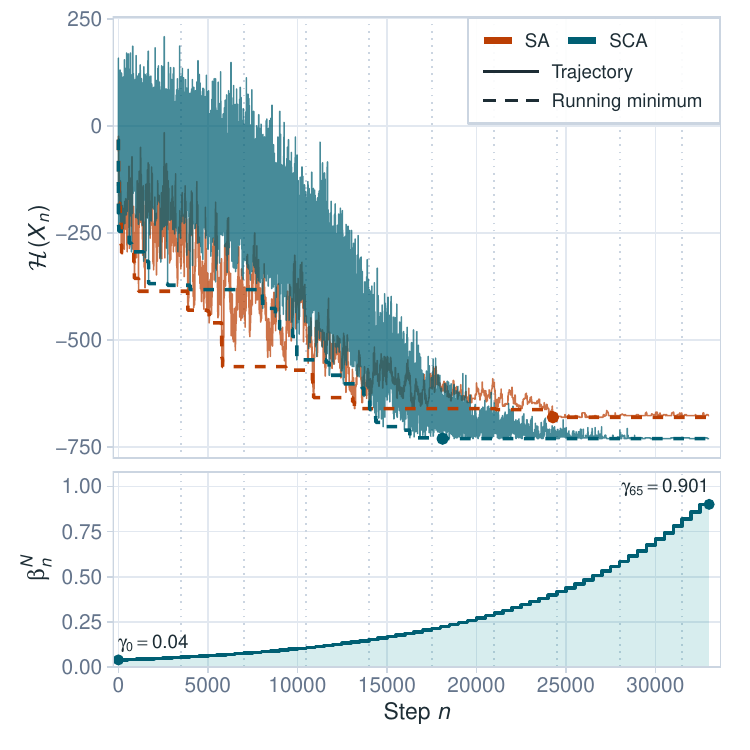}\\[2pt]
  {\small (a)}
\end{minipage}\hfill
\begin{minipage}[t]{0.485\textwidth}
  \centering
  \includegraphics[width=\linewidth]{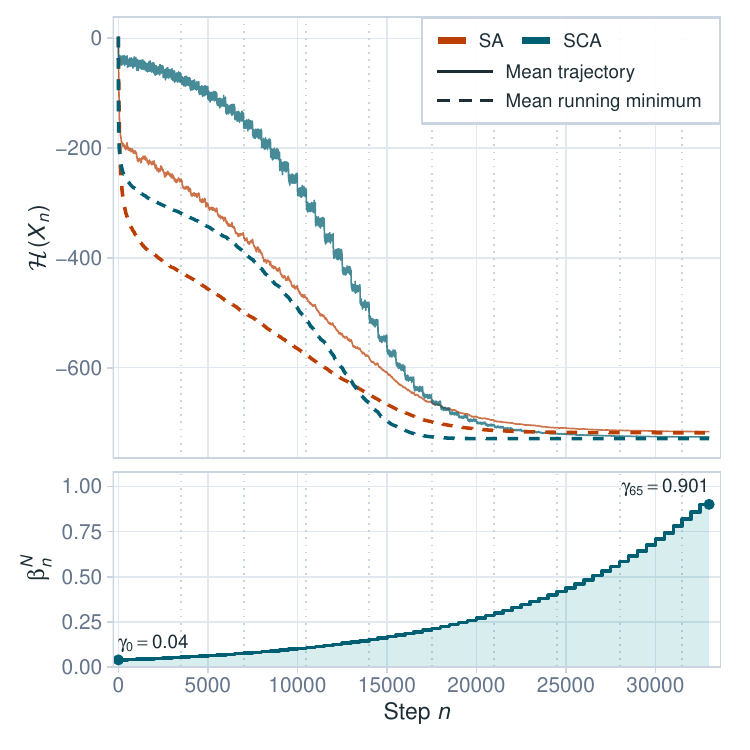}\\[2pt]
  {\small (b)}
\end{minipage}
\caption{Comparison of classical Metropolis simulated annealing (SA) and the SCA under the universally robust cooling schedule~\Rfeq{universal-schedule} for the realization of the zero-field Ising Hamiltonian~\Rfeq{Ising-Hamiltonian} on $|\Lambda| = 100$ vertices from Figure~\ref{fig:DA-universal}, at the uniform spectral pinning threshold~\Rfeq{q-underline-def} with $q_x = \underline{q}_x(\vno) = \lambda / 2 \approx 9.628$ for each $x$ in $\Lambda$. With the same parameters $M = 500$, $\gamma_0 = 0.04$, and $\vep = 0.65$, the schedule $\beta^N$ (bottom panels) has $r = 66$ plateaus, horizon $N = 33{,}000$, and final inverse temperature $\gamma_{65} \approx 0.901$. (a)~A single run of each chain from the shared initial configuration $X_0$ of Figure~\ref{fig:DA-universal}(a), showing $\cH(X_n)$ (solid) and the running minimum $\min_{0 \le m \le n} \cH(X_m)$ (dashed), with dots marking the first step at which each trajectory attains its minimum; the minimum and terminal ($n = N$) energies are $-680$ and $-676$ for SA, whereas SCA attains $-730$ for both. (b)~Sample means of $\cH(X_n)$ and of the running minimum over $500$ runs of each chain from the shared initial configurations of Figure~\ref{fig:DA-universal}(b); the mean minimum and mean terminal energies are $-718.5$ and $-716.4$ for SA, compared with $-729.3$ and $-726.2$ for SCA.}
\label{fig:SCA-universal}
\end{figure}

Suppose now that $\qvec$ in $\Rp^\Lambda$ satisfies $\arg\min \USCA = \GS$ (for instance, under the hypotheses of Theorem~\ref{thm:Okuyama-corrected}) and that $D(E, \VSCA) > 0$. By Proposition~\ref{prop:SCA-LDP}, $(\PSCA_{\beta, \qvec})_{\beta \in \Rp}$ satisfies Hypothesis $\mathrm{LDP}(a_{\sss\mathrm{SCA}})$ on $E$ with irreducible rate function $\VSCA$ and constant $a_{\sss\mathrm{SCA}} = 2^{-|\Lambda|}$. Hence Theorem~\ref{thm:GSA-universal} applies directly to the time-inhomogeneous SCA under the universally robust schedule~\Rfeq{universal-schedule} for every initial inverse temperature $\gamma_0 > 0$, with a constant $C > 0$ depending only on $|\Lambda|$. In particular, choosing $\eta$ in $\bigl(0, \min_{\tauvec \in E \setminus \GS} \USCA(\tauvec)\bigr]$, we obtain from~\Rfeq{thm63-bound-N} an upper bound on $\max_{\sigmavec \in E} \mP_{(\beta^N)}(X_N \notin \GS \mid X_0 = \sigmavec)$ with optimal polynomial decay exponent $1 / D(E, \VSCA)$. For Metropolis SA and the DA algorithm, the difficulty $D(E, \VDA)$ is determined solely by $\cH$ (Section~\ref{sec:DA-LDP}), whereas for the SCA the difficulty $D(E, \VSCA)$ depends on $\qvec$. The pinning parameters must be large enough to ensure $\arg\min \USCA = \GS$; however, as $\min_{x \in \Lambda} q_x \to \infty$, the virtual energy $\USCA$ eventually coincides with $\cH - \min \cH$ by~\Rfeq{tildeU-from-H} and~\Rfeq{USCA-closed-form} while every off-diagonal cost in~\Rfeq{VSCA-local} grows without bound, so that $D(E, \VSCA) \to \infty$ and $1 / D(E, \VSCA) \to 0$. Figure~\ref{fig:SCA-universal} compares the SCA at the uniform spectral pinning threshold $q_x = \underline{q}_x(\vno) = \lambda / 2$ with classical Metropolis SA on the Ising instance and cooling schedule~\Rfeq{universal-schedule} of Figure~\ref{fig:DA-universal}.

\subsection{The antiferromagnetic Ising model on the complete graph}\label{sec:AF-complete}

In this subsection, we let $n = |\Lambda| \ge 2$ and analyze the SCA for the antiferromagnetic Ising model on the complete graph $K_n$ with a uniform external field and a uniform nonnegative pinning parameter, extending Example~\ref{ex:small-q-counterexample}. Expressing the effective potential in terms of the total magnetization allows us to determine the critical pinning threshold and characterize the virtual energy landscape across all pinning regimes. Comparing this threshold with the sufficient condition of Theorem~\ref{thm:Okuyama-corrected} further shows that the spectral bound is tight up to an additive constant at zero external field, whereas field-independent pinning bounds become conservative under strong external fields.

For $h \ge 0$ and $q$ in $\Rp$, we define the couplings, external fields, and pinning parameters by
\begin{equation}\lbeq{AF-Kn-couplings}
J_{x, y} = -1 \quad \text{for distinct } x, y \in \Lambda, \qquad J_{x, x} = 0, \quad h_x = h, \quad q_x = q \quad \text{for } x \in \Lambda.
\end{equation}
The case $h < 0$ follows similarly by a global spin-flip argument. To indicate the dependence on $q$, we write $\tilde{\cH}_q$, $\tilde{U}_q$, and $\USCA_q$ in place of $\tilde{\cH}$, $\tilde{U}$, and $\USCA$, and we denote by $\sigmavec_+ = (+1)_{x \in \Lambda}$ and $\sigmavec_- = (-1)_{x \in \Lambda}$ the two homogeneous configurations in $E$.

In order to describe the energy landscape of $\cH$, for each configuration $\sigmavec$ in $E$ we define its total magnetization $S(\sigmavec)$ and the number $p(\sigmavec)$ of $+1$ spins in $\sigmavec$ by letting
\begin{equation}\lbeq{magnetization-def}
S(\sigmavec) = \sum_{x \in \Lambda} \sigma_x, \qquad p(\sigmavec) = \bigl|\{x \in \Lambda : \sigma_x = +1\}\bigr|.
\end{equation}
As $\sigmavec$ varies over $E$, the quantities $p(\sigmavec)$ and $S(\sigmavec) = 2p(\sigmavec) - n$ range over $\{0, 1, \dots, n\}$ and $\{-n, -n + 2, \dots, n\}$, respectively. For each $\sigmavec$ in $E$, the relation $\sum_{x, y \in \Lambda} J_{x, y} \sigma_x \sigma_y = n - S(\sigmavec)^2$ implies that the Ising Hamiltonian~\Rfeq{Ising-Hamiltonian} is given by
\begin{align}
\cH(\sigmavec)
&= \frac{1}{2}\bigl(S(\sigmavec)^2 - n\bigr) - h S(\sigmavec) \nn \\
&= 2\Bigl(p(\sigmavec) - \frac{n + h}{2}\Bigr)^2 - \frac{n + h^2}{2}. \lbeq{AF-H-magnetization}
\end{align}

Since $n \ge 2$ and $h \ge 0$ imply $\frac{n + h}{2} \ge 1$, the quadratic expression in~\Rfeq{AF-H-magnetization} is minimized over $p(\sigmavec)$ in $\{0, 1, \dots, n\}$ at
\begin{equation}\lbeq{AF-p0-def}
p_0 = \min\Bigl\{\Bigl\lfloor \frac{n + h + 1}{2} \Bigr\rfloor, \, n\Bigr\},
\end{equation}
with a tie at $p_0 - 1$ if and only if $\frac{n + h}{2} = p_0 - \frac{1}{2}$. Consequently, the ground-state set $\GS$ and the minimum energy of $\cH$ are given by
\begin{equation}\lbeq{AF-GS-characterization}
\GS =
\begin{cases}
\bigl\{\sigmavec \in E : p(\sigmavec) \in \{p_0 - 1, p_0\}\bigr\} & \text{if } 0 \le h \le n - 1 \text{ and } n + h \text{ is an odd integer}, \\
\bigl\{\sigmavec \in E : p(\sigmavec) = p_0\bigr\} & \text{otherwise},
\end{cases}
\end{equation}
and
\begin{equation}\lbeq{AF-min-H}
\min_{\xivec \in E} \cH(\xivec) = 2\Bigl(\frac{n + h}{2} - p_0\Bigr)^2 - \frac{n + h^2}{2}.
\end{equation}
In particular, by~\Rfeq{AF-p0-def} and~\Rfeq{AF-GS-characterization}, $\sigmavec_-$ does not belong to $\GS$ for any $h \ge 0$, whereas $\sigmavec_+$ belongs to $\GS$ if and only if $h \ge n - 1$, with $\GS = \{\sigmavec_+\}$ when $h > n - 1$. By contrast, equation~\Rfeq{AF-H-magnetization} gives $\arg\max \cH = \{\sigmavec_+, \sigmavec_-\}$ when $h = 0$ and $\arg\max \cH = \{\sigmavec_-\}$ when $h > 0$.

For each $\sigmavec$ in $E$ and each $x$ in $\Lambda$, the cavity field is given by $\tilde{h}_x(\sigmavec) = -\sum_{y \in \Lambda \setminus \{x\}} \sigma_y + h = -S(\sigmavec) + h + \sigma_x$, so that
\begin{equation}\lbeq{AF-local-fields}
\tilde{h}_x(\sigmavec) + q\sigma_x = -S(\sigmavec) + h + (q + 1)\sigma_x.
\end{equation}
For all $\sigmavec$ and $\tauvec$ in $E$, substituting~\Rfeq{AF-local-fields} into the second line of~\Rfeq{extended-H} and using the identity $\sum_{x \in \Lambda} \sigma_x \tau_x = n - 2|D_{\sigmavec, \tauvec}|$ yields
\begin{align}
\tilde{\cH}_q(\sigmavec, \tauvec)
&= \frac{1}{2} S(\sigmavec) S(\tauvec) - \frac{h}{2}\bigl(S(\sigmavec) + S(\tauvec)\bigr) - \frac{q + 1}{2} \sum_{x \in \Lambda} \sigma_x \tau_x \nn \\
&= \frac{1}{2} S(\sigmavec) S(\tauvec) - \frac{h}{2}\bigl(S(\sigmavec) + S(\tauvec)\bigr) - \frac{n(q + 1)}{2} + (q + 1) |D_{\sigmavec, \tauvec}|. \lbeq{AF-tildeH-exact}
\end{align}

\begin{lemma}\label{lem:AF-tildeU}
For the antiferromagnetic Ising model~\Rfeq{AF-Kn-couplings} on $K_n$ ($n \ge 2$) with $h \ge 0$ and $q$ in $\Rp$, the effective potential $\tilde{U}_q$ depends on $\sigmavec$ in $E$ only through $S(\sigmavec)$ and is given by
\begin{equation}\lbeq{AF-tildeU-piecewise}
\tilde{U}_q(\sigmavec) =
\begin{cases}
\dpst \frac{1}{2}\bigl(n - h - (q + 1)\bigr) S(\sigmavec) - \frac{n h}{2} & \text{if } S(\sigmavec) < h - (q + 1), \\[10pt]
\dpst \cH(\sigmavec) - \frac{n q}{2} & \text{if } |S(\sigmavec) - h| \le q + 1, \\[10pt]
\dpst -\frac{1}{2}\bigl(n + h - (q + 1)\bigr) S(\sigmavec) + \frac{n h}{2} & \text{if } S(\sigmavec) > h + (q + 1).
\end{cases}
\end{equation}
Moreover, in the three cases of~\Rfeq{AF-tildeU-piecewise}, the minimum $\tilde{U}_q(\sigmavec) = \min_{\tauvec \in E} \tilde{\cH}_q(\sigmavec, \tauvec)$ is attained at $\tauvec = \sigmavec_+$, $\tauvec = \sigmavec$, and $\tauvec = \sigmavec_-$, respectively.
\end{lemma}

\begin{proof}
For each $\sigmavec$ in $E$, equations~\Rfeq{tildeU-explicit} and~\Rfeq{AF-local-fields} give $\tilde{U}_q(\sigmavec) = -\frac{1}{2} \sum_{x \in \Lambda} |S(\sigmavec) - h - (q + 1)\sigma_x| - \frac{h}{2} S(\sigmavec)$. Since $S(\sigmavec) = 2p(\sigmavec) - n$, the configuration $\sigmavec$ has $p(\sigmavec) = \frac{1}{2}\bigl(n + S(\sigmavec)\bigr)$ vertices with $\sigma_x = +1$ and $n - p(\sigmavec) = \frac{1}{2}\bigl(n - S(\sigmavec)\bigr)$ vertices with $\sigma_x = -1$. Partitioning the sum over $\Lambda$ according to the sign of $\sigma_x$ shows that $\tilde{U}_q$ depends on $\sigmavec$ only through $S(\sigmavec)$ and satisfies
\begin{align}
\tilde{U}_q(\sigmavec)
&= -\frac{1}{4}\bigl(n + S(\sigmavec)\bigr)\bigl|S(\sigmavec) - h - (q + 1)\bigr| \nn \\
&\quad - \frac{1}{4}\bigl(n - S(\sigmavec)\bigr)\bigl|S(\sigmavec) - h + (q + 1)\bigr| - \frac{h}{2} S(\sigmavec). \lbeq{AF-tildeU-abs}
\end{align}

To obtain~\Rfeq{AF-tildeU-piecewise}, we set $s = S(\sigmavec)$ and use $q + 1 > 0$ to remove the absolute values in~\Rfeq{AF-tildeU-abs} in each of the three cases. If $s < h - (q + 1)$, then $s - h - (q + 1) < s - h + (q + 1) < 0$, so $(n + s)|s - h - (q + 1)| + (n - s)|s - h + (q + 1)| = -2n(s - h) + 2(q + 1)s$, which gives the first branch of~\Rfeq{AF-tildeU-piecewise}. If $|s - h| \le q + 1$, then $s - h - (q + 1) \le 0 \le s - h + (q + 1)$, so this sum equals $2n(q + 1) - 2s(s - h)$; substituting this expression into~\Rfeq{AF-tildeU-abs} yields $\frac{1}{2}s^2 - h s - \frac{n(q + 1)}{2} = \cH(\sigmavec) - \frac{n q}{2}$ by~\Rfeq{AF-H-magnetization}, giving the second branch of~\Rfeq{AF-tildeU-piecewise}. If $s > h + (q + 1)$, then $0 < s - h - (q + 1) < s - h + (q + 1)$, so the same sum equals $2n(s - h) - 2(q + 1)s$, giving the third branch of~\Rfeq{AF-tildeU-piecewise}. Finally, evaluating the first line of~\Rfeq{AF-tildeH-exact} at $\tauvec = \sigmavec_+$ and $\tauvec = \sigmavec_-$ (where $S(\sigmavec_\pm) = \pm n$) and applying~\Rfeq{extended-H-diag} at $\tauvec = \sigmavec$ shows that the three branches of~\Rfeq{AF-tildeU-piecewise} coincide with $\tilde{\cH}_q(\sigmavec, \sigmavec_+)$, $\tilde{\cH}_q(\sigmavec, \sigmavec)$, and $\tilde{\cH}_q(\sigmavec, \sigmavec_-)$, respectively, so $\min_{\tauvec \in E} \tilde{\cH}_q(\sigmavec, \tauvec)$ is attained at $\tauvec = \sigmavec_+$, $\tauvec = \sigmavec$, and $\tauvec = \sigmavec_-$ in the respective cases.
\end{proof}

By Lemma~\ref{lem:AF-tildeU}, for each $\sigmavec$ in $E$, the effective potential $\tilde{U}_q(\sigmavec)$ coincides with $\cH(\sigmavec) - \frac{n q}{2}$ when $S(\sigmavec)$ belongs to $[h - (q + 1), h + (q + 1)]$; outside this interval, it reduces to $\tilde{\cH}_q(\sigmavec, \sigmavec_+)$ for $S(\sigmavec) < h - (q + 1)$ and to $\tilde{\cH}_q(\sigmavec, \sigmavec_-)$ for $S(\sigmavec) > h + (q + 1)$. The functions $\sigmavec \mapsto \tilde{\cH}_q(\sigmavec, \sigmavec_+)$ and $\sigmavec \mapsto \tilde{\cH}_q(\sigmavec, \sigmavec_-)$ are affine in the total magnetization and take the values $\tilde{\cH}_q(\sigmavec_-, \sigmavec_+)$ and $\tilde{\cH}_q(\sigmavec_+, \sigmavec_-)$ at the extreme configurations $\sigmavec_-$ and $\sigmavec_+$, respectively. To compare these opposite-spin values with the minimum of $\tilde{\cH}_q$ on the diagonal, let $\zetavec$ belong to $\GS$. Combining~\Rfeq{extended-H-diag} with~\Rfeq{AF-min-H} gives
\begin{equation}\lbeq{AF-tildeH-diag-GS}
\tilde{\cH}_q(\zetavec, \zetavec) = \min_{\xivec \in E} \tilde{\cH}_q(\xivec, \xivec) = 2\Bigl(\frac{n + h}{2} - p_0\Bigr)^2 - \frac{h^2}{2} - \frac{n(q + 1)}{2},
\end{equation}
and evaluating~\Rfeq{AF-tildeH-exact} at $(\sigmavec_-, \sigmavec_+)$ and $(\sigmavec_+, \sigmavec_-)$, where $S(\sigmavec_\pm) = \pm n$ and $|D_{\sigmavec_-, \sigmavec_+}| = |D_{\sigmavec_+, \sigmavec_-}| = n$, yields
\begin{equation}\lbeq{AF-tildeH-antialigned}
\tilde{\cH}_q(\sigmavec_-, \sigmavec_+) = \tilde{\cH}_q(\sigmavec_+, \sigmavec_-) = -\frac{n^2}{2} + \frac{n(q + 1)}{2}.
\end{equation}
Subtracting~\Rfeq{AF-tildeH-diag-GS} from~\Rfeq{AF-tildeH-antialigned}, we obtain
\begin{equation}\lbeq{AF-antialigned-minus-GS}
\tilde{\cH}_q(\sigmavec_-, \sigmavec_+) - \tilde{\cH}_q(\zetavec, \zetavec) = n(q - q_{\sss\mathrm{c}}),
\end{equation}
where the \textit{critical pinning parameter} $q_{\sss\mathrm{c}}$ is defined by
\begin{equation}\lbeq{AF-qc-def}
q_{\sss\mathrm{c}} = \frac{n}{2} - 1 + \frac{2}{n}\Bigl(\frac{n + h}{2} - p_0\Bigr)^2 - \frac{h^2}{2n}.
\end{equation}
As verified in the proof of Theorem~\ref{thm:AF-phase-transition}, the parameter $q_{\sss\mathrm{c}}$ is positive if and only if $n \ge 3$ and $0 \le h < n - 1$, zero if and only if either $h = n - 1$ or $n = 2$ with $0 \le h < 1$, and negative if and only if $h > n - 1$.

\begin{figure}[t]
\centering
\includegraphics{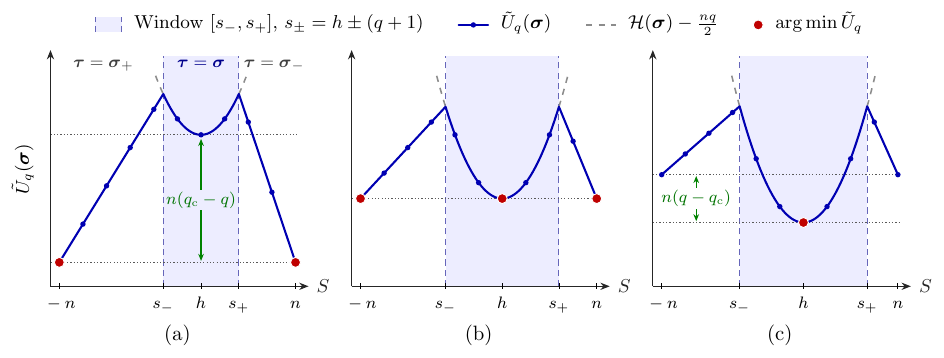}
\caption{Effective potential $\tilde{U}_q(\sigmavec)$ in~\Rfeq{AF-tildeU-piecewise} as a function of the total magnetization $S = S(\sigmavec)$ for the antiferromagnetic Ising model~\Rfeq{AF-Kn-couplings} on $K_{10}$ ($n = 10$) with $h = 2$ (critical pinning parameter $q_{\sss\mathrm{c}} = 3.8$ by~\Rfeq{AF-qc-def}), plotted on a common vertical scale for (a)~$q = 2.2 < q_{\sss\mathrm{c}}$ (subcritical), (b)~$q = q_{\sss\mathrm{c}}$ (critical), and (c)~$q = 4.4 > q_{\sss\mathrm{c}}$ (supercritical). With $s_\pm = h \pm (q + 1)$, the minimum $\tilde{U}_q(\sigmavec) = \min_{\tauvec \in E} \tilde{\cH}_q(\sigmavec, \tauvec)$ is attained at $\tauvec = \sigmavec_+$ for $S < s_-$, at $\tauvec = \sigmavec$ for $S$ in $[s_-, s_+]$, and at $\tauvec = \sigmavec_-$ for $S > s_+$.}
\label{fig:AF-effective-potential}
\end{figure}

Since $\sigmavec_-$ does not belong to $\GS$ for any $h \ge 0$, the pair $(\sigmavec_-, \sigmavec_+)$ lies in $(E \times E) \setminus (\GS \times \GS)$. By~\Rfeq{AF-antialigned-minus-GS} and Proposition~\ref{prop:NSC-GS}(iii), the condition $q > q_{\sss\mathrm{c}}$ is necessary for $\arg\min \USCA_q = \GS$ (and hence also for the strict off-diagonal inequality~\Rfeq{strict-off-diag-cond}). Theorem~\ref{thm:AF-phase-transition} shows that $q > q_{\sss\mathrm{c}}$ is also sufficient and characterizes $\arg\min \USCA_q$ for all $q$ in $\Rp$ (see Figure~\ref{fig:AF-effective-potential}).

\begin{theorem}\label{thm:AF-phase-transition}
For the antiferromagnetic Ising model~\Rfeq{AF-Kn-couplings} on $K_n$ ($n \ge 2$) with $h \ge 0$ and $q$ in $\Rp$, let $q_{\sss\mathrm{c}}$ be defined by~\Rfeq{AF-qc-def}.
\begin{enumerate}[(i)]
\item If $0 \le q < q_{\sss\mathrm{c}}$, then $\arg\min \tilde{\cH}_q = \bigl\{(\sigmavec_-, \sigmavec_+), (\sigmavec_+, \sigmavec_-)\bigr\}$, $\arg\min \USCA_q = \{\sigmavec_+, \sigmavec_-\}$, and $\USCA_q(\zetavec) = n(q_{\sss\mathrm{c}} - q) > 0$ for every $\zetavec$ in $\GS$.

\item If $q = q_{\sss\mathrm{c}}$, then $\min \tilde{\cH}_{q_{\sss\mathrm{c}}} = \tilde{\cH}_{q_{\sss\mathrm{c}}}(\zetavec, \zetavec) = \tilde{\cH}_{q_{\sss\mathrm{c}}}(\sigmavec_-, \sigmavec_+)$ for every $\zetavec$ in $\GS$, with $\arg\min \USCA_{q_{\sss\mathrm{c}}} = \GS \cup \{\sigmavec_+, \sigmavec_-\}$ when $0 \le h < n - 1$ and $\arg\min \USCA_{q_{\sss\mathrm{c}}} = E$ when $h = n - 1$.

\item If $q > q_{\sss\mathrm{c}}$, then $\arg\min \tilde{\cH}_q = \bigl\{(\zetavec, \zetavec) : \zetavec \in \GS\bigr\}$, $\arg\min \USCA_q = \GS$, and $\USCA_q$ is given at each $\sigmavec$ in $E$ by
\begin{equation}\lbeq{AF-USCA-supercritical}
\USCA_q(\sigmavec) =
\begin{cases}
\dpst n(q - q_{\sss\mathrm{c}}) + \frac{1}{2}\bigl(n - h - (q + 1)\bigr)\bigl(S(\sigmavec) + n\bigr) & \text{if } S(\sigmavec) < h - (q + 1), \\[10pt]
\dpst \cH(\sigmavec) - \min_{\xivec \in E} \cH(\xivec) & \text{if } |S(\sigmavec) - h| \le q + 1, \\[10pt]
\dpst n(q - q_{\sss\mathrm{c}}) + \frac{1}{2}\bigl(n + h - (q + 1)\bigr)\bigl(n - S(\sigmavec)\bigr) & \text{if } S(\sigmavec) > h + (q + 1).
\end{cases}
\end{equation}
\end{enumerate}
In particular, $\arg\min \USCA_q = \GS$ holds if and only if $q > q_{\sss\mathrm{c}}$.
\end{theorem}

\begin{proof}
Fix an arbitrary ground state $\zetavec$ in $\GS$. Expanding the square in~\Rfeq{AF-qc-def} cancels the $\pm \frac{h^2}{2n}$ terms and yields
\begin{equation}\lbeq{AF-prf-qc-plus-1}
q_{\sss\mathrm{c}} + 1 = \frac{n^2 - 2n p_0 + 2p_0^2}{n} + \frac{n - 2p_0}{n} h,
\end{equation}
from which subtracting $1$ and multiplying by $n$ gives
\begin{equation}\lbeq{AF-prf-qc-sign}
n q_{\sss\mathrm{c}} = 2p_0(n - 1 - p_0) + (2p_0 - n)(2p_0 - n + 1 - h).
\end{equation}
When $h \ge n - 1$, equation~\Rfeq{AF-p0-def} gives $p_0 = n$, so~\Rfeq{AF-prf-qc-plus-1} reduces to $q_{\sss\mathrm{c}} = n - 1 - h$; thus $q_{\sss\mathrm{c}} = 0$ if $h = n - 1$ and $q_{\sss\mathrm{c}} < 0$ if $h > n - 1$. When $0 \le h < n - 1$, we have $\frac{n + 1}{2} \le \frac{n + h + 1}{2} < n$, so $p_0 = \bigl\lfloor \frac{n + h + 1}{2} \bigr\rfloor$ satisfies $\frac{n}{2} \le p_0 \le n - 1$ and $p_0 > \frac{n + h - 1}{2}$, which implies $2p_0 - n + 1 - h > 0$ and $p_0 - h > \frac{n - 1 - h}{2} > 0$. Since $p_0 \ge 1$, $n - 1 - p_0 \ge 0$, $2p_0 - n \ge 0$, and $2p_0 - n + 1 - h > 0$, both terms on the right-hand side of~\Rfeq{AF-prf-qc-sign} are nonnegative, and both vanish if and only if $n - 1 - p_0 = 0$ and $2p_0 - n = 0$, that is, $n = 2$ and $p_0 = 1$ (equivalently, $n = 2$ and $0 \le h < 1$). If $n \ge 3$ and $0 \le h < n - 1$, then $(n - 1 - p_0) + (2p_0 - n) = p_0 - 1 \ge \frac{n}{2} - 1 > 0$, so $q_{\sss\mathrm{c}} > 0$. These two cases establish the sign trichotomy of $q_{\sss\mathrm{c}}$ stated after~\Rfeq{AF-qc-def}; in particular, $q_{\sss\mathrm{c}}$ belongs to $\Rp$ if and only if $0 \le h \le n - 1$. We now analyze the regimes $q = q_{\sss\mathrm{c}}$, $0 \le q < q_{\sss\mathrm{c}}$, and $q > q_{\sss\mathrm{c}}$ in three steps.

\smallskip\noindent
\textit{Step~1.}
Assume that $0 \le h \le n - 1$, which is the range of $h \ge 0$ where $q_{\sss\mathrm{c}}$ belongs to $\Rp$. At $q = q_{\sss\mathrm{c}}$, equations~\Rfeq{extended-H-diag}, \Rfeq{AF-tildeH-antialigned}, and~\Rfeq{AF-antialigned-minus-GS} give
\begin{equation}
\tilde{\cH}_{q_{\sss\mathrm{c}}}(\zetavec, \zetavec) = \min_{\xivec \in E} \cH(\xivec) - \frac{n q_{\sss\mathrm{c}}}{2} = \tilde{\cH}_{q_{\sss\mathrm{c}}}(\sigmavec_-, \sigmavec_+) = -\frac{n^2}{2} + \frac{n(q_{\sss\mathrm{c}} + 1)}{2}.
\end{equation}
Subtracting $\tilde{\cH}_{q_{\sss\mathrm{c}}}(\zetavec, \zetavec)$ from the three branches of~\Rfeq{AF-tildeU-piecewise} at $q = q_{\sss\mathrm{c}}$ shows that, for every $\sigmavec$ in $E$,
\begin{equation}\lbeq{AF-prf-crit-branches}
\tilde{U}_{q_{\sss\mathrm{c}}}(\sigmavec) - \tilde{\cH}_{q_{\sss\mathrm{c}}}(\zetavec, \zetavec) =
\begin{cases}
\dpst \frac{1}{2}\bigl(n - h - (q_{\sss\mathrm{c}} + 1)\bigr)\bigl(S(\sigmavec) + n\bigr) & \text{if } S(\sigmavec) < h - (q_{\sss\mathrm{c}} + 1), \\[10pt]
\dpst \cH(\sigmavec) - \min_{\xivec \in E} \cH(\xivec) & \text{if } |S(\sigmavec) - h| \le q_{\sss\mathrm{c}} + 1, \\[10pt]
\dpst \frac{1}{2}\bigl(n + h - (q_{\sss\mathrm{c}} + 1)\bigr)\bigl(n - S(\sigmavec)\bigr) & \text{if } S(\sigmavec) > h + (q_{\sss\mathrm{c}} + 1),
\end{cases}
\end{equation}
where~\Rfeq{AF-prf-qc-plus-1} implies
\begin{equation}\lbeq{AF-prf-crit-slopes}
n - h - (q_{\sss\mathrm{c}} + 1) = \frac{2(n - p_0)(p_0 - h)}{n}, \qquad n + h - (q_{\sss\mathrm{c}} + 1) = \frac{2p_0(n + h - p_0)}{n}.
\end{equation}

First suppose that $0 \le h < n - 1$. Since $1 \le p_0 \le n - 1$ and $p_0 - h > 0$, both quantities in~\Rfeq{AF-prf-crit-slopes} are strictly positive, and hence $-n < h - (q_{\sss\mathrm{c}} + 1) < h + (q_{\sss\mathrm{c}} + 1) < n$. Because $-n \le S(\sigmavec) \le n$ for every $\sigmavec$ in $E$, each branch of~\Rfeq{AF-prf-crit-branches} is nonnegative: the first branch vanishes if and only if $S(\sigmavec) = -n$ ($\sigmavec = \sigmavec_-$), the third branch vanishes if and only if $S(\sigmavec) = n$ ($\sigmavec = \sigmavec_+$), and any zero in the second branch belongs to $\GS$. Conversely, the inequalities $S(\sigmavec_-) = -n < h - (q_{\sss\mathrm{c}} + 1)$ and $S(\sigmavec_+) = n > h + (q_{\sss\mathrm{c}} + 1)$ show that $\sigmavec_-$ and $\sigmavec_+$ attain $0$ in~\Rfeq{AF-prf-crit-branches}, while~\Rfeq{tildeU-on-GS} gives $\tilde{U}_{q_{\sss\mathrm{c}}}(\xivec) = \tilde{\cH}_{q_{\sss\mathrm{c}}}(\zetavec, \zetavec)$ for every $\xivec$ in $\GS$. Thus $\tilde{U}_{q_{\sss\mathrm{c}}}(\sigmavec) \ge \tilde{\cH}_{q_{\sss\mathrm{c}}}(\zetavec, \zetavec)$ for all $\sigmavec$ in $E$, with equality if and only if $\sigmavec$ belongs to $\GS \cup \{\sigmavec_+, \sigmavec_-\}$.

Next suppose that $h = n - 1$, where $p_0 = n$ and $q_{\sss\mathrm{c}} = 0$. Here $n - h - (q_{\sss\mathrm{c}} + 1) = 0$, so the first branch of~\Rfeq{AF-prf-crit-branches} vanishes identically; the third branch $S(\sigmavec) > n$ is empty; and the second branch $|S(\sigmavec) - (n - 1)| \le 1$ consists of all $\sigmavec$ in $E$ with $p(\sigmavec)$ in $\{n - 1, n\}$, which coincides with $\GS$ by~\Rfeq{AF-GS-characterization}. Hence $\tilde{U}_{q_{\sss\mathrm{c}}}(\sigmavec) = \tilde{\cH}_{q_{\sss\mathrm{c}}}(\zetavec, \zetavec)$ for every $\sigmavec$ in $E$.

Combining both cases shows that, for every $h$ in $[0, n - 1]$ and all $\sigmavec$ and $\tauvec$ in $E$,
\begin{equation}\lbeq{AF-prf-crit-lb}
\tilde{\cH}_{q_{\sss\mathrm{c}}}(\sigmavec, \tauvec) \ge \min_{\etavec \in E} \tilde{\cH}_{q_{\sss\mathrm{c}}}(\sigmavec, \etavec) = \tilde{U}_{q_{\sss\mathrm{c}}}(\sigmavec) \ge \tilde{\cH}_{q_{\sss\mathrm{c}}}(\zetavec, \zetavec) = \tilde{\cH}_{q_{\sss\mathrm{c}}}(\sigmavec_-, \sigmavec_+).
\end{equation}
In particular, $\min \tilde{\cH}_{q_{\sss\mathrm{c}}} = \min_{\xivec \in E} \tilde{U}_{q_{\sss\mathrm{c}}}(\xivec) = \tilde{\cH}_{q_{\sss\mathrm{c}}}(\zetavec, \zetavec) = \tilde{\cH}_{q_{\sss\mathrm{c}}}(\sigmavec_-, \sigmavec_+)$, and Proposition~\ref{prop:SCA-virtual-energy} gives $\USCA_{q_{\sss\mathrm{c}}}(\sigmavec) = \tilde{U}_{q_{\sss\mathrm{c}}}(\sigmavec) - \tilde{\cH}_{q_{\sss\mathrm{c}}}(\zetavec, \zetavec)$ for each $\sigmavec$ in $E$. Since $\zetavec$ in $\GS$ was arbitrary, the equality conditions above establish part~(ii).

\smallskip\noindent
\textit{Step~2.}
Suppose that $0 \le q < q_{\sss\mathrm{c}}$. Then $q_{\sss\mathrm{c}} > 0$, so $n \ge 3$ and $0 \le h < n - 1$. For all $\sigmavec$ and $\tauvec$ in $E$, equations~\Rfeq{AF-tildeH-exact} and~\Rfeq{AF-tildeH-antialigned} give
\begin{equation}\lbeq{AF-prf-shift-anti}
\tilde{\cH}_q(\sigmavec, \tauvec) - \tilde{\cH}_q(\sigmavec_-, \sigmavec_+) = \bigl(\tilde{\cH}_{q_{\sss\mathrm{c}}}(\sigmavec, \tauvec) - \tilde{\cH}_{q_{\sss\mathrm{c}}}(\sigmavec_-, \sigmavec_+)\bigr) + (q_{\sss\mathrm{c}} - q)\bigl(n - |D_{\sigmavec, \tauvec}|\bigr).
\end{equation}
By~\Rfeq{AF-prf-crit-lb} and the inequality $q < q_{\sss\mathrm{c}}$, the right-hand side of~\Rfeq{AF-prf-shift-anti} is at least $(q_{\sss\mathrm{c}} - q)(n - |D_{\sigmavec, \tauvec}|) \ge 0$, which is strictly positive whenever $\tauvec \neq -\sigmavec$. When $\tauvec = -\sigmavec$, we have $S(-\sigmavec) = -S(\sigmavec)$ and $|D_{\sigmavec, -\sigmavec}| = n$, so~\Rfeq{AF-tildeH-exact} and~\Rfeq{AF-tildeH-antialigned} yield
\begin{equation}
\tilde{\cH}_q(\sigmavec, -\sigmavec) = -\frac{1}{2} S(\sigmavec)^2 + \frac{n(q + 1)}{2} = \tilde{\cH}_q(\sigmavec_-, \sigmavec_+) + \frac{1}{2}\bigl(n^2 - S(\sigmavec)^2\bigr) \ge \tilde{\cH}_q(\sigmavec_-, \sigmavec_+),
\end{equation}
with equality if and only if $|S(\sigmavec)| = n$; hence $\arg\min \tilde{\cH}_q = \{(\sigmavec_-, \sigmavec_+), (\sigmavec_+, \sigmavec_-)\}$. By Proposition~\ref{prop:SCA-virtual-energy}, a configuration $\sigmavec$ in $E$ minimizes $\USCA_q$ if and only if $(\sigmavec, \tauvec)$ minimizes $\tilde{\cH}_q$ for some $\tauvec$ in $E$, so $\arg\min \USCA_q = \{\sigmavec_+, \sigmavec_-\}$ and $\min_{\xivec \in E} \tilde{U}_q(\xivec) = \tilde{\cH}_q(\sigmavec_-, \sigmavec_+)$. Moreover, since $q \ge 0$, equation~\Rfeq{tildeU-on-GS} gives $\tilde{U}_q(\zetavec) = \tilde{\cH}_q(\zetavec, \zetavec)$, and subtracting $\tilde{\cH}_q(\sigmavec_-, \sigmavec_+)$ using~\Rfeq{AF-antialigned-minus-GS} yields $\USCA_q(\zetavec) = n(q_{\sss\mathrm{c}} - q) > 0$. Since $\zetavec$ in $\GS$ was arbitrary, part~(i) follows.

\smallskip\noindent
\textit{Step~3.}
Suppose that $q$ in $\Rp$ satisfies $q > q_{\sss\mathrm{c}}$. If $0 \le h \le n - 1$, then $q_{\sss\mathrm{c}}$ belongs to $\Rp$, and equations~\Rfeq{AF-tildeH-exact} and~\Rfeq{AF-tildeH-diag-GS} give
\begin{equation}\lbeq{AF-prf-shift-GS}
\tilde{\cH}_q(\sigmavec, \tauvec) - \tilde{\cH}_q(\zetavec, \zetavec) = \bigl(\tilde{\cH}_{q_{\sss\mathrm{c}}}(\sigmavec, \tauvec) - \tilde{\cH}_{q_{\sss\mathrm{c}}}(\zetavec, \zetavec)\bigr) + (q - q_{\sss\mathrm{c}})|D_{\sigmavec, \tauvec}|
\end{equation}
for all $\sigmavec$ and $\tauvec$ in $E$. By~\Rfeq{AF-prf-crit-lb} and the inequality $q > q_{\sss\mathrm{c}}$, the right-hand side of~\Rfeq{AF-prf-shift-GS} is at least $(q - q_{\sss\mathrm{c}})|D_{\sigmavec, \tauvec}|$, which is strictly positive whenever $\sigmavec \neq \tauvec$. If instead $h > n - 1$, then $\GS = \{\sigmavec_+\}$ (so $\zetavec = \sigmavec_+$), while at the boundary field $n - 1$ we have $q_{\sss\mathrm{c}} = 0$ and $\sigmavec_+$ belongs to $\GS$. Writing $\tilde{\cH}_{0, n-1}$ for the extended Hamiltonian~\Rfeq{AF-tildeH-exact} with pinning parameter $0$ and external field $n - 1$, we obtain from~\Rfeq{AF-tildeH-exact}
\begin{align}
\tilde{\cH}_q(\sigmavec, \tauvec) - \tilde{\cH}_q(\sigmavec_+, \sigmavec_+)
&= \bigl(\tilde{\cH}_{0, n-1}(\sigmavec, \tauvec) - \tilde{\cH}_{0, n-1}(\sigmavec_+, \sigmavec_+)\bigr) \nn \\
&\quad + \frac{h - (n - 1)}{2}\bigl(2n - S(\sigmavec) - S(\tauvec)\bigr) + q |D_{\sigmavec, \tauvec}| \lbeq{AF-prf-strong-field-shift}
\end{align}
for all $\sigmavec$ and $\tauvec$ in $E$. By~\Rfeq{AF-prf-crit-lb} applied at external field $n - 1$, the first term on the right-hand side of~\Rfeq{AF-prf-strong-field-shift} is nonnegative; since $q \ge 0$, $h > n - 1$, and $S(\sigmavec) + S(\tauvec) \le 2n$ with equality if and only if $(\sigmavec, \tauvec) = (\sigmavec_+, \sigmavec_+)$, we obtain $\tilde{\cH}_q(\sigmavec, \tauvec) > \tilde{\cH}_q(\sigmavec_+, \sigmavec_+)$ whenever $(\sigmavec, \tauvec) \neq (\sigmavec_+, \sigmavec_+)$, and in particular whenever $\sigmavec \neq \tauvec$.

In both field regimes, $\tilde{\cH}_q(\sigmavec, \tauvec) > \tilde{\cH}_q(\zetavec, \zetavec) = \min_{\xivec \in E} \tilde{\cH}_q(\xivec, \xivec)$ for all distinct $\sigmavec$ and $\tauvec$ in $E$, so~\Rfeq{strict-off-diag-cond}--\Rfeq{argmin-tildeH-diag} yield $\arg\min \tilde{\cH}_q = \{(\xivec, \xivec) : \xivec \in \GS\}$ and $\arg\min \USCA_q = \GS$. Consequently, Proposition~\ref{prop:SCA-virtual-energy} gives $\USCA_q(\sigmavec) = \tilde{U}_q(\sigmavec) - \tilde{\cH}_q(\zetavec, \zetavec)$ for each $\sigmavec$ in $E$. Subtracting $\tilde{\cH}_q(\zetavec, \zetavec) = \min_{\xivec \in E} \cH(\xivec) - \frac{n q}{2}$ from the second branch of~\Rfeq{AF-tildeU-piecewise}, and subtracting $\tilde{\cH}_q(\zetavec, \zetavec) = -\frac{n^2}{2} + \frac{n(q + 1)}{2} - n(q - q_{\sss\mathrm{c}})$ (from~\Rfeq{AF-tildeH-antialigned}--\Rfeq{AF-antialigned-minus-GS}) from the first and third branches of~\Rfeq{AF-tildeU-piecewise}, we obtain~\Rfeq{AF-USCA-supercritical}, establishing part~(iii). Finally, since $\sigmavec_-$ belongs to $\arg\min \USCA_q \setminus \GS$ whenever $0 \le q \le q_{\sss\mathrm{c}}$ by parts~(i) and~(ii), it follows from parts~(i)--(iii) that $\arg\min \USCA_q = \GS$ holds if and only if $q > q_{\sss\mathrm{c}}$.
\end{proof}

By Theorem~\ref{thm:AF-phase-transition}(i), in the subcritical regime $0 \le q < q_{\sss\mathrm{c}}$ (which occurs when $n \ge 3$ and $0 \le h < n - 1$), the set $\arg\min \USCA_q = \{\sigmavec_+, \sigmavec_-\}$ is disjoint from $\GS$ and contains $\arg\max \cH$. In the supercritical regime $q > q_{\sss\mathrm{c}}$, by contrast, Theorem~\ref{thm:AF-phase-transition}(iii) implies~\Rfeq{argmin-tildeH-diag}, and hence $\piSCA_{\beta, \qvec}$ converges to the uniform distribution on $\GS$ as $\beta \to \infty$ by~\Rfeq{piSCA-infty-unif}. In addition, equation~\Rfeq{AF-USCA-supercritical} shows that $\USCA_q$ coincides with $\cH - \min \cH$ on $\{\sigmavec \in E : |S(\sigmavec) - h| \le q + 1\}$ (and throughout $E$ if and only if $q \ge n - 1 + h$) and replaces the quadratic tails of $\cH - \min \cH$ outside this set with branches that are affine in the total magnetization.

We next compare the exact threshold $q_{\sss\mathrm{c}}$ with the sufficient pinning condition of Theorem~\ref{thm:Okuyama-corrected}. Since $-\Jvec$ is the adjacency matrix of $K_n$, its eigenvalues are $n - 1$ and $-1$, and hence
\begin{equation}\lbeq{AF-lambda}
\lambda = \lambda_{\max}(-\Jvec) = n - 1.
\end{equation}
For each subset $C$ of $\Lambda$, the threshold vector $\underline{\qvec}(C)$ in~\Rfeq{q-underline-def} satisfies $\underline{q}_x(C) = \frac{\lambda}{2} = \frac{n - 1}{2}$ for $x$ in $\Lambda \setminus C$ and $\underline{q}_x(C) = (n - 1) - \frac{|C| - 1}{2} = \frac{n - 1}{2} + \frac{n - |C|}{2} \ge \frac{n - 1}{2}$ for $x$ in $C$. Thus $\max_{x \in \Lambda} \underline{q}_x(C) \ge \frac{\lambda}{2}$ for every subset $C$ of $\Lambda$, with equality if and only if $C = \vno$ or $C = \Lambda$. Since $K_n$ has no isolated vertices for $n \ge 2$, the sharpest uniform condition given by Theorem~\ref{thm:Okuyama-corrected} is $q \ge \frac{\lambda}{2} = \frac{n - 1}{2}$, which ensures that $\arg\min \USCA_q = \GS$ independently of the external field $h$.

\begin{remark}\label{rem:AF-sharpness}
Writing $q_{\sss\mathrm{c}}(h)$ for $q_{\sss\mathrm{c}}$ in~\Rfeq{AF-qc-def} to indicate its dependence on $h$, we see from~\Rfeq{AF-min-H}, \Rfeq{AF-qc-def}, and~\Rfeq{AF-lambda} that the gap between the spectral threshold $\frac{\lambda}{2} = \frac{n - 1}{2}$ and $q_{\sss\mathrm{c}}(h)$ satisfies
\begin{equation}\lbeq{AF-lambda-gap}
\frac{\lambda}{2} - q_{\sss\mathrm{c}}(h) = -\frac{1}{n} \min_{\xivec \in E} \cH(\xivec) = \frac{1}{2} - \frac{2}{n}\Bigl(\frac{n + h}{2} - p_0\Bigr)^2 + \frac{h^2}{2n}
\end{equation}
for all $h \ge 0$. We examine this gap at zero external field and as $h$ increases:
\begin{enumerate}[(a)]
\item \textit{Worst-case tightness at zero external field.} At $h = 0$, we have $\frac{\lambda}{2} - q_{\sss\mathrm{c}}(0) = \frac{1}{2}$ when $n$ is even and $\frac{\lambda}{2} - q_{\sss\mathrm{c}}(0) = \frac{1}{2} - \frac{1}{2n}$ when $n$ is odd, so $\frac{\lambda}{2} - q_{\sss\mathrm{c}}(0)$ belongs to $[\frac{1}{3}, \frac{1}{2}]$ for every $n \ge 2$. Consequently, the field-independent threshold of Theorem~\ref{thm:Okuyama-corrected} is tight up to an additive constant of at most $\frac{1}{2}$. Indeed, at $h = 0$, setting $q = \frac{\lambda}{2} - \frac{1}{2} = \frac{n}{2} - 1 \ge 0$ gives $q \le q_{\sss\mathrm{c}}(0)$ and $\arg\min \USCA_q \neq \GS$ for every $n \ge 2$; for $n \ge 3$ and $0 \le q < q_{\sss\mathrm{c}}(0)$, Proposition~\ref{prop:SCA-virtual-energy} and Theorem~\ref{thm:AF-phase-transition}(i) show that $\piSCA_{\beta, \qvec}$ concentrates on $\arg\max \cH = \{\sigmavec_+, \sigmavec_-\}$ as $\beta \to \infty$.

\item \textit{Dependence on the external field.} Since $\cH(\xivec)$ in~\Rfeq{AF-H-magnetization} is affine in $h$ for each $\xivec$ in $E$, the function $h \mapsto \min_{\xivec \in E} \cH(\xivec)$ is continuous and piecewise affine on $\Rp$, and hence so is $q_{\sss\mathrm{c}}(h)$ by~\Rfeq{AF-lambda-gap}. By~\Rfeq{AF-prf-qc-plus-1}, $q_{\sss\mathrm{c}}(h)$ has slope $\frac{n - 2k}{n}$ on each subinterval of $[0, n - 1)$ where $p_0 = k$ is constant (with $\frac{n}{2} \le k \le n - 1$), and $q_{\sss\mathrm{c}}(h) = n - 1 - h$ for $h \ge n - 1$. Thus $q_{\sss\mathrm{c}}(h)$ is nonincreasing on $\Rp$: when $n$ is even, it equals $\frac{n}{2} - 1$ on $[0, 1]$ and is strictly decreasing on $[1, \infty)$; when $n$ is odd, it is strictly decreasing on $\Rp$. Moreover, since $0 \le \bigl(\frac{n + h}{2} - p_0\bigr)^2 \le \frac{1}{4}$ for all $h$ in $[0, n - 1]$, equation~\Rfeq{AF-lambda-gap} yields
\begin{equation}\lbeq{AF-gap-bounds}
\frac{1}{2} - \frac{1}{2n} + \frac{h^2}{2n} \le \frac{\lambda}{2} - q_{\sss\mathrm{c}}(h) \le \frac{1}{2} + \frac{h^2}{2n} \quad \text{for } 0 \le h \le n - 1,
\end{equation}
and $\frac{\lambda}{2} - q_{\sss\mathrm{c}}(h) = h - \frac{n - 1}{2}$ for $h \ge n - 1$, so the gap reaches $\frac{n - 1}{2}$ at $h = n - 1$ and increases with unit slope on $[n - 1, \infty)$. In particular, when $h > n - 1$, we have $q_{\sss\mathrm{c}}(h) = n - 1 - h < 0$, and Theorem~\ref{thm:AF-phase-transition}(iii) ensures that $\arg\min \USCA_q = \GS = \{\sigmavec_+\}$ for every $q$ in $\Rp$, including the unpinned case $q = 0$. Theorem~\ref{thm:Okuyama-corrected}, on the other hand, requires $q \ge \frac{n - 1}{2}$, and any field-independent sufficient condition must satisfy $q > q_{\sss\mathrm{c}}(0) \ge \frac{n}{2} - 1$.
\end{enumerate}
\end{remark}

\begin{figure}[t]
\centering
\begin{minipage}[t]{0.485\textwidth}
  \centering
  \includegraphics[width=\linewidth]{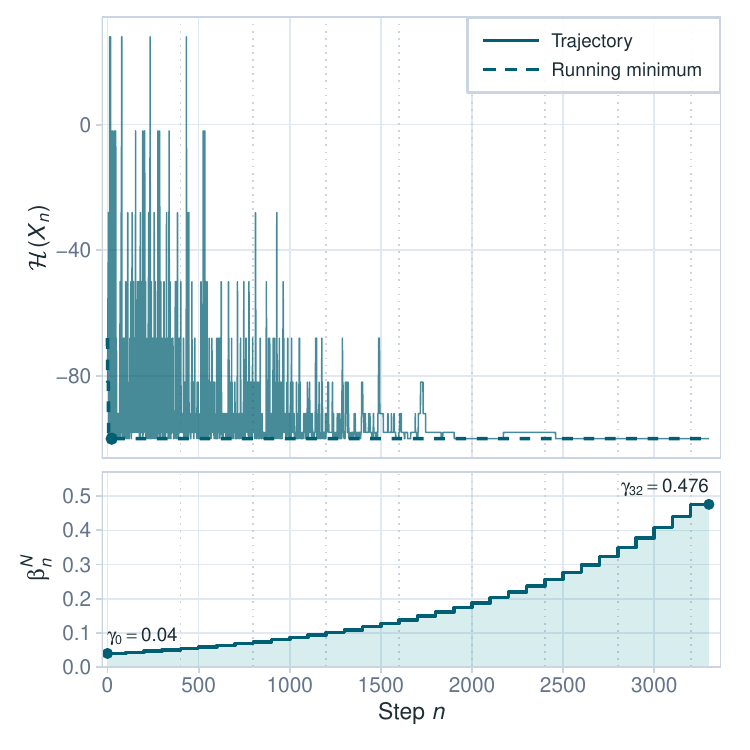}\\[2pt]
  {\small (a)}
\end{minipage}\hfill
\begin{minipage}[t]{0.485\textwidth}
  \centering
  \includegraphics[width=\linewidth]{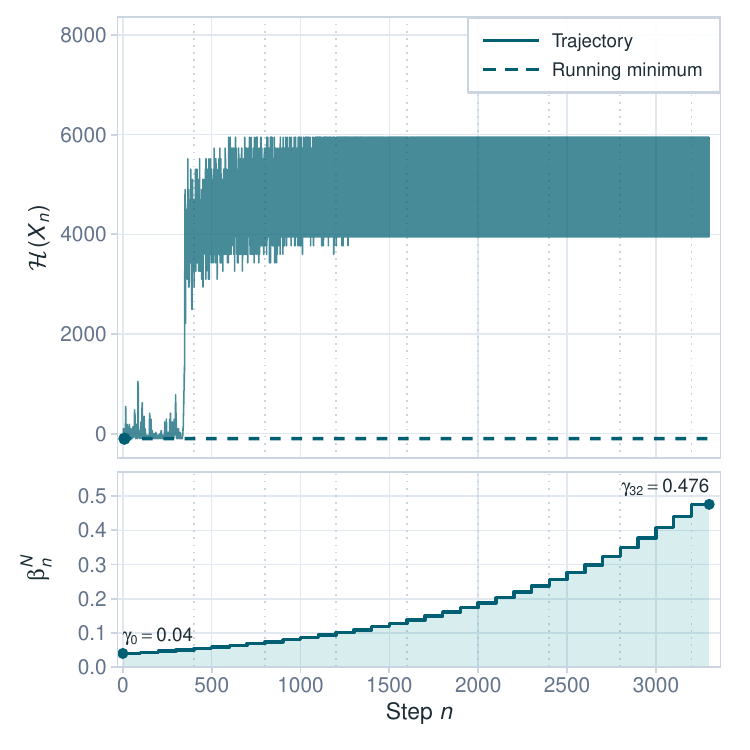}\\[2pt]
  {\small (b)}
\end{minipage}
\caption{Single runs of the SCA under the universally robust cooling schedule~\Rfeq{universal-schedule} for the antiferromagnetic Ising model~\Rfeq{AF-Kn-couplings} on $K_{100}$ ($|\Lambda| = 100$) with $h = 10$ ($\min \cH = -100$ and $q_{\sss\mathrm{c}} = 48.5$), from initial configurations drawn independently and uniformly from $E$. With $M = 100$, $\gamma_0 = 0.04$, and $\vep = 0.65$, the schedule $\beta^N = (\beta_n^N)_{1 \le n \le N}$ (bottom panels) has $r = 33$ plateaus, horizon $N = 3{,}300$, and final inverse temperature $\gamma_{32} \approx 0.476$. Each top panel shows $\cH(X_n)$ (solid) and the running minimum $\min_{0 \le m \le n} \cH(X_m)$ (dashed) against the step $n$, with a dot marking the first step at which the minimum is attained. (a)~For supercritical pinning $q = \lambda / 2 = 49.5 > q_{\sss\mathrm{c}}$, Theorem~\ref{thm:AF-phase-transition}(iii) gives $\arg\min \USCA_q = \GS$; the trajectory settles in $\GS$, with minimum and terminal ($n = N$) energies both equal to $-100$. (b)~For subcritical pinning $q = 32.5 < q_{\sss\mathrm{c}}$, Theorem~\ref{thm:AF-phase-transition}(i) gives $\arg\min \tilde{\cH}_q = \{(\sigmavec_-, \sigmavec_+), (\sigmavec_+, \sigmavec_-)\}$ and $\arg\min \USCA_q = \{\sigmavec_+, \sigmavec_-\}$; the trajectory eventually alternates between $\sigmavec_+$ and $\sigmavec_-$, with energies $\cH(\sigmavec_+) = 3{,}950$ and $\cH(\sigmavec_-) = 5{,}950$.}
\label{fig:AF-SCA-universal}
\end{figure}

Figure~\ref{fig:AF-SCA-universal} illustrates the supercritical and subcritical regimes of Theorem~\ref{thm:AF-phase-transition} under the universally robust cooling schedule~\Rfeq{universal-schedule} on $K_{100}$ with $h = 10$ ($q_{\sss\mathrm{c}} = 48.5$), where the chain settles in $\GS$ for $q > q_{\sss\mathrm{c}}$ and enters a two-step alternation between $\sigmavec_+$ and $\sigmavec_-$ for $q < q_{\sss\mathrm{c}}$.

\newpage

\section*{Acknowledgements}
This work was supported by JSPS KAKENHI Grant Number JP26K00607.
The work of Akira Sakai was also supported by JSPS KAKENHI Grant Number JP23K25783.

\section*{AI use disclosure}
The authors declare that the main mathematical results and the core ideas were developed independently of AI. The authors wrote the simulation code and used AI only to draft and refine plotting and figure-formatting scripts. Handwritten notes were converted to \LaTeX{} using OCR software. During the preparation of this manuscript, large language models were used for language polishing, editorial revision, and assistance in checking arguments and calculations. All AI-assisted outputs were independently verified by the authors, who take full responsibility for the content of this manuscript.

\bibliographystyle{plain}
\bibliography{references}

\end{document}